\documentclass{article}
\usepackage{amsmath,amssymb}

\usepackage{arxiv}

\usepackage[utf8]{inputenc} 
\usepackage[T1]{fontenc}    
\usepackage{hyperref}       
\usepackage{url}            
\usepackage{booktabs}       
\usepackage{amsfonts}       
\usepackage{nicefrac}       
\usepackage{microtype}      
\usepackage{amsthm}         
\usepackage{xcolor}         
\newtheorem{remark}{Remark}
\newtheorem{assumption}{Assumption}
\newtheorem{lemma}{Lemma}
\newtheorem{theorem}{Theorem}
\newtheorem{proposition}{Proposition}
\newtheorem{definition}{Definition}
\newtheorem{corollary}{Corollary}
\newtheorem{example}{Example}
\usepackage{graphicx}
\usepackage{float}          
\usepackage{amsmath}
\usepackage{mathtools}
\usepackage{algorithm}
\usepackage{algpseudocode}
\algrenewcommand{\algorithmicrequire}{\textbf{Input:}}
\algrenewcommand{\algorithmicensure}{\textbf{Output:}}
\newcommand{\starfootnote}[1]{%
  \begingroup
  \renewcommand{\thefootnote}{$*$}%
  \footnote{#1}%
  \addtocounter{footnote}{-1}%
  \endgroup}
\usepackage[toc,title]{appendix}
\usepackage{titlesec}
\titleformat*{\paragraph}{\normalfont\normalsize}
\title{Likelihood-based Inference for Multi-species Stochastic Interacting Particle Systems}

\author{
  Oliver Nash \\
  Department of Mathematics \\
  Imperial College London \\
  \texttt{on125@ic.ac.uk}
  \And
  Grigorios A. Pavliotis \\
  Department of Mathematics \\
  Imperial College London \\
  \texttt{g.pavliotis@imperial.ac.uk}
  \And
  Nikolas Kantas \\
  Department of Mathematics \\
  Imperial College London \\
  \texttt{n.kantas@imperial.ac.uk}
}
\begin{document}
\maketitle
\begin{abstract}
We study parametric inference for multi-species stochastic interacting particle systems, in which several populations of particles evolve under species-dependent confining potentials, self-interactions and cross-interactions. We allow superlinear self-interactions and non-symmetric cross-interactions, and assume that all particles are observed continuously on a fixed time interval. We first prove well-posedness and propagation of chaos at a dimension-free rate, and bound the relative entropy between the interacting system and its mean-field limit uniformly in the number of particles. We then characterise local identifiability through a Schur complement of the Fisher information, which identifies exactly the parameter directions that cannot be recovered, and show that identifiability can fail at stationarity. In the large-population limit, we prove local asymptotic normality of the statistical experiment. In addition consistency, asymptotic normality and efficiency of the maximum likelihood estimator are proved - the limiting Fisher information is that of independent mean-field particles with the law frozen at the true parameter. Numerical experiments illustrate our results.
\end{abstract}



\section{Introduction}
\label{sec:intro}
Interacting particle systems and their mean-field limits have been an active area of research since the pioneering works of Vlasov~\cite{Vlasov1938}, Kac~\cite{Kac1956} and McKean~\cite{McKean1966}, we refer to~\cite{Sznitman1991, chaintron2022propagationI, chaintron2022propagationII} for an overview of the theory and for references to the literature. Such systems find applications in many areas, including statistical physics~\cite{benedetto1997kinetic}, mathematical biology and neuroscience~\cite{baladron2012mean}, opinion dynamics~\cite{chazelle2017well}, financial mathematics~\cite{hambly2019spde}, mean-field games~\cite{cardaliaguet2018mean, cardaliaguet2019master}, multi-agent systems~\cite{lu2019nonparametric} and, more recently, the analysis of neural networks and transformers~\cite{Mei2018, hu2020meanfieldlangevindynamicsenergy, Geshkovski_2023, karagodin2024clusteringcausalattentionmasking, geshkovski2025mathematicalperspectivetransformers, rigollet2026meanfielddynamicstransformers}. In the limit as the number of particles tends to infinity, and under appropriate assumptions on the confining and interaction potentials, the particles become asymptotically independent, a phenomenon known as propagation of chaos~\cite{Kac1956, Sznitman1991}, and each particle converges in law to the solution of a McKean stochastic differential equation (SDE), whose law solves a nonlinear, nonlocal Fokker--Planck equation, the McKean--Vlasov partial differential equation (PDE). In recent years, there has been significant progress in the qualitative and quantitative understanding of these systems, for example on well-posedness and ergodicity for superlinear interactions~\cite{chen2025superlinear} and on uniform-in-time and sharp propagation of chaos~\cite{DurmusEberleGuillinZimmer2020, arnese2026sharp}.

In many applications, the interacting population is not homogeneous but consists of several species, or types of agents, with distinct characteristics and distinct rules of interaction within and across species. Examples include interacting populations in ecology~\cite{carrillo2018zoology, giunta2021local, giunta2022detecting} and networks of several populations of neurons~\cite{faugeras2009constructive}. When the species interact weakly, through intra- and inter-species interaction potentials, and are subject to thermal noise, they are naturally modelled by multi-species interacting particle systems, whose mean-field limit is a system of coupled McKean SDEs and of coupled McKean--Vlasov PDEs. The mathematical analysis of such systems has attracted considerable attention recently. Well-posedness and propagation of chaos were established for two species in one dimension in~\cite{duong2018coupled}, and for an arbitrary number of species in non-convex landscapes in~\cite{duong2025multispeciesmckeanvlasovdynamicsnonconvex}, where stationary states, phase transitions and convergence to equilibrium were also studied. The long-time behaviour of the coupled PDE systems was studied in~\cite{giunta2022detecting, an2026localalgebraicstabilitywasserstein, gess2026longtimebehaviourbifurcationanalysis}. In particular, it was shown in~\cite{gess2026longtimebehaviourbifurcationanalysis} that non-reciprocal cross-interactions between two species can lead to a Hopf bifurcation to time-periodic patterns. We also mention~\cite{li2023solving} for the numerical solution of the stationary coupled problem. A distinctive feature of multi-species systems is precisely that the cross-interactions need not be symmetric: the effect of species $l$ on species $i$ may differ from the effect of species $i$ on species $l$, in which case the mean-field dynamics is not a gradient flow.

In parallel, statistical inference, learning and inverse problems for interacting particle systems and McKean SDEs have become topics of great current interest, since in applications the confining and interaction potentials are rarely known and have to be inferred from data. A partial list of recent contributions includes maximum likelihood estimation~\cite{kasonga1990maximum, wen2016maximum, chen2021maximumlikelihoodestimationpotential, SHARROCK}, local asymptotic normality~\cite{dellamaestra2022lanpropertymckeanvlasovmodels, heidari2025localasymptoticnormalitydiscretely}, Gaussian quasi-likelihood methods for discrete observations~\cite{amorino2023parameterestimationdiscretelyobserved, amorino2024kinetic}, least squares~\cite{ren2018squaresestimatorpathdependentmckeanvlasov}, online and recursive maximum likelihood estimation~\cite{SHARROCK, sharrock2026recursivemaximumlikelihoodestimation}, eigenfunction martingale estimating functions~\cite{pavliotis2022eigenfunction} and inference for ergodic McKean SDEs from a single trajectory~\cite{genon2024inference}; see also~\cite{liu2020parameterestimationpathdependentmckeanvlasov} for path-dependent models. Semiparametric methods~\cite{belomestny2021semiparametricestimationmckeanvlasovsdes, pavliotis2025fourierbasedinferencemethodlearning} and fully nonparametric methods~\cite{dellamaestra2021nonparametricestimationinteractingparticle, yao2022meanfieldnonparametricestimationinteracting, amorino2024polynomialratesdeconvolutionnonparametric, wang2025optimalminimaxratelearning, belomestny2026nonparametricinferencedensitydependentmckeanvlasov}, including a Bayesian approach~\cite{nickl2025bayesiannonparametricinferencemckeanvlasov}, have also been developed. Of particular relevance to the present work is~\cite{dellamaestra2022lanpropertymckeanvlasovmodels}, where local asymptotic normality was established for McKean--Vlasov models in the mean-field regime, when all particles are observed continuously over a fixed time interval. To the best of our knowledge, all of these works consider a single species. Inference for multi-species systems raises several new issues. First, the number of parameters grows quadratically with the number of species, since every pair of species may interact through its own kernel. Second, the confining, self-interaction and cross-interaction terms enter the drift additively and are evaluated along the same law, so that the parameters need not be identifiable; as we show, identifiability can fail in natural regimes, for example at stationarity or when the species are confined around a common centre. Third, physically relevant models involve superlinear self-interactions, such as the Stuart--Landau-type kernels considered in~\cite{duong2018coupled}, and non-reciprocal cross-interactions, which are not covered by the global Lipschitz assumptions usually made in the statistical literature.

The goal of this paper is to develop and analyse parametric inference methods for multi-species interacting particle systems. We consider $M$ species, with $N_i$ particles in species $i$, and denote by $X^{i,k}_t$ the position of the $k^{th}$ particle of species $i$, which evolves according to
\begin{align}
    &dX^{i,k}_t = -\sum^{R_i}_{r=1} \nabla V_{i,r}(X^{i,k}_t;\boldsymbol{\theta})dt -   \frac{1}{N}\sum^{M}_{l=1} \sum^{S_{il}}_{s=1}\sum^{N_l}_{j=1} \nabla W_{i,s,l} (X^{i,k}_t-X^{l,j}_t; \boldsymbol{\theta}) dt + \sigma_i dB^{i,k}_t, \label{eq:model} \\
    &X^{i,k}_0 \sim \mu^i_0, \label{eq:model-init}
\end{align}
for $k=1,\dots,N_i$ and $i=1,\dots,M$, where:
\begin{itemize}
    \item $N=\sum_{i=1}^M N_i$ is the total number of particles;
    \item $V_{i,r}(\cdot;\boldsymbol{\theta})$, $r=1,\dots,R_i$, are the confining potentials of species $i$;
    \item $W_{i,s,l}(\cdot;\boldsymbol{\theta})$, $s=1,\dots,S_{il}$, are the self-interaction potentials for $l=i$ and the cross-interaction potentials for $l\neq i$;
    \item $\sigma_i := \sqrt{2/\beta_i}$ is the noise strength of species $i$, where $\beta_i>0$ is the inverse temperature, and is assumed to be known;
    \item $B^{i,k}_t$ are independent $d_i$-dimensional Wiener processes, and the initial conditions $X^{i,k}_0 \sim \mu^i_0$ are i.i.d.\ within each species and independent across species;
    \item $\boldsymbol{\theta}$, which collects the parameters of all species, lies in a compact convex set $\Theta \subset \mathbb{R}^p$, contained in the admissible set of Assumption~\ref{ass:potentials}.
\end{itemize}
The self-interactions may grow superlinearly and they may contain an odd, convex, polynomial part, as in the Stuart--Landau-type kernel $\nabla W_{ii}(x) = \alpha_{ii}x + \beta_{ii}|x|^2 x$ with $\beta_{ii} \geq 0$, while the cross-interactions are Lipschitz but otherwise arbitrary; this is the structure of~\cite{duong2018coupled}, and the precise conditions are given in Assumption~\ref{ass:potentials} and Remark~\ref{rem:scope}. As $N\to\infty$ with $N_i/N\to a_i>0$, each particle of species $i$ converges to the solution of a coupled McKean SDE in which the empirical measures are replaced by the laws of the species. We assume that all particles are observed continuously over a fixed time interval $[0,T]$, and we study the limit $N\to\infty$ with $T$ fixed. Our main estimator is the maximum likelihood estimator (MLE) obtained from the Girsanov likelihood of the interacting system. As in the single-species case~\cite{dellamaestra2022lanpropertymckeanvlasovmodels}, this likelihood depends on the law of the process only through the empirical measures of the species, which are observed. An important consequence is that the local asymptotics of the interacting system coincide with those of independent McKean--Vlasov particles whose drift is evaluated along the law at the true parameter, and \emph{not} with those of the product of the mean-field laws, whose dependence on $\boldsymbol{\theta}$ contributes an additional term to the Fisher information. The Fisher information is therefore the Gram matrix of the sensitivities $\partial_{\boldsymbol\theta}b_i$ of the drifts along the mean-field law, which leads to a transparent analysis of identifiability.

In the following, we summarize the main contributions of this paper.
\begin{itemize}
    \item \emph{Well-posedness and propagation of chaos.} Under a one-sided Lipschitz condition on the confining potentials, superlinear self-interactions and non-symmetric Lipschitz cross-interactions, we prove well-posedness of the interacting particle system and of the coupled McKean SDE, regularity of the statistical experiment, and propagation of chaos at the dimension-free rate $O(1/N+\varepsilon_N^2)$, where $\varepsilon_N=\sum_l|N_l/N-a_l|$. This extends the results of~\cite{duong2018coupled} for two species in one dimension. We also bound, uniformly in $N$, the relative entropy between the law of the interacting system and the product mean-field law, which yields contiguity of the two models and propagation of chaos for finite-dimensional marginals.
    \item \emph{Identifiability.} We express local identifiability in terms of the Schur complement of the Fisher information with respect to the confining and interaction blocks. This criterion is weaker than the orthogonality condition of~\cite{pavliotis2025fourierbasedinferencemethodlearning}, and it identifies exactly the non-identifiable directions. We illustrate it on a Stuart--Landau model, on a cubic self-interaction and on a coupled Ornstein--Uhlenbeck system, for which we classify completely when the confining, self- and cross-interaction parameters can be separated. In these examples identifiability can fail at stationarity and is restored in the transient regime.
    \item \emph{Asymptotic theory.} Following the framework of~\cite{van2000asymptotic}, we prove local asymptotic normality of the multi-species experiment at rate $\sqrt{N}$, and consistency, asymptotic normality and asymptotic efficiency of the MLE.
    \item \emph{Methodology and numerics.} We place the MLE in a general M-estimation framework, which also includes Gaussian quasi-likelihood, eigenfunction martingale estimators and penalised (LASSO and ridge) estimators that can be used to learn the graph of interactions between species. Numerical experiments for a two-species Ornstein--Uhlenbeck system confirm the theoretical results and the identifiability classification.
\end{itemize}

\paragraph{Outline.} The rest of the paper is organised as follows. In Section~\ref{sec:prelim}, we introduce the multi-species interacting and mean-field experiments, their likelihoods and Fisher informations, and our assumptions, and we prove well-posedness, propagation of chaos and contiguity. In Section~\ref{sec:ident}, we study identifiability. In Section~\ref{sec:methodology}, we present the inference methodology. In Section~\ref{sec:Theory}, we prove local asymptotic normality and the asymptotic properties of the MLE. Numerical experiments are presented in Section~\ref{sec:Numerics}. The proofs of the results of Section~\ref{sec:prelim} and some auxiliary results are collected in the appendices.

\section{Preliminaries}
\label{sec:prelim}
In this section, we follow a very similar problem formulation in terms of statistical experiments as given by Laetitia Della Maestra and Marc Hoffmann in their study of LAN properties for the McKean--Vlasov model \cite{dellamaestra2022lanpropertymckeanvlasovmodels}. 
\subsection{Notation}
\label{sec:notation}
As standard we begin by defining the Wasserstein distance to give us a notion of distance in the space of measures. 
\begin{definition}[Wasserstein distance]
\label{def:wasserstein}
For $r \geq 1$ let $\nu, \eta \in \mathcal{P}_r(\mathbb{R}^d)$ let $\Gamma(\nu,\eta)$ be the set of couplings of $\nu$ and $\eta$. The Wasserstein distance of order $r$ is
\begin{equation*}
    \mathcal{W}_r(\nu,\eta) := \Big(\inf_{\pi \in \Gamma(\nu,\eta)} \int |x-y|^r \, \pi(dx,dy)\Big)^{1/r}.
\end{equation*}
The infimum is attained \cite{Villani2009}, $\mathcal{W}_r \leq \mathcal{W}_{r'}$ for $r \leq r'$ by Jensen's inequality, and for $r=1$ Kantorovich--Rubinstein duality gives $\mathcal{W}_1(\nu,\eta) = \sup\{ \int f \, d(\nu-\eta) : \mathrm{Lip}(f) \leq 1 \}$ \cite{Villani2009}. We work with the distance of order two. For the $M$ species we set $\mathcal{P}^M_r := \prod^M_{i=1} \mathcal{P}_r(\mathbb{R}^{d_i})$ and, for $\nu = (\nu^1,\dots,\nu^M)$ and $\eta = (\eta^1,\dots,\eta^M)$ in $\mathcal{P}^M_2$,
\begin{equation*}
    \mathcal{W}^M_2(\nu,\eta) := \Big(\sum^M_{i=1} \mathcal{W}_2(\nu^i,\eta^i)^2\Big)^{1/2}.
\end{equation*}
The subscript is the order of the distance and the superscript is the number of species. $\mathcal{W}^M_2$ is a metric on $\mathcal{P}^M_2$, $(\mathcal{P}^M_2,\mathcal{W}^M_2)$ is complete, and $\mathcal{W}^M_2(\nu_n,\nu) \rightarrow 0$ if and only if $\mathcal{W}_2(\nu^i_n,\nu^i) \rightarrow 0$ for every species $i$.
\end{definition}
The principal objects of the paper, and where each is defined, are collected in Table~\ref{tab:notation}. 

\begin{table}[ht]
\centering
\caption{Notation.}
\label{tab:notation}
\begin{tabular}{@{}l p{0.42\textwidth} l@{}}
\toprule
Notation & Meaning & Defined in \\
\midrule
\multicolumn{3}{@{}l}{\emph{Model}} \\
$V_{i,r}$, $W_{i,s,l}$ & confining and interaction potentials & \eqref{eq:model} \\
$W^L_{ii}$, $W^P_{ii}$ & Lipschitz and polynomial (superlinear) parts of the self-interaction & Ass.~\ref{ass:potentials} \\
$\sigma_i = \sqrt{2/\beta_i}$, $\mu^i_0$ & noise level and initial law of species $i$ & \eqref{eq:model} \\
$a^N_i$, $a_i$, $\varepsilon_N$ & proportion $N_i/N$, its limit, and $\sum_l |a^N_l - a_l|$ & \S\ref{sec:IPS}, \S\ref{sec:MF}, Lemma~\ref{lem:pairwise} \\
\midrule
\multicolumn{3}{@{}l}{\emph{Processes and drifts}} \\
$X^{i,k}_t$, $X^N$ & particle $k$ of species $i$; the full configuration & \eqref{eq:IPS}, \S\ref{sec:IPS} \\
$\overline X^{i,k}_t$, $\overline X^i_t$ & mean-field copies; mean-field particle of species $i$ & \eqref{eq:coupling}, \eqref{eq:MF-SDE} \\
$b^N_i(x,\nu;\boldsymbol{\theta})$, $b_i(x,\nu;\boldsymbol{\theta})$ & drift of species $i$ for IPS and MF model & \eqref{eq:IPS}, \S\ref{sec:MF} \\
\midrule
\multicolumn{3}{@{}l}{\emph{Measures}} \\
$\mu^{i,N}_t$, $\mu^N_t$ & empirical measure of species $i$; the $M$-tuple & \S\ref{sec:IPS} \\
$\mu^i_t$, $\mu_t$ & mean-field law of species $i$; the $M$-tuple &  \S\ref{sec:MF} \\
$\overline\mu^{l,N}_t$ & empirical measure of the mean-field copies & Prop.~\ref{prop:chaos} \\
$\mathcal{P}_r$, $m_r$, $\mathcal{P}^M_r$, $\mathcal{W}_r$, $\mathcal{W}^M_2$ & moments and Wasserstein distances & Def.~\ref{def:wasserstein} \\
\midrule
\multicolumn{3}{@{}l}{\emph{Laws and experiments}} \\
$\mathbb{P}^N_{\boldsymbol{\theta}}$, $\mathbb{E}^N_{\boldsymbol{\theta}}$, $\mathcal{E}_N$ & law of the interacting system; its experiment & \eqref{eq:experiment-IPS} \\
$\overline{\mathbb{P}}^i_{\boldsymbol{\theta}}$, $\overline{\mathbb{P}}_{\boldsymbol{\theta}}$, $\overline{\mathbb{E}}_{\boldsymbol{\theta}}$, $\mathcal{G}$ & law of one mean-field particle of species $i$; their product over species; its experiment & \eqref{eq:experiment-MF} \\
$\overline{\mathbb{P}}^N_{\boldsymbol{\theta}}$, $\overline{\mathbb{E}}^N_{\boldsymbol{\theta}}$, $\mathcal{G}_N$ & product mean-field law; its experiment & \S\ref{sec:MF} \\
$\mathbb{W}^N$ & reference Wiener measure & \S\ref{sec:girsanov} \\
$\mathbb{Q}^N_{\boldsymbol{\theta}_0,\boldsymbol{h}}$ & frozen-law product family & \eqref{eq:frozen-law} \\
\midrule
\multicolumn{3}{@{}l}{\emph{Likelihood and information}} \\
$\ell^N(X^N;\boldsymbol{\theta})$, $\dot\ell^N_{\boldsymbol{\theta}}$ & log-likelihood and score of the interacting system & \eqref{eq:girsanov-density}, \eqref{eq:score-IPS} \\
$\mathcal{I}_N(\boldsymbol{\theta})$ & Fisher information of $\mathcal{E}_N$ & \eqref{eq:Fisher-IPS} \\
$I_{\boldsymbol{\theta}_0}$, $I_i$ & limiting Fisher information;species $i$ & \eqref{eq:Fisher} \\
$\Delta_N$, $\tilde\Delta_N$ & central sequences of $\mathcal{E}_N$ and  frozen-law family & Thm.~\ref{thm:LAN}, \eqref{eq:central-sequence-MF} \\
$\Gamma_N$ & observed information & Lemma~\ref{lem:A} \\
$\hat{\boldsymbol{\theta}}_N$ & maximum likelihood estimator & \eqref{eq:mle} \\
\bottomrule
\end{tabular}
\end{table}
\subsection{M-Coupled Interacting particle system model}
\label{sec:IPS}
We will assume that we observe the following particle configuration of the $M$-coupled interacting particle system: 
\begin{equation*}
    X^N_t = (X^{1,1}_t,...,X^{1,N_1}_t,...,X^{i,k}_t,...,X^{M,1}_t,...,X^{M,N_M}_t)
\end{equation*}
with canonical space given by 
$$\mathcal{C}^N =C([0,T],\mathbb{R}^{d_\star}) =\prod^M_{i=1}C([0,T],(\mathbb{R}^{d_i})^{N_i})$$ where we've defined $d_\star = \sum^M_{i=1} N_i d_i$ (usually $d_i=d$ for all i). So we can define $X_t(\omega) = \omega_t$ as our canonical process and our natural filtration given by 
\begin{align*}
    \mathcal{F}^N_t &= \sigma(X^N_s: 0 \leq s \leq t) \\ 
    &= \sigma( X^{i,k}_s : 0 \leq s \leq t, 1 \leq i \leq M, 1 \leq k \leq N_i)
\end{align*}
Defining $(\mathbb{P}^N_{\boldsymbol{\theta}})_{\boldsymbol{\theta} \in \boldsymbol{\Theta}}$ to be the unique probability measure on $(\mathcal{C}^N,\mathcal{F}^N_T)$ allows us to formulate our statistical experiment as 
\begin{equation}
\label{eq:experiment-IPS}
    \mathcal{E}_N = (\mathcal{C}^N, \mathcal{F}^N_T, (\mathbb{P}_{\boldsymbol{\theta}}^N)_{\boldsymbol{\theta} \in \Theta})
\end{equation}
subject to sufficient assumptions with initial conditions i.i.d within species and independent across species. Now we will tighten the notation on the interacting particle system in the finite $N$ case by defining our drift on product space of measures.
Then by letting $a^N_i = \frac{N_i}{N}$ we can simplify the interaction term in \eqref{eq:model} and define our drift on $\mathbb{R}^{d_i} \times \mathcal{P}^M_{q_W+1} \times \Theta$ (the convolutions are finite there, by the growth bounds of Assumption~\ref{ass:potentials}) to be
\begin{equation*}
    b^N_i(x,\nu ; \boldsymbol{\theta}) = F_i(x;\boldsymbol{\theta}) + G_i^N(x,\nu;\boldsymbol{\theta})
\end{equation*}
where 
\begin{align*}
    &F_i(x; \boldsymbol{\theta}) = -\sum^{R_i}_{r=1} \nabla V_{i,r}(x;\boldsymbol{\theta}) \\ 
    &G^N_i(x,\nu;\boldsymbol{\theta}) = -\sum^M_{l=1}a^N_l \sum^{S_{il}}_{s=1} (\nabla W_{i,s,l} \star \nu^l)(x;\boldsymbol{\theta})
\end{align*}
and so 
\begin{equation}
\label{eq:IPS}
    dX^{i,k}_t = b^N_i(X^{i,k}_t, \mu^N_t; \boldsymbol{\theta})dt + \sigma_i dB^{i,k}_t
\end{equation}
where $\mu^N_t = (\mu^{1,N}_t,...,\mu^{M,N}_{t})$ with the empirical measure of species $i$ defined as $\mu^{i,N}_t := \frac{1}{N_i} \sum^{N_i}_{j=1} \delta_{X^{i,j}_t}$. In Section~\ref{sec:regularity} we will prove that the statistical experiment defined in \eqref{eq:experiment-IPS} is regular in a similar way to \cite{dellamaestra2022lanpropertymckeanvlasovmodels}.
\subsection{Mean-Field model}
\label{sec:MF}
Keeping our notation consistent with that from \cite{duong2025multispeciesmckeanvlasovdynamicsnonconvex}, we suppose as we look at the mean-field limit as $N \rightarrow \infty$ that the following limit exists:
\begin{equation*}
    a_i =\lim_{N \rightarrow \infty}\frac{N_i}{N}
\end{equation*}
which is the proportion of the $i^{th}$ species of the total population. Then the system \eqref{eq:model}--\eqref{eq:model-init} converges to the coupled McKean--Vlasov SDE: 
\begin{align}
    d \overline X^{i,k}_t &= -\sum^{R_i}_{r=1} \nabla V_{i,r}(\overline X^{i,k}_t;\boldsymbol{\theta})dt - \sum^M_{l=1} \sum^{S_{il}}_{s=1} (a_l \nabla W_{i,s,l} \star \mu^l_t )(\overline X^{i,k}_t;\boldsymbol{\theta})dt + \sigma_i dB^{i,k}_t \\
   \overline X^{i,k}_0 &\sim \mu^i_0
\end{align}
Note that \(\mu^l_t\) is the weak limit of the empirical measures $\overline\mu^{l,N}_t = \frac{1}{N_l} \sum^{N_l}_{j=1} \delta_{\overline X^{l,j}_t}$ for system $l$. The evolution of this measure is governed by a non-linear Fokker-Planck PDE also known as the McKean--Vlasov PDE:
\begin{equation}
    \nabla \cdot \left(\mu^i_t \left( \sum^{R_i}_{r=1} \nabla V_{i,r}(x;\boldsymbol{\theta}) + \sum^M_{l=1} \sum^{S_{il}}_{s=1} (a_l \nabla W_{i,s,l} \star \mu^l_t )(x;\boldsymbol{\theta}) \right)\right) + \frac{1}{\beta_i}\Delta\mu^i_t = \frac{\partial}{\partial t}\mu^i_t
\end{equation}
 \cite{duong2018coupled} proves well-posedness of this system for two species in dimension one, under a strongly confining potential; well-posedness in our setting is Proposition~\ref{prop:MV}. We may concisely write the $i^{th}$ system:
\begin{equation}
\label{eq:MF-SDE}
    d\overline X^i_t = b_i(\overline X^i_t,\mu_t; \boldsymbol{\theta})dt + \sigma_i dB^i_t
\end{equation}
where $\mu_t = (\mu^1_t,...,\mu^M_t)$ is the collection of limiting empirical measures and
\begin{equation*}
    b_i(x,\nu; \boldsymbol{\theta}) = -\sum^{R_i}_{r=1}\nabla V_{i,r}(x;\boldsymbol{\theta}) - \sum^M_{l=1} a_l \sum_{s=1}^{S_{il}} ( \nabla W_{i,s,l} \star \nu^l)(x)
\end{equation*}
This is a result known as propagation of chaos \cite{duong2018coupled}. The main idea is here as $N \rightarrow \infty$ the particles become more asymptotically independent.

So similarly to the statistical experiment for the IPS model, we can define statistical experiments here. We define the product canonical space for one observation $(\overline X^1,\dots,\overline X^M)$ as 
\begin{equation*}
    \mathcal{C} = \prod^M_{i=1} C_i \; \textit{where} \; C_i = C([0,T],\mathbb{R}^{d_i})
\end{equation*}
with the canonical filtration
\begin{equation*}
    \mathcal{F}_t = \sigma(\overline X^i_s; 0 \leq s \leq t, 1 \leq i \leq M)
\end{equation*}
where $\overline X^i_t(\omega) = \omega^i, \; \omega =(\omega^1,...,\omega^M) \in \mathcal{C}$. And so we can define the one-particle mean-field experiment as 
\begin{equation}
\label{eq:experiment-MF}
    \mathcal{G} = ( \mathcal{C}, \mathcal{F}_T, (\overline{\mathbb{P}}_{\boldsymbol{\theta}})_{\boldsymbol{\theta} \in \Theta})
\end{equation}
where $\overline{\mathbb{P}}_{\boldsymbol{\theta}} = \otimes^M_{i=1} \overline{\mathbb{P}}^i_{\boldsymbol{\theta}}$ is the unique law on $(\mathcal{C},\mathcal{F}_T)$ for which the canonical process satisfies the M-F equation, and $\overline{\mathbb{P}}^i_{\boldsymbol{\theta}}$ is the law of one particle of species $i$. Similarly, we can define the product mean-field experiment as
\begin{equation*}
    \mathcal{G}_N = (\mathcal{C}^N, \mathcal{F}^N_T, \overline{(\mathbb{P}}^N_{\boldsymbol{\theta}})_{\boldsymbol{\theta} \in \Theta}), \qquad \overline{\mathbb{P}}^N_{\boldsymbol{\theta}} := \otimes^M_{i=1} (\overline{\mathbb{P}}^i_{\boldsymbol{\theta}})^{\otimes N_i},
\end{equation*}
which serves as an asymptotic approximation for $\mathcal{E}_N$. We write $\overline{\mathbb{E}}_{\boldsymbol{\theta}}$ and $\overline{\mathbb{E}}^N_{\boldsymbol{\theta}}$ for expectations under $\overline{\mathbb{P}}_{\boldsymbol{\theta}}$ and $\overline{\mathbb{P}}^N_{\boldsymbol{\theta}}$.
The interest of the mean-field experiment $\mathcal{G}$ stems from propagation of chaos - see Corollary~\ref{cor:marginals} and \cite{arnese2026sharp,duong2025multispeciesmckeanvlasovdynamicsnonconvex,duong2018coupled}.  The basic idea is that as $N \rightarrow \infty$ with $N_i/N \rightarrow a_i$, the interacting particle experiment $\mathcal{E}_N$ is expected to be contiguous to the product experiment $\mathcal{G}_N$. It is important to notice that the experiments are not asymptotically equivalent. However, $\mathcal{E}_N$ has the same local asymptotics as the product family in which the law is frozen at $\boldsymbol{\theta}_0$ (Section~\ref{sec:LAN} and Remark~\ref{rem:frozen-law}), not as $\mathcal{G}_N$ itself. Therefore the local asymptotic properties can be characterised through independent McKean--Vlasov particles whose drift is evaluated along the frozen law $\mu^{\boldsymbol{\theta}_0}_t$. This is particularly important when conducting numerical experiments as it provides flexibility on our measurement model as we can observe trajectories from either model.  
\subsection{Girsanov log-likelihood \& Fisher information}
\label{sec:girsanov}
Let $\mathcal{E}_N = ( \mathcal{C}^N, \mathcal{F}^N_T, (\mathbb{P}^N_{\boldsymbol{\theta}})_{\boldsymbol{\theta} \in \Theta})$ be the multi-species interacting particle experiment. Define $\mathbb{W}^N$ as the unique probability measure under which $X^{i,k}_0 \sim \mu^i_0$ independently on $(\mathcal{C}^N,\mathcal{F}^N_T)$ where 
\begin{equation*}
    \ \frac{1}{\sigma_i} \left( X^{i,k}_t -X^{i,k}_0\right)_{t \in [0,T]} \; \textit{for} \; 1 \leq i\leq M, 1 \leq k \leq N_i
\end{equation*}
are Brownian motions independent of initial conditions. Assume that Assumptions~\ref{ass:init} and~\ref{ass:potentials} hold, then for all $\boldsymbol{\theta} \in \Theta$, $\mathbb{P}^N_{\boldsymbol{\theta}}$ is absolutely continuous with respect to $\mathbb{W}^N$ and 
\begin{equation}
\label{eq:girsanov-density}
    \frac{d\mathbb{P}^N_{\boldsymbol{\theta}}}{d \mathbb{W}^N}(X^N) = \exp(\ell^N(X^N;\boldsymbol{\theta}))
\end{equation}
where
\begin{equation}
\label{eq:IPS-likelihood}
\ell^N(X^N;\boldsymbol{\theta}) = \sum^M_{i=1} \sum^{N_i}_{k=1} \left[ \frac{1}{\sigma_i^2} \int^T_0 b^N_i(X^{i,k}_t,\mu^{N}_t;\boldsymbol{\theta})dX^{i,k}_t - \frac{1}{2\sigma_i^2}\int^T_0 |b^N_i(X^{i,k}_t,\mu^{N}_t;\boldsymbol{\theta})|^2dt \right]
\end{equation}
is the log-likelihood which comes from Girsanov's theorem \cite{Kutoyants2004}. We begin to define the Fisher information by differentiating the log likelihood $\ell^N(X^N;\boldsymbol{\theta})$ to arrive at
\begin{equation}
\label{eq:score-obs}
    \nabla_{\boldsymbol{\theta}}\ell^N(X^N;\boldsymbol{\theta}) = \sum^M_{i=1} \sum^{N_i}_{k=1} \left[ \frac{1}{\sigma_i^2} \int^T_0 \partial_{\boldsymbol{\theta}}b^N_i(X^{i,k}_t, \mu^{N}_t ; \boldsymbol{\theta})^\top dX^{i,k}_t - \frac{1}{\sigma_i^2}\int^T_0 \partial_{\boldsymbol{\theta}}b^N_i(X^{i,k}_t, \mu^{N}_t ; \boldsymbol{\theta})^\top b^N_i(X^{i,k}_t, \mu^{N}_t ; \boldsymbol{\theta})dt \right]
\end{equation}
This is written in terms of the observed increments and will be used in our computation. Now we can use \eqref{eq:IPS} to arrive at 
\begin{equation}
\label{eq:score-IPS}
    \dot\ell^N_{\boldsymbol{\theta}} := \nabla_{\boldsymbol{\theta}} \ell^N(X^N;\boldsymbol{\theta}) = \sum^M_{i=1} \sum^{N_i}_{k=1} \frac{1}{\sigma_i} \int^T_0 \partial_{\boldsymbol{\theta}}b^N_i(X^{i,k}_t, \mu^{N}_t ; \boldsymbol{\theta})^\top dB^{i,k}_{t}
\end{equation}
This form of the score is used in proofs throughout the paper. We do not directly observe $B^{i,k}_t$ so will not use it in computation. Note that we do not write the explicit dependence of the law on $\boldsymbol{\Theta}$ as in practice we will use the empirical distribution or stationary law. Writing $\mathbb{E}^N_{\boldsymbol{\theta}}$ for expectation under $\mathbb{P}^N_{\boldsymbol{\theta}}$, the Fisher information is defined to be
\begin{equation*}
    \mathcal{I}_N(\boldsymbol{\theta}) = \mathbb{E}^N_{\boldsymbol{\theta}} \left[ \dot\ell^N_{\boldsymbol{\theta}} (\dot\ell^N_{\boldsymbol{\theta}})^\top \right]
\end{equation*}
We can use It\^o's isometry \cite{Kutoyants2004} to arrive at the following expression for our Fisher information:
\begin{equation}
\label{eq:Fisher-IPS}
    \mathcal{I}_N(\boldsymbol{\theta}) = \sum^M_{i=1} \sum^{N_i}_{k=1} \frac{1}{\sigma_i^2} \mathbb{E}^N_{\boldsymbol{\theta}} \left[ \int^T_0 \partial_{\boldsymbol{\theta}}b^N_i(X^{i,k}_t,\mu^N_t ; \boldsymbol{\theta})^\top\partial_{\boldsymbol{\theta}}b^N_i(X^{i,k}_t,\mu^N_t ; \boldsymbol{\theta}) dt\right]
\end{equation}
Similarly for the mean-field model given in \eqref{eq:MF-SDE}, we arrive at the following likelihood where we observe $N_i$ independent copies of the mean-field system for each species: 
\begin{equation}
\label{eq:loglik-MF}
     \ell^N(\overline X^N;\boldsymbol{\theta}) = \sum^M_{i=1} \sum^{N_i}_{k=1} \left[ \frac{1}{\sigma_i^2} \int^T_0 b_i(\overline X^{i,k}_t,\mu_t;\boldsymbol{\theta})d\overline X^{i,k}_t - \frac{1}{2\sigma_i^2}\int^T_0 |b_i(\overline X^{i,k}_t,\mu_t;\boldsymbol{\theta})|^2dt \right]
\end{equation}
This is the likelihood we use in practice, with the law $\mu_t$ frozen, that is, replaced by the empirical or stationary measure and not differentiated with respect to $\boldsymbol{\theta}$ (see Remark~\ref{rem:frozen-law}). It is worth noting that we will use martingale representations of the score/likelihood and the other representation in numerical experiments.
\subsection{Assumptions}
\label{sec:assumptions}
We will outline the set of assumptions needed to ensure the statistical experiment for the interacting particle system is regular and that there exists a unique solution to \eqref{eq:IPS}. 
\begin{assumption}
\label{ass:init}
    For every $r \geq 1$ and $1 \leq i \leq M$, we have $\mu^i_0 \in \mathcal{P}_r(\mathbb{R}^{d_i})$
\end{assumption}
This means initial distributions have finite moments and are well defined. This ensures our Wasserstein distance exists and is finite. Assumption~2 of \cite{dellamaestra2022lanpropertymckeanvlasovmodels}, which requires the diffusion coefficient to be Lipschitz continuous in space and uniformly elliptic, holds trivially here, since the noise of each species $1 \leq i \leq M$ is additive with constant $\sigma_i>0$. 
\begin{assumption}[Regularity of potentials]\label{ass:potentials} \leavevmode
There exist exponents $p_V,q_W\ge1$ and constants $L_V,C_V,L_W,C_W>0$ such that, for all
$i,l\in\{1,\dots,M\}$, $r\in\{1,\dots,R_i\}$, $s\in\{1,\dots,S_{il}\}$, all
$\boldsymbol{\theta}\in{\Theta}$ and all $x,y$:
\begin{enumerate}
\item[(i)] \emph{Confining potentials.} Each $\nabla V_{i,r}(\cdot;\theta)$ is locally
Lipschitz with $|\nabla V_{i,r}(x;\theta)|\le C_V(1+|x|^{p_V})$, and the total confining
force $\nabla V_i:=\sum_r\nabla V_{i,r}$ is one-sided Lipschitz:
\[
\big(\nabla V_i(x;\theta)-\nabla V_i(y;\theta)\big)\cdot(x-y)\ge-L_V|x-y|^2 .
\]
\item[(ii)] \emph{Cross-interactions.} For $l\neq i$,
$|\nabla W_{i,s,l}(x;\theta)-\nabla W_{i,s,l}(y;\theta)|\le L_W|x-y|$ and
$|\nabla W_{i,s,l}(x;\theta)|\le C_W(1+|x|)$.
\item[(iii)] \emph{Self-interactions.} Each self-interaction term $W_{i,s,i}$ is either of
\emph{Lipschitz type}, satisfying the two bounds in (ii), or of \emph{polynomial type}.
Write $\nabla W^L_{ii}$ and $\nabla W^P_{ii}$ for the sums of the terms of each type, so
that $\sum_s\nabla W_{i,s,i}=\nabla W^L_{ii}+\nabla W^P_{ii}$. The polynomial part
satisfies:
\begin{enumerate}
\item[(P1)] (Odd) $\nabla W^P_{ii}(-x;\theta)=-\nabla W^P_{ii}(x;\theta)$; in particular
$\nabla W^P_{ii}(0;\theta)=0$,
\item[(P2)] (Monotone) $\big(\nabla W^P_{ii}(x;\theta)-\nabla W^P_{ii}(y;\theta)\big)\cdot(x-y)\ge0$,
that is, $W^P_{ii}(\cdot;\theta)$ is convex,
\item[(P3)] (Locally Lipschitz with polynomial weight)
$|\nabla W^P_{ii}(x;\theta)-\nabla W^P_{ii}(y;\theta)|\le C_W\big(1+|x|^{q_W}+|y|^{q_W}\big)|x-y|$,
\item[(P4)] (Additional symmetry, only if $d_i\ge2$) for every $r>2$ there is $C_r\ge0$
such that
$\big(|x|^{r-2}-|y|^{r-2}\big)(x+y)\cdot\nabla W^P_{ii}(x-y;\theta)\ge-C_r\big(|x|^r+|y|^r\big)$.
\end{enumerate}
\end{enumerate}
\end{assumption}
\noindent By (P1) and (P3) with $y=0$, $|\nabla W^P_{ii}(x;\theta)|\le 2C_W(1+|x|^{q_W+1})$, and by
(P1)--(P2), $x\cdot\nabla W^P_{ii}(x;\theta)\ge0$.

\begin{remark}\label{rem:potentials}
Assumption~\ref{ass:potentials}(i) replaces global Lipschitz continuity and linear
growth of the confining forces by a one-sided (semi-convexity) condition, as in
\cite{duong2018coupled}\cite{duong2025multispeciesmckeanvlasovdynamicsnonconvex}. It allows superlinear confinement such
as double wells and the Stuart--Landau drift $\theta_1x+\theta_2x^3$ of Example~\ref{ex:SL}, for
which $(b(x)-b(y))(x-y)\le\theta_1(x-y)^2$ whenever $\theta_2\le0$. Taking $y=0$ gives
the one-sided growth bound
$x\cdot\nabla V_i(x;\theta)\ge-L_V|x|^2-|\nabla V_i(0;\theta)|\,|x|$, which is all that is
needed for non-explosion and moment bounds on $[0,T]$. On a fixed horizon no
global Lipschitz condition can admit $x^3$, whatever $T$ is. What the fixed horizon allows
is Gronwall's lemma with a positive rate, so one-sided conditions suffice.

Parts (ii)--(iii) are the interaction structure of \cite[(H7)--(H8)]{duong2018coupled}: the
self-interactions may grow superlinearly, the cross-interactions are Lipschitz. The
canonical example is the Stuart--Landau-type kernel
\[
\nabla W_{ii}(x;\theta)=\alpha_{ii}x+\beta_{ii}x^3,\qquad \nabla W_{il}(x;\theta)=\alpha_{il}x\quad(l\neq i),
\]
with $\alpha_{ii},\alpha_{il}\in\mathbb R$ and $\beta_{ii}\ge0$: the term $\alpha_{ii}x$ is
of Lipschitz type, and $\beta_{ii}|x|^2x$ is of polynomial type with $q_W=2$. Indeed (P1) is
clear, (P2) holds because $|x|^4/4$ is convex, (P3) holds with $C_W\ge3\max_\Theta\beta_{ii}$
(the derivative of $x\mapsto|x|^2x$ has operator norm $3|x|^2$), and
(P4) holds with $C_r=0$. A semi-convex
superlinear kernel, such as the double-well interaction $W(x)=|x|^4/4-|x|^2/2$, is covered
by placing its concave quadratic part in the Lipschitz part. The parameter set must respect
(P2): $\Theta\subset\{\beta_{ii}\ge0\}$.

\end{remark}
\begin{remark}[Scope of Assumption~\ref{ass:potentials}]\label{rem:scope}  \leavevmode
On a fixed horizon $[0,T]$, for $M$ species with possibly different noise levels
$\sigma_i$ and proportions $a_i$, and in every dimension unless stated otherwise, the results
of Sections~\ref{sec:prelim}, \ref{sec:LAN} and~\ref{sec:MLE} (well-posedness, propagation of chaos, local
asymptotic normality, and consistency, asymptotic normality and efficiency of the maximum
likelihood estimator) cover:
\begin{itemize}
\item \emph{confinement:} Ornstein--Uhlenbeck potentials $\theta|x|^2/2$ of either sign,
$V=0$, the Stuart--Landau drift $\theta_1x+\theta_2x^3$ with $\theta_2\le0$, double wells,
and every semi-convex potential with polynomially growing gradient.
\item \emph{self-interactions:} a Lipschitz part (for instance the force $\alpha x$ of either
sign) plus an odd, convex, polynomial part, for instance the force $\beta|x|^2x$ with
$\beta\ge0$ (the potential $\beta|x|^4/4$), the granular-media potentials $|x|^3$ and
$|x|^{2n}$, or the double-well interaction potential $|x|^4/4-|x|^2/2$.
\item \emph{cross-interactions:} arbitrary Lipschitz kernels, without any symmetry between
$W_{il}$ and $W_{li}$, in particular $\alpha_{12}\neq\alpha_{21}$, they need not be of opposite signs.
\end{itemize} 
\end{remark}

Assumption~\ref{ass:potentials} is mainly used for dynamical properties such as well-posedness of the IPS, stability and propagation of chaos results. Recall the product distance $\mathcal{W}^M_2$ on $\mathcal{P}^M_2$ from Definition~\ref{def:wasserstein}. We write $S:=\max_{i,l}S_{il}$, $F_i:=-\nabla V_i$, and $g_i:=\nabla W^P_{ii}$ for the polynomial part of the self-interaction of species $i$ (with $g_i\equiv0$ if species $i$ has none). We split $G^N_i=G^{N,L}_i+G^{N,P}_i$, where $G^{N,P}_i(x,\nu):=-a^N_i(g_i\star\nu^i)(x)$ collects the polynomial self-interaction and $G^{N,L}_i$ all Lipschitz-type terms; $G_i=G^L_i+G^P_i$ is the same with the weights $a_l$. Then we can state the following proposition regarding regularity for our drift term in \eqref{eq:IPS}.
\begin{proposition}\label{prop:drift}
Let Assumption~\ref{ass:potentials} hold and set $C_L:=L_V+SL_W$. There exists $C>0$ such
that, for all $i$, $\theta\in\Theta$, $x,y\in\mathbb R^{d_i}$ and
$\nu,\eta\in\mathcal P^M_{2q_W}$:
\begin{enumerate}
\item[(a)] (One-sided Lipschitz in space)
$\big(b^N_i(x,\nu;\theta)-b^N_i(y,\nu;\theta)\big)\cdot(x-y)\le C_L|x-y|^2$,
\item[(b)] (Locally Lipschitz in the measure)
\[
|b^N_i(x,\nu;\theta)-b^N_i(x,\eta;\theta)|\le C\Big(1+|x|^{q_W}+\sum_l m_{2q_W}(\nu^l)^{1/2}+\sum_l m_{2q_W}(\eta^l)^{1/2}\Big)\,\mathcal W^M_2(\nu,\eta),
\]
and the Lipschitz-type part satisfies the unweighted bound
$|G^{N,L}_i(x,\nu;\theta)-G^{N,L}_i(y,\eta;\theta)|\le C\big(|x-y|+\mathcal W^M_2(\nu,\eta)\big)$,
\item[(c)] (Locally Lipschitz in space)
$|G^N_i(x,\nu;\theta)-G^N_i(y,\nu;\theta)|\le C\big(1+|x|^{q_W}+|y|^{q_W}+m_{q_W}(\nu^i)\big)|x-y|$,
\item[(d)] (Symmetry within a species) for $n\ge1$ and points
$x^1,\dots,x^n$, $y^1,\dots,y^n\in\mathbb R^{d_i}$,
\[
\sum_{k,j=1}^n(x^k-y^k)\cdot\big[g_i(x^k-x^j;\theta)-g_i(y^k-y^j;\theta)\big]
=\frac12\sum_{k,j=1}^n\big[(x^k-x^j)-(y^k-y^j)\big]\cdot\big[g_i(x^k-x^j;\theta)-g_i(y^k-y^j;\theta)\big]
\]
is non-negative and, for every $r\ge2$, with $C_2:=0$ and $C_r$ from (P4) (or $C_r:=0$ if $d_i=1$),
\[
\sum_{k,j=1}^n|x^k|^{r-2}x^k\cdot g_i(x^k-x^j;\theta)\ge-\frac{C_r\,n}{2}\sum_{k=1}^n|x^k|^r.
\]
\item[(e)] (Coupling of convolutions) for $\nu,\eta\in\mathcal P_{q_W+2}(\mathbb R^{d_i})$ and every
coupling $\pi\in\Gamma(\nu,\eta)$,
\[
\int(x-y)\cdot\big[(g_i\star\nu)(x;\theta)-(g_i\star\eta)(y;\theta)\big]\,\pi(dx,dy)\ge0,
\qquad
\int|x|^{r-2}x\cdot(g_i\star\nu)(x;\theta)\,\nu(dx)\ge-\frac{C_r}{2}\,m_r(\nu)
\]
for every $r\ge2$ with $\nu\in\mathcal P_{r+q_W}(\mathbb R^{d_i})$.
\end{enumerate}
The same holds for $b_i$ and $G_i$, with the same constants.
\end{proposition}
\begin{proof}
    See Appendix~\ref{app:drift}.
\end{proof}
Parts (d) and (e) replace the global Lipschitz continuity of the interaction used in the
case of Lipschitz kernels. The polynomial self-interaction enters every estimate below
either through its sign, after symmetrisation, or through the polynomially weighted bounds
(b)-(c). In particular (e) states that two solutions of the McKean-Vlasov system can be
compared directly by synchronous coupling, which avoids the obstruction noted in
\cite[Remark~A.3]{chen2025superlinear}, there the convolutions are integrated against the
product $\nu\otimes\eta$, whereas integrating against the coupling $\pi\otimes\pi$ makes the
pair symmetric.

We get the following useful bound on the drift as a corollary:
\begin{corollary}\label{cor:growth}
Under Assumption~\ref{ass:potentials} there exists $C>0$ such that, for all $i$,
$\theta\in\Theta$, $x$ and $\nu\in\mathcal P^M_{q_W+1}$, with $\bar p:=\max(p_V,q_W+1)$,
\begin{enumerate}
\item[(i)] $\displaystyle|b^N_i(x,\nu;\theta)|\le C\Big(1+|x|^{\bar p}+\sum_lm_{q_W+1}(\nu^l)\Big)$;
\item[(ii)] $\displaystyle x\cdot b^N_i(x,\nu;\theta)\le C\Big(1+|x|^2+|x|\sum_lm_{q_W+1}(\nu^l)\Big)$.
\end{enumerate}
The same holds for $b_i$.
\end{corollary}
\begin{proof}
    See Appendix~\ref{app:growth}.
\end{proof}
Proposition~\ref{prop:drift} and Corollary~\ref{cor:growth} hold verbatim for the limiting drift $b_i$, since their proofs use only $a^N_l\le1$ and $\sum_l a^N_l = 1$, and also $a_l\le1$ and $\sum_l a_l = 1$. In particular
\begin{equation}
\label{eq:lip-limit}
    \big(b_i(x,\nu;\boldsymbol{\theta})-b_i(y,\nu;\boldsymbol{\theta})\big)\cdot(x-y) \leq C_L|x-y|^2, \qquad |b_i(x,\nu;\boldsymbol{\theta})| \leq C\Big(1 + |x|^{\bar p} + \sum^M_{l=1} m_{q_W+1}(\nu^l)\Big).
\end{equation}
These assumptions give strong well-posedness of the interacting particle system and of the McKean--Vlasov system (Propositions~\ref{prop:IPS-strong} and~\ref{prop:MV}). For the regularity of these experiments we need the log-likelihood and Fisher information to be well defined hence we need the following regarding the smoothness of each $b_i$.
\begin{assumption}\label{ass:theta}
The maps $\theta\mapsto\nabla V_{i,r}(x;\theta)$ and $\theta\mapsto\nabla W_{i,s,l}(x;\theta)$
are twice continuously differentiable on $\Theta$, and there exist $q\ge1$ and $C>0$
such that, for all $\theta\in\Theta$, all $x,y$ and all $a,b\in\{1,\dots,p\}$,
\[
\begin{aligned}
|\partial_{\theta_a}\nabla V_{i,r}(x;\theta)|+|\partial^2_{\theta_a\theta_b}\nabla V_{i,r}(x;\theta)|&\le C(1+|x|^q),\\
|\partial_{\theta_a}\nabla W_{i,s,l}(x;\theta)|+|\partial^2_{\theta_a\theta_b}\nabla W_{i,s,l}(x;\theta)|&\le C(1+|x|^q),\\
|\partial_{\theta_a}\nabla V_{i,r}(x;\theta)-\partial_{\theta_a}\nabla V_{i,r}(y;\theta)|&\le C\big(1+|x|^q+|y|^q\big)|x-y|,\\
|\partial_{\theta_a}\nabla W_{i,s,l}(x;\theta)-\partial_{\theta_a}\nabla W_{i,s,l}(y;\theta)|&\le C\big(1+|x|^q+|y|^q\big)|x-y| .
\end{aligned}
\]
\end{assumption}
\noindent The last line allows polynomial kernels: for $\nabla W_{ii}(x;\theta)=\alpha_{ii}x+\beta_{ii}|x|^2x$, $\partial_{\beta_{ii}}\nabla W_{ii}(x)=|x|^2x$ is not Lipschitz but satisfies the weighted bound with $q=2$.
\noindent Let
\begin{equation}
\label{eq:kappa}
    \kappa(x,\nu) := 1 + |x|^q + \sum^M_{l=1} m_q(\nu^l).
\end{equation}
Then there exists $C > 0$ such that, for all $\boldsymbol{\theta} \in \Theta$,
\begin{equation}
\label{eq:kappa-bound}
    |\partial_{\boldsymbol{\theta}} b^N_i(x,\nu;\boldsymbol{\theta})| + |\partial^2_{\boldsymbol{\theta}} b^N_i(x,\nu;\boldsymbol{\theta})| \leq C\kappa(x,\nu),
\end{equation}
and the same holds for the limiting drift $b_i$.

\begin{lemma}
\label{lem:moments}
    Let Assumptions~\ref{ass:init} and~\ref{ass:potentials} hold. For every $r \geq 1$ and species $i=1,...,M$ we have 
    $$\sup_{\boldsymbol{\theta} \in \Theta} \sup_{t \in [0,T]}\sup_{N \geq 1} \mathbb{E}^N_{\boldsymbol{\theta}}\big[|X^{i,k}_t|^r\big] < \infty$$ for all $k=1,...,N_i$ where $X^{i,k}_t$ is governed by \eqref{eq:IPS}. Moreover for $\overline X^i_t$ governed by \eqref{eq:MF-SDE}, we have that
    $$\sup_{\boldsymbol{\theta} \in \Theta} \sup_{t \in [0,T]} \overline{\mathbb{E}}_{\boldsymbol{\theta}} [|\overline X^i_t |^{r}] = \sup_{\boldsymbol{\theta} \in \Theta} \sup_{t \in [0,T]} \int_{\mathbb{R}^{d_i}} |x|^r \mu^{i,\boldsymbol{\theta}}_t(dx) < \infty $$
\end{lemma}
\begin{proof}
    See Appendix~\ref{app:moments}. The second statement is proved together with Proposition~\ref{prop:MV}.
\end{proof}
So every particle from the interacting particle system and mean-field models has moments that are uniformly bounded in $\boldsymbol{\theta},t,N$. The same holds for the moments of the empirical measures: by Jensen's inequality and exchangeability within species, for every $q, r \geq 1$,
$$\mathbb{E}\big[m_q(\mu^{l,N}_t)^r\big] \;\leq\; \mathbb{E}\big[m_{qr}(\mu^{l,N}_t)\big] \;=\; \mathbb{E}\big[|X^{l,1}_t|^{qr}\big],$$
which is bounded uniformly in $\boldsymbol{\theta}, t, N$ by the first part of the lemma.
\begin{equation}
\label{eq:Kr}
    K_r := \sup_{\boldsymbol{\theta} \in \Theta} \Big( \sup_{N \geq 1} \sup_{t \leq T} \max_{i,k} \mathbb{E}^N_{\boldsymbol{\theta}}\big[\kappa(X^{i,k}_t,\mu^N_t)^r\big] + \sup_{t \leq T} \max_i \int_{\mathbb{R}^{d_i}} \kappa(x,\mu^{\boldsymbol{\theta}}_t)^r \, \mu^{i,\boldsymbol{\theta}}_t(dx) \Big) < \infty .
\end{equation}
Under $\mathbb{P}^N_\theta$ the canonical process solves \eqref{eq:IPS}, and its drift is a continuous
function of the path. Hence $\int_0^T|b^N_i(X^{i,k}_t,\mu^N_t;\theta)|^2dt<\infty$ almost
surely, both under $\mathbb{P}^N_\theta$ and under $\mathbb{W}^N$. For processes of diffusion type with
constant non-degenerate diffusion coefficient, this two-sided finiteness implies that
$\mathbb{P}^N_\theta$ and $\mathbb{W}^N$ are equivalent, with density given by the Girsanov formula \eqref{eq:girsanov-density}
\cite[Chapter~7]{LiptserShiryaev2001_I}. No growth condition on the drift is needed beyond
the existence of a non-exploding solution (Proposition~\ref{prop:IPS-wellposed}). In particular the laws
$\mathbb{P}^N_\theta$, $\theta\in\Theta$, are mutually equivalent, and the log-likelihood is well
defined. The same argument applies to the mean-field laws $\overline{\mathbb{P}}^i_\theta$, whose drift
$b_i(\cdot,\mu_t;\theta)$ is continuous in $(t,x)$.

\subsection{Regularity and indistinguishability of statistical experiments}
\label{sec:regularity}
\begin{proposition}[Well posedness of the interacting particle system]
\label{prop:IPS-strong}
\label{prop:IPS-wellposed}
Let $\mathcal C^N=\prod_{i=1}^M C\big([0,T],(\mathbb R^{d_i})^{N_i}\big)$ have the natural
filtration $\mathcal F^N_t=\sigma(X^N_s:0\le s\le t)$. Let $B^{i,k}$, $1\le i\le M$,
$1\le k\le N_i$ and $X^{i,k}_0$ independent random variables,
independent of the $B^{i,k}$, with $X^{i,k}_0\sim\mu^i_0$. Assume that Assumptions~\ref{ass:init} and~\ref{ass:potentials} hold
and fix $\boldsymbol\theta\in\Theta$. Then the interacting particle system \eqref{eq:IPS} has a unique
strong solution on $[0,T]$. Moreover, there exists a probability measure
$\mathbb P^N_{\boldsymbol\theta}$ on $(\mathcal C^N,\mathcal F^N_T)$ under which the canonical
process solves \eqref{eq:IPS}.
\end{proposition}

\begin{proof}
See Appendix \ref{app:StrongSolIPS}
\end{proof}

\begin{proposition}[Well-posedness of the McKean--Vlasov system]
\label{prop:MV}
Let $\mathcal C=\prod_{i=1}^M C([0,T],\mathbb R^{d_i})$ have the natural filtration
$\mathcal F_t=\sigma(\overline X^i_s:0\le s\le t,\ 1\le i\le M)$. Let $B^i$, $1\leq i \leq M$ and $\overline X^i_0$ independent random
variables, with $\overline X^i_0\sim\mu^i_0$. Assume that Assumptions~\ref{ass:init} and~\ref{ass:potentials} hold and fix $\boldsymbol\theta\in\Theta$. Then the McKean--Vlasov system \eqref{eq:MF-SDE},
\begin{equation}\label{eq:MV}
d\overline X^i_t=b_i(\overline X^i_t,\mu_t;\boldsymbol\theta)\,dt+\sigma_i\,dB^i_t,\qquad
\mu^l_t=\mathrm{Law}(\overline X^l_t),\qquad 1\le i,l\le M,
\end{equation}
has a unique strong solution among processes with
$\sup_{t\le T}\mathbb E|\overline X^i_t|^{2q_W+2}<\infty$ for every $i$. Moreover, there exists a probability measure
$\overline{\mathbb P}_{\boldsymbol\theta}=\bigotimes_{i=1}^M\overline{\mathbb P}^i_{\boldsymbol\theta}$
on $(\mathcal C,\mathcal F_T)$ under which the canonical process solves the McKean-Vlasov
system.
\end{proposition}

\begin{proof}
See Appendix \ref{app:StrongSolMV}
\end{proof}

\begin{remark}[Frozen equation]\label{rem:frozen}
Usually, the McKean--Vlasov drift is time-dependent in the drift. Let
Assumptions~\ref{ass:init}--\ref{ass:potentials} hold, fix $\boldsymbol\theta\in\Theta$, and let
$\nu\in C([0,T];\mathcal P_2^M)$ with $\sup_{t\le T}m_{2q_W+2}(\nu^l_t)<\infty$ for every $l$.
Then the frozen equation
\begin{equation}\label{eq:frozen}
dY^i_t=b_i(Y^i_t,\nu_t;\boldsymbol\theta)\,dt+\sigma_i\,dB^i_t,\qquad Y^i_0=\overline X^i_0,
\end{equation}
has a unique strong solution $Y^{\nu,i}=F^\nu_i(\overline X^i_0,B^i)$, where $F^\nu_i$ is a
measurable map; in particular, uniqueness in law holds. Moreover
$\sup_{t\le T}\mathbb E|Y^{\nu,i}_t|^r<\infty$ for every $r\ge1$. This follows from Lemma~\ref{lem:additive}, and is Step~1 of the proof of Proposition~\ref{prop:MV}. 
\end{remark}

Now in a similar fashion to \cite{dellamaestra2022lanpropertymckeanvlasovmodels} we will investigate the regularity of statistical experiments which is given by 
\begin{definition}
    The dominated experiment $\mathcal{E}_N = ( \mathcal{C}^N, \mathcal{F}^N_T, (\mathbb{P}^N_{\boldsymbol{\theta}})_{\boldsymbol{\theta} \in \Theta})$ is regular if for every $\boldsymbol{\theta} \in \Theta$: 
    \begin{enumerate}
        \item{The log-likelihood $\ell^N(\cdot;\boldsymbol{\theta})$ is differentiable almost surely}
        \item{The score $\dot\ell^N_{\boldsymbol{\theta}} = \nabla_{\boldsymbol{\theta}} \ell^N(\cdot ;\boldsymbol{\theta})$ is continuous in quadratic mean, i.e. $\mathbb{E}^N_{\boldsymbol{\theta}}[|\dot\ell^N_{\boldsymbol{\theta}+\boldsymbol{h}}- \dot\ell^N_{\boldsymbol{\theta}}|^2] \rightarrow 0$ as $\boldsymbol{h} \rightarrow 0$}
        \item{The Fisher information given in expression \eqref{eq:Fisher-IPS} is finite.}
    \end{enumerate}
\end{definition}
\begin{proposition}\label{prop:regular}
    Let Assumptions~\ref{ass:init}--\ref{ass:theta} hold. Then the multi-species experiment \eqref{eq:experiment-IPS} is regular for every $N$.
\end{proposition}
\begin{proof}
    See Appendix \ref{app:RegExperiment}
\end{proof}
We now compare the interacting experiment $\mathcal{E}_N$ with the product mean-field experiment $\mathcal{G}_N$. Recall that $\overline{\mathbb{P}}^{N}_{\boldsymbol{\theta}} =  \otimes^M_{i=1} (\overline{\mathbb{P}}^i_{\boldsymbol{\theta}})^{\otimes N_i}$ is the law of $\mathcal{G}_N$. The comparison rests on two tools: pairwise centring (Lemma~\ref{lem:pairwise}), which controls the drift of independent mean-field copies evaluated at their own empirical measures, and the synchronous coupling of Proposition~\ref{prop:chaos}. Neither uses a rate of convergence of empirical measures in a Wasserstein distance. Such rates are dimension-sensitive, and enter in the following Proposition.

\begin{proposition}[Propagation of chaos by synchronous coupling]\label{prop:chaos}
Let Assumptions~\ref{ass:init}--\ref{ass:potentials} hold, let $N_i/N\to a_i>0$ for every $i$ and fix $\theta\in\Theta$. For $X^{i,k}_0 \sim \mu^i_0$ let
\begin{itemize}
\item $X^N$ be the strong solution of the IPS \eqref{eq:IPS},
$dX^{i,k}_t=b^N_i(X^{i,k}_t,\mu^N_t;\theta)\,dt+\sigma_i\,dB^{i,k}_t$, given by
Proposition~\ref{prop:IPS-strong}, so that $\mathrm{Law}(X^N)=\mathbb{P}^N_\theta$,
\item $\overline X^{i,k}$ be the strong solution of the frozen equation with the same
noise and initial condition,
\begin{equation}\label{eq:coupling}
d\overline X^{i,k}_t=b_i(\overline X^{i,k}_t,\mu_t;\theta)\,dt+\sigma_i\,dB^{i,k}_t,\qquad
\overline X^{i,k}_0=X^{i,k}_0,
\end{equation}
with empirical measures $\overline\mu^{l,N}_t:=N_l^{-1}\sum_j\delta_{\overline X^{l,j}_t}$ and
$\overline\mu^N_t:=(\overline\mu^{1,N}_t,\dots,\overline\mu^{M,N}_t)$.
\end{itemize}
Let $\varepsilon_N$ be as in Lemma~\ref{lem:pairwise} and
\[
r_d(n):=\begin{cases}n^{-1/2},&d\le3,\\ n^{-1/2}\log(1+n),&d=4,\\ n^{-2/d},&d\ge5.\end{cases}
\]
Then, with $C$ independent of $N$, $t$ and $\theta$:
\begin{enumerate}
\item[(a)] the $\overline X^{i,k}$ are independent over $(i,k)$, and $\overline X^{i,k}$
has the law of species $i$ of the McKean--Vlasov solution. In particular
$\mathrm{Law}(\overline X^{i,k}_t)=\mu^i_t$.
\item[(b)] 
$\displaystyle\sup_{t\le T}\max_{i,k}\mathbb E|X^{i,k}_t-\overline X^{i,k}_t|^2\le C\Big(\frac1N+\varepsilon_N^2\Big)$.
\item[(c)] $\displaystyle\sup_{t\le T}\mathbb E\,\mathcal W_2^M(\mu^N_t,\mu_t)^2\le C\Big(\sum_lr_{d_l}(N_l)+\varepsilon_N^2\Big)$.
\item[(d)] 
$\displaystyle\sup_{t\le T}\mathbb E\,\mathcal W_2^M(\mu^N_t,\mu_t)^4\longrightarrow0$.
\item[(e)] if $d_i=1$ for every species $i$ whose self-interaction has a polynomial part
($g_i\not\equiv0$), then
$\displaystyle\sup_{t\le T}\max_{i,k}\mathbb E|X^{i,k}_t-\overline X^{i,k}_t|^4\le C\Big(\frac1N+\varepsilon_N^2\Big)^2$.
In particular this holds in every dimension when all interactions are Lipschitz.
\end{enumerate}
In particular the left sides of (b)--(e) tend to $0$, and
\begin{equation}\label{eq:poc-vanishing}
\int_0^T\mathbb E\,\mathcal W^M_2(\mu^N_t,\mu_t)^2\,dt\longrightarrow0 .
\end{equation}
\end{proposition}

\begin{proof}
The idea, due to \cite{Sznitman1991}, is to couple each interacting particle to an
independent McKean--Vlasov copy driven by the same noise, and to show that the two
stay close.

\emph{Step 1: part (a).}
By Remark \ref{rem:frozen} with $\nu=\mu$, equation \eqref{eq:coupling} has a
unique strong solution $\overline X^{i,k}=F^\mu_i(X^{i,k}_0,B^{i,k})$. The pairs
$(X^{i,k}_0,B^{i,k})$ are independent over $(i,k)$, hence so are the $\overline X^{i,k}$.
The McKean--Vlasov solution of species $i$ also solves \eqref{eq:frozen} with
$\nu=\mu$, so uniqueness in law identifies the law of $\overline X^{i,k}$.

\emph{Step 2: part (b), by Gronwall's lemma.}
Let $D^{i,k}_t:=X^{i,k}_t-\overline X^{i,k}_t$. The noise and initial condition cancel, so
$D^{i,k}$ is differentiable in $t$, with $D^{i,k}_0=0$ and
\[
\begin{aligned}
\frac{d}{dt}D^{i,k}_t
&=\underbrace{F_i(X^{i,k}_t)-F_i(\overline X^{i,k}_t)}_{\text{(I)}}
+\underbrace{G^{N,L}_i(X^{i,k}_t,\mu^N_t)-G^{N,L}_i(\overline X^{i,k}_t,\overline\mu^N_t)}_{\text{(L)}}
+\underbrace{G^{N,P}_i(X^{i,k}_t,\mu^N_t)-G^{N,P}_i(\overline X^{i,k}_t,\overline\mu^N_t)}_{\text{(P)}}\\
&\quad+\underbrace{b^N_i(\overline X^{i,k}_t,\overline\mu^N_t)-b_i(\overline X^{i,k}_t,\mu_t)}_{\text{(II)}} .
\end{aligned}
\]
By Assumption~\ref{ass:potentials}(i), $D^{i,k}_t\cdot\text{(I)}\le L_V|D^{i,k}_t|^2$. Each
Lipschitz-type kernel $w$ acting from species $l$ contributes to (L) the term
$-N^{-1}\sum_j\big[w(X^{i,k}_t-X^{l,j}_t)-w(\overline X^{i,k}_t-\overline X^{l,j}_t)\big]$, of norm
at most $L_W\big(|D^{i,k}_t|+N^{-1}\sum_j|D^{l,j}_t|\big)$. Hence
$|\text{(L)}|\le C\big(|D^{i,k}_t|+N^{-1}\sum_{l,j}|D^{l,j}_t|\big)$. The polynomial term is
$\text{(P)}=-N^{-1}\sum_{j}\big[g_i(X^{i,k}_t-X^{i,j}_t)-g_i(\overline X^{i,k}_t-\overline X^{i,j}_t)\big]$,
and Proposition~\ref{prop:drift}(d), with $x^k=X^{i,k}_t$ and $y^k=\overline X^{i,k}_t$ gives
path by path,
\[
\sum_{k=1}^{N_i}D^{i,k}_t\cdot\text{(P)}\le0 .
\]
By (a), the copies $\overline X^{l,j}$ satisfy the hypotheses of Lemma~\ref{lem:pairwise}, so
$\mathbb E|\text{(II)}|^2\le C(1/N+\varepsilon_N^2)$. Summing over the particles of species $i$,
and using Young's and Jensen's inequalities,
\[
\frac{d}{dt}\frac1{N_i}\sum_k|D^{i,k}_t|^2\le C\Big(\frac1{N_i}\sum_k|D^{i,k}_t|^2+\sum_l\frac1{N_l}\sum_j|D^{l,j}_t|^2\Big)+\frac1{N_i}\sum_k|\text{(II)}^{i,k}|^2 .
\]
Set $e_N(t):=\max_i N_i^{-1}\sum_k\mathbb E|D^{i,k}_t|^2$, which is finite by
Lemma~\ref{lem:moments}. Taking expectations, we obtain
\[
e_N(t)\le A\int_0^te_N(u)\,du+A\Big(\frac1N+\varepsilon_N^2\Big),\qquad t\le T,
\]
with $A$ independent of $N$, and Gronwall's lemma bounds $e_N$. Finally, the joint law of
$(X^{i,k},\overline X^{i,k})_{k\le N_i}$ is exchangeable within each species. Both processes
are measurable functions of the i.i.d.\ inputs $(X^{i,k}_0,B^{i,k})$ that commute with
permutations within a species, by pathwise uniqueness (Proposition~\ref{prop:IPS-strong} and
Remark \ref{rem:frozen}). Hence $\mathbb E|D^{i,k}_t|^2=N_i^{-1}\sum_{k'}\mathbb E|D^{i,k'}_t|^2\le e_N(t)$
for every $k$, which is (b). This argument follows \cite[Proposition~3.2]{duong2018coupled},
where (b) is proved for two species in dimension one (their Remark~3.3), and
\cite[Theorem~2.8]{chen2025superlinear}.

\emph{Step 3: The i.i.d.\ empirical measures converge at rate $r_d$.}
Fournier--Guillin \cite[Theorem~1]{FournierGuillin2015}, with $p=2$ and $q=6$, gives
for the empirical measure $\nu_n$ of $n$ i.i.d.\ samples from
$\nu\in\mathcal P(\mathbb R^d)$:
\[
\mathbb E\,\mathcal W_2(\nu_n,\nu)^2\le C_d\Big(\int|x|^6\nu(dx)\Big)^{1/3}r_d(n),
\]
where the extra term $n^{-2/3}$ in their bound has been absorbed into $r_d(n)$. By (a),
the $\overline X^{l,j}_t$ are i.i.d.\ with law $\mu^l_t$, which has bounded sixth moments
in $t$ by lemma \ref{lem:moments}. Hence
\[
\overline\eta_N:=\sup_{t\le T}\sum_l\mathbb E\,\mathcal W_2(\overline\mu^{l,N}_t,\mu^l_t)^2\le C\sum_lr_{d_l}(N_l).
\]

\emph{Step 4: Parts (c) and (d).}
The measure $N_l^{-1}\sum_j\delta_{(X^{l,j}_t,\overline X^{l,j}_t)}$ couples $\mu^{l,N}_t$ and
$\overline\mu^{l,N}_t$, so
$\mathcal W^M_2(\mu^N_t,\overline\mu^N_t)^2\le\sum_lN_l^{-1}\sum_j|D^{l,j}_t|^2$. By the triangle
inequality and Steps 2--3,
\[
\mathbb E\,\mathcal W_2^M(\mu^N_t,\mu_t)^2\le2Me_N(t)+2\overline\eta_N
\le C\Big(\sum_lr_{d_l}(N_l)+\varepsilon_N^2\Big),
\]
using $1/N\le C\,r_{d_l}(N_l)$, which is (c). For (d), Jensen's inequality gives
$\mathcal W^M_2(\mu^N_t,\overline\mu^N_t)^4\le M\sum_lN_l^{-1}\sum_j|D^{l,j}_t|^4$, and
$\mathbb E|D^{l,j}_t|^4\le\big(\mathbb E|D^{l,j}_t|^2\big)^{1/2}\big(\mathbb E|D^{l,j}_t|^6\big)^{1/2}\to0$
uniformly in $t$, by (b) and Lemma~\ref{lem:moments}. Moreover
$\mathcal W^M_2(\overline\mu^N_t,\mu_t)^4\le M\sum_l\mathcal W_4(\overline\mu^{l,N}_t,\mu^l_t)^4$, since
$\mathcal W_2\le\mathcal W_4$. \cite[Theorem~1]{FournierGuillin2015} with $p=4$ and $q=12$
bounds $\mathbb E\,\mathcal W_4(\overline\mu^{l,N}_t,\mu^l_t)^4$ by a constant times
$m_{12}(\mu^l_t)^{1/3}$ times a rate that tends to $0$ as $N_l\to\infty$, in every
dimension. The twelfth moments are bounded uniformly in $t$, which gives (d). The final claim
\eqref{eq:poc-vanishing} follows from (c), $\varepsilon_N\to0$ and $N_l\to\infty$.

\emph{Step 5: part (e).} Apply the computation of Step~2 to $|D^{i,k}_t|^4$, whose time
derivative is $4|D^{i,k}_t|^2D^{i,k}_t\cdot\frac{d}{dt}D^{i,k}_t$. The terms (I) and (L)
contribute at most $C\big(|D^{i,k}_t|^4+\sum_lN_l^{-1}\sum_j|D^{l,j}_t|^4\big)$, by Jensen's and Young's inequality.
The term (II) contributes at most $3|D^{i,k}_t|^4+|\text{(II)}|^4$ by Young's inequality, and
$\mathbb E|\text{(II)}|^4\le C(1/N+\varepsilon_N^2)^2$ by Lemma~\ref{lem:pairwise} with $r=2$. For
the term (P), which is present only if $d_i=1$, write $u^k:=D^{i,k}_t$,
$a_{kj}:=X^{i,k}_t-X^{i,j}_t$ and $b_{kj}:=\overline X^{i,k}_t-\overline X^{i,j}_t$, so that
$a_{kj}-b_{kj}=u^k-u^j$. As $g_i$ is odd, exchanging $k$ and $j$ gives
\[
\sum_{k,j}(u^k)^3\big(g_i(a_{kj})-g_i(b_{kj})\big)=\frac12\sum_{k,j}\big((u^k)^3-(u^j)^3\big)\big(g_i(a_{kj})-g_i(b_{kj})\big)\ge0,
\]
because in dimension one $g_i$ is nondecreasing, so $g_i(a_{kj})-g_i(b_{kj})$ has the sign of
$a_{kj}-b_{kj}=u^k-u^j$, which is the sign of $(u^k)^3-(u^j)^3$. Hence the term (P)
contributes nonpositively after summing over $k$, and Gronwall's lemma applied to
$\max_iN_i^{-1}\sum_k\mathbb E|D^{i,k}_t|^4$, followed by exchangeability, gives (e). This is
the argument of \cite[Proposition~3.4 and Remark~3.5]{duong2018coupled}.
\end{proof}

\begin{remark}\label{rem:chaos-rates}
Part~(b) is dimension-free because the interaction is pairwise
(Lemma~\ref{lem:pairwise}) and the polynomial self-interaction only enters through the sign
of Proposition~\ref{prop:drift}(d). For one species with superlinear interactions,
\cite[Theorem~2.8]{chen2025superlinear} obtains the dimension-dependent rate
$\mathbb E|X^{i,N}_t-\overline X^i_t|^2\le C N^{-1/2}$ for $d<4$, and $CN^{-2/(d+4)}$ for $d>4$,
because their general measure dependence forces them through
$\mathcal W_2(\overline\mu^N_t,\mu_t)$; their numerical experiments (their Section~3.5)
indicate the rate $N^{-1}$ in every dimension. For drifts whose measure dependence is
through convolutions only, as here, (b) establishes this rate. Part~(c) concerns the
empirical measure itself, and its dependence on the dimension through $r_d$ is that of
i.i.d.\ samples. Section~\ref{sec:Theory} uses only the qualitative conclusions (b)--(d) and the rates in
(b) and (e) are what Proposition~\ref{prop:entropy} needs.
\end{remark}

\begin{proposition}[Indistinguishability of the IPS and the mean-field model]\label{prop:entropy}
Let Assumptions~\ref{ass:init}--\ref{ass:potentials} hold, let $N_i/N\to a_i>0$ for every $i$, and assume
$\sup_NN\varepsilon_N^2<\infty$. Let
$ \overline{\mathbb{P}}^N_\theta=\bigotimes_i(\overline{\mathbb{P}}^i_\theta)^{\otimes N_i}$ be the law of the product
mean-field experiment $\mathcal G_N$. Then, with $C$ independent of $N$ and $\theta$:
\begin{enumerate}
\item[(i)]
$D_{KL}\big(\overline{\mathbb{P}}^N_\theta\,\big\|\,\mathbb{P}^N_\theta\big)\le C(1+N\varepsilon_N^2)$, 
\item[(ii)] if $d_i=1$ for every species $i$ whose self-interaction has a polynomial part
(in particular, in every dimension when all interactions are Lipschitz), also
$D_{KL}\big(\mathbb{P}^N_\theta\,\big\|\,\overline{\mathbb{P}}^N_\theta\big)\le C(1+N\varepsilon_N^2)$, so that
\begin{equation}\label{eq:entropy}
\sup_{N\ge1}\sup_{\theta\in\Theta}\Big(D_{KL}\big(\overline{\mathbb{P}}^N_\theta\,\big\|\,\mathbb{P}^N_\theta\big)
+D_{KL}\big(\mathbb{P}^N_\theta\,\big\|\,\overline{\mathbb{P}}^N_{\theta}\big)\Big)<\infty .
\end{equation}
\end{enumerate}
\end{proposition}

\begin{proof}
\emph{Step 1: both divergences are expected drift discrepancies.}
Under $\mathbb{P}^N_\theta$ particle $(i,k)$ has drift $b^N_i(x^{i,k}_t,\mu^N_t;\theta)$, and under
$\overline{\mathbb{P}}^N_\theta$ it has drift $b_i(x^{i,k}_t,\mu_t;\theta)$, with the same noise
$\sigma_i$ and the same initial laws. Both laws are equivalent to $\mathbb{W}^N$
(Section~\ref{sec:assumptions}). For $(P,Q)$ equal to $(\mathbb{P}^N_\theta,\overline{\mathbb{P}}^N_\theta)$ or
$(\overline{\mathbb{P}}^N_\theta,\mathbb{P}^N_\theta)$, Girsanov's theorem writes $\log(dP/dQ)$ under $P$ as a
stochastic integral against the $P$-Brownian motions, which has mean zero by the
moment bounds of Lemma~\ref{lem:moments}, plus one half of its bracket. Hence
\[
D_{KL}(P\,\|\,Q)=\frac12\sum_{i,k}\frac1{\sigma_i^2}\int_0^T
\mathbb E_P\big|b^N_i(X^{i,k}_t,\mu^N_t;\theta)-b_i(X^{i,k}_t,\mu_t;\theta)\big|^2\,dt .
\]

\emph{Step 2: the product law .}
Under $\overline{\mathbb{P}}^N_\theta$ the canonical particles are independent, with
$\mathrm{Law}(X^{i,k}_t)=\mu^i_t$. Lemma~\ref{lem:pairwise} therefore bounds each
integrand by $C(1/N+\varepsilon_N^2)$. Summing over the $N$ particles,
\[
D_{KL}(\overline{\mathbb{P}}^N_\theta\,\|\,\mathbb{P}^N_\theta)\le C(1+N\varepsilon_N^2).
\]

\emph{Step 3: the interacting law , under the hypothesis of (ii).}
Compute the expectation under $\mathbb{P}^N_\theta$ on the coupling space of
Proposition~\ref{prop:chaos}. At the same point $X^{i,k}$ the confining parts cancel, so
only interaction parts remain, and we split
\[
\begin{aligned}
b^N_i(X^{i,k},\mu^N)-b_i(X^{i,k},\mu)
&=\big[G^N_i(X^{i,k},\mu^N)-G^N_i(\overline X^{i,k},\overline\mu^N)\big]
+\big[b^N_i(\overline X^{i,k},\overline\mu^N)-b_i(\overline X^{i,k},\mu)\big]\\
&\quad+\big[G_i(\overline X^{i,k},\mu)-G_i(X^{i,k},\mu)\big],
\end{aligned}
\]
where the middle bracket again has cancelling confining parts. By
Lemma~\ref{lem:pairwise}, the middle bracket has mean square at most
$C(1/N+\varepsilon_N^2)$. The Lipschitz-type parts of the first and third brackets are at
most $C\big(|D^{i,k}_t|+\sum_lN_l^{-1}\sum_j|D^{l,j}_t|\big)$, as in the proof of
Proposition~\ref{prop:chaos}(b). The polynomial parts carry a polynomial weight: by (P3) and
Proposition~\ref{prop:drift}(c), they are at most
\[
\frac CN\sum_j w^{i,kj}_t\big(|D^{i,k}_t|+|D^{i,j}_t|\big),\qquad
w^{i,kj}_t:=1+|X^{i,k}_t|^{q_W}+|X^{i,j}_t|^{q_W}+|\overline X^{i,k}_t|^{q_W}+|\overline X^{i,j}_t|^{q_W}+m_{q_W}(\mu^i_t).
\]
By Jensen's and the Cauchy--Schwarz inequalities, the mean square of this term is at most
$C\sup_{j}\big(\mathbb E(w^{i,kj}_t)^4\big)^{1/2}\sup_{l,j}\big(\mathbb E|D^{l,j}_t|^4\big)^{1/2}$.
The weights have bounded moments by Lemma~\ref{lem:moments}, and
$\big(\mathbb E|D^{l,j}_t|^4\big)^{1/2}\le C(1/N+\varepsilon_N^2)$ by
Proposition~\ref{prop:chaos}(e). This is the only place where the hypothesis of (ii) is used.
Hence each integrand is at most $C(1/N+\varepsilon_N^2)$, and summing over the $N$ particles
gives $D_{KL}(\mathbb{P}^N_\theta\|\overline{\mathbb{P}}^N_\theta)\le C(1+N\varepsilon_N^2)$. In dimension $d\ge2$
with superlinear kernels, Proposition~\ref{prop:chaos}(b) gives only
$\mathbb E|D^{l,j}_t|^4\to0$ which does not suffice.
\end{proof}

\begin{remark}\label{rem:entropy}
(i) \emph{Why the bound is dimension-free.} The interaction in \eqref{eq:model} is pairwise, so
replacing $\mu_t$ by the empirical measure of independent copies produces an average
of conditionally centred terms (Lemma~\ref{lem:pairwise}). No rate for
$\mathcal W_2(\overline\mu^{l,N}_t,\mu^l_t)$ is needed. Such rates are dimension-sensitive and
enter only Proposition~\ref{prop:chaos}(c). The bound on
$D_{KL}(\overline{\mathbb{P}}^N_\theta\|\mathbb{P}^N_\theta)$ follows
\cite[Proposition~10]{dellamaestra2022lanpropertymckeanvlasovmodels}, with the weights $a^N_l$ and
polynomial kernels added, and holds in every dimension. The reverse divergence uses the
coupling and, for superlinear kernels, the $L^4$ rate of Proposition~\ref{prop:chaos}(e)
which we prove in dimension one.

(ii) \emph{The condition $\sup_NN\varepsilon_N^2<\infty$.} The product law uses the
limiting proportions $a_l$ and the interacting law uses $N_l/N$. Each particle
therefore sees a drift discrepancy of order $\varepsilon_N$, and the $N$ particles
together contribute $N\varepsilon_N^2$ to both divergences. If $\sqrt N\varepsilon_N\to\infty$
the bounds of Proposition~\ref{prop:entropy} are no longer uniform in $N$, and we expect the two laws to separate. The condition holds, for example, when
$N_i=\lfloor a_iN\rfloor$. It is not needed for the
LAN results of Section~\ref{sec:Theory}, which require only $\varepsilon_N\to0$.

(iii) \emph{Bounded, not vanishing.} The divergences stay bounded but do not tend to
zero in general. Proposition~\ref{prop:entropy} therefore gives contiguity
(Corollary~\ref{cor:contiguity}) rather than asymptotic equivalence, and it does not
transfer local asymptotics (Remark~\ref{rem:frozen-law}).
\end{remark}

\begin{corollary}[Mutual contiguity of the IPS and mean-field models]\label{cor:contiguity}
Under the hypotheses of Proposition~\ref{prop:entropy}, for every sequence
$(\theta_N)\subset\Theta$ and every sequence of events $A_N$, in every dimension,
$\mathbb{P}^N_{\theta_N}(A_N)\to0$ implies $\overline{\mathbb{P}}^N_{\theta_N}(A_N)\to0$. Under the hypothesis of
Proposition~\ref{prop:entropy}(ii), the laws $\mathbb{P}^N_{\theta_N}$ and $\overline{\mathbb{P}}^N_{\theta_N}$ are
mutually contiguous:
\begin{equation}\label{eq:contiguity}
\mathbb{P}^N_{\theta_N}(A_N)\to0\iff\overline{\mathbb{P}}^N_{\theta_N}(A_N)\to0 .
\end{equation}
\end{corollary}

\begin{proof}
Let $K$ bound the divergences of Proposition~\ref{prop:entropy}. For probability measures $P,Q$ and an event $A$, the
data-processing inequality applied to the indicator of $A$, together with
$(1-p)\log(1-p)\ge-\log2$, gives
\[
D_{KL}(P\,\|\,Q)\ge P(A)\log\frac{P(A)}{Q(A)}-\log2 .
\]
Suppose $\mathbb{P}^N_{\theta_N}(A_N)\to0$ but $\overline{\mathbb{P}}^N_{\theta_N}(A_N)\ge c>0$ along a
subsequence. The inequality with $(P,Q)=(\overline{\mathbb{P}}^N_{\theta_N},\mathbb{P}^N_{\theta_N})$ gives
$K\ge c\log\big(c/\mathbb{P}^N_{\theta_N}(A_N)\big)-\log2\to\infty$ which is a contradiction. this uses only
Proposition~\ref{prop:entropy}(i). The reverse implication is identical with the roles of
the two laws exchanged, and uses Proposition~\ref{prop:entropy}(ii).
\end{proof}

\begin{remark}[Interpretation]\label{rem:interpretation}
Equation \eqref{eq:contiguity} says that an event which becomes vanishingly rare under
the interacting system also becomes vanishingly rare under the mean-field system, and
vice versa. So no sequence of tests based on the observed trajectories can decide
between the two systems with both error probabilities tending to zero. Convergence in
probability and tightness therefore transfer between the two laws at a common
parameter. This is weaker than asymptotic equivalence in total variation but the two experiments are mutually contiguous at each parameter despite their different LAN informations. (Remark~\ref{rem:frozen-law}). For super-linear self-interactions in dimension $d\ge2$ only the first implication is proved, that is, an event that is rare for the interacting system is rare for the mean-field system.
\end{remark}

\begin{corollary}[Propagation of chaos for finite-dimensional marginals]\label{cor:marginals}
Under the hypotheses of Proposition~\ref{prop:entropy}(ii), fix $n=(n_1,\dots,n_M)$ with
$n_i\ge1$, let $\Pi_n$ be the projection onto the first $n_i$ particles of each
species, and let $R^n_\theta:=\bigotimes_i(\overline{\mathbb{P}}^i_\theta)^{\otimes n_i}$. Then, for all $N$
with $N_i\ge n_i$ for every $i$,
\[
\sup_{\theta\in\Theta}D_{KL}\big(\mathrm{Law}_{\mathbb{P}^N_\theta}(\Pi_nX^N)\,\big\|\,R^n_\theta\big)\le C\max_i\frac{n_i}{N_i},
\]
\[
\sup_{\theta\in\Theta}\sup_A\big|\mathrm{Law}_{\mathbb{P}^N_\theta}(\Pi_nX^N)(A)-R^n_\theta(A)\big|\le C\max_i\Big(\frac{n_i}{N_i}\Big)^{1/2}.
\]
Any fixed finite collection of particles thus behaves asymptotically like independent
copies of the mean-field system.
\end{corollary}

\begin{proof}
\emph{Superadditivity} If $R=R_1\otimes R_2$ on a product of Polish spaces and $P$ has
marginals $P_1,P_2$, the chain rule and the convexity of $D_{KL}(\cdot\,\|\,R_2)$ give
\[
D_{KL}(P\|R)=D_{KL}(P_1\|R_1)+\int D_{KL}\big(P(\cdot\,|\,x_1)\,\big\|\,R_2\big)\,P_1(dx_1)
\ge D_{KL}(P_1\|R_1)+D_{KL}(P_2\|R_2).
\]

\emph{Exchangeability.} The IPS \eqref{eq:IPS} and its initial law are invariant under
permutations of the particles within each species. By pathwise uniqueness
(Proposition~\ref{prop:IPS-strong}), $\mathbb{P}^N_\theta$ is exchangeable within each species.

So we can split the particles into $m_N:=\min_i\lfloor N_i/n_i\rfloor$ disjoint
groups, each containing $n_i$ particles of species $i$, together with the remaining
particles. Under $\overline{\mathbb{P}}^N_\theta$ each group has law $R^n_\theta$ and under $\mathbb{P}^N_\theta$
each group has the law of $\Pi_nX^N$, by exchangeability. Superadditivity and
Proposition~\ref{prop:entropy}(ii) give
\[
m_N\,D_{KL}\big(\mathrm{Law}_{\mathbb{P}^N_\theta}(\Pi_nX^N)\,\big\|\,R^n_\theta\big)
\le D_{KL}\big(\mathbb{P}^N_\theta\,\big\|\,\overline{\mathbb{P}}^N_\theta\big)\le C .
\]
Since $1/m_N\le2\max_in_i/N_i$, this is the first bound. Pinsker's inequality,
$\sup_A|P(A)-Q(A)|\le\big(D_{KL}(P\|Q)/2\big)^{1/2}$, gives the second.
\end{proof}

\section{Identifiability}
\label{sec:ident}
\begin{definition}[Local identifiability]\label{def:local-ident}
The model is \emph{locally identifiable} at $\boldsymbol\theta_0$ if the Fisher
information $I_{\boldsymbol\theta_0}$ in \eqref{eq:Fisher} is non-singular \cite{Rothenberg1971}.
\end{definition}

\begin{remark}
Since $I_{\boldsymbol\theta_0}$ is the Gram matrix of the sensitivity fields
$\partial_{\theta_j}b_i(x,\mu_t;\boldsymbol\theta_0)$, $j=1,\dots,p$, local
identifiability means that no non-zero perturbation of $\boldsymbol\theta$ leaves the drift
unchanged, to first order, along the law $\mu_t$. 
\end{remark}
Recall that the mean-field drift of species $i$ is
$$
b_i(x,\nu;\boldsymbol\theta)=-\sum_{r=1}^{R_i}\nabla V_{i,r}(x;\boldsymbol\theta)-\sum_{l=1}^Ma_l\sum_{s=1}^{S_{il}}\big(\nabla W_{i,s,l}\star\nu^l\big)(x;\boldsymbol\theta).
$$
Suppose that $\boldsymbol\theta=(\boldsymbol\theta_V,\boldsymbol\theta_W)\in\mathbb R^{p_V}\times\mathbb R^{p_W}$,
where the confining potentials depend only on $\boldsymbol\theta_V$ and the interaction
potentials only on $\boldsymbol\theta_W$, and let $\mu_t$ be the McKean--Vlasov law flow at
$\boldsymbol\theta$. The \emph{sensitivity field} of species $i$ is
$$
G_i(t,x;\boldsymbol\theta):=\partial_{\boldsymbol\theta}b_i(x,\mu_t;\boldsymbol\theta)=\big(G^V_i(t,x),\,G^W_i(t,x)\big)\in\mathbb R^{d_i\times p},
$$
where
$$
G^V_i(t,x)=-\sum_{r=1}^{R_i}\partial_{\boldsymbol\theta_V}\nabla V_{i,r}(x;\boldsymbol\theta),\qquad
G^W_i(t,x)=-\sum_{l=1}^Ma_l\sum_{s=1}^{S_{il}}\big(\partial_{\boldsymbol\theta_W}\nabla W_{i,s,l}\star\mu^l_t\big)(x;\boldsymbol\theta).
$$
For matrix-valued fields $F=(F_i)_{i\le M}$ and $H=(H_i)_{i\le M}$, with
$F_i(t,x)\in\mathbb R^{d_i\times m}$ and $H_i(t,x)\in\mathbb R^{d_i\times n}$, define
$$
\langle F,H\rangle:=\sum_{i=1}^M\frac{a_i}{\sigma_i^2}\int_0^T\!\!\int_{\mathbb R^{d_i}}F_i(t,x)^\top H_i(t,x)\,\mu^i_t(dx)\,dt\ \in\mathbb R^{m\times n},
$$
the Gram matrix in $L^2$ of the measure $\sum_ia_i\sigma_i^{-2}\mu^i_t(dx)\,dt$. Since the noise
levels $\sigma_i$ are known, this is a fixed weighted $L^2$ space. The Fisher information is then
\begin{equation}\label{eq:info-gram}
I(\boldsymbol\theta)=\langle G,G\rangle=\sum_{i=1}^M\frac{a_i}{\sigma_i^2}\int_0^T\!\!\int_{\mathbb R^{d_i}}G_i(t,x)^\top G_i(t,x)\,\mu^i_t(dx)\,dt,
\end{equation}
which at $\boldsymbol\theta=\boldsymbol\theta_0$ is $I_{\boldsymbol\theta_0}$ of \eqref{eq:Fisher}. In block form,
\begin{equation}\label{eq:info-block}
I(\boldsymbol\theta)=\begin{pmatrix}A&B\\ B^\top&C\end{pmatrix},\qquad
A=\langle G^V,G^V\rangle,\quad B=\langle G^V,G^W\rangle,\quad C=\langle G^W,G^W\rangle,
\end{equation}
with $A\in\mathbb R^{p_V\times p_V}$, $B\in\mathbb R^{p_V\times p_W}$ and
$C\in\mathbb R^{p_W\times p_W}$. 

If $A\succ0$, the orthogonal projection of $G^W$ onto the span of the columns of $G^V$ in
this space is $P_{G^V}G^W=G^VA^{-1}B$, and the projected interaction field
$\tilde G^W:=G^W-P_{G^V}G^W$ has Gram matrix
$$
S_W:=\langle\tilde G^W,\tilde G^W\rangle=C-B^\top A^{-1}B .
$$
Symmetrically, if $C\succ0$, then $\tilde G^V:=G^V-G^WC^{-1}B^\top$ has Gram matrix
$S_V:=\langle\tilde G^V,\tilde G^V\rangle=A-BC^{-1}B^\top$.
So these measure the information remaining in each block after removing the information that can be explained by the other. This means the unique information of that block survives. Positive definiteness of each block is the condition that each parameter direction is distinguishable. It tells us that each non-zero parameter perturbation produces a non-zero shift in a direction of the score, so the tangent space generated by the model has full dimension equal to that of the parameter space. This means that distinct local parameter values gives distinct local laws giving local identifiability. Now we extend the orthogonality condition of \cite{pavliotis2025fourierbasedinferencemethodlearning} to a weaker identifiability condition for the multi-species setting. Rather than requiring the subspaces to be orthogonal, we only require that, after projecting out either subspace, the residual directions associated with the other parameter block retain full rank. So if we let $I(\boldsymbol{\theta})$ be given in the forms \eqref{eq:info-gram} and \eqref{eq:info-block}, with $A$ and $C$ Gram matrices. It is well-known that our model \cite{HornJohnson2013} is locally identifiable at $\boldsymbol{\theta}$ iff $$ A \succ 0 \; \textit{and} \; S_W \succ 0$$ Alternatively  the model is also locally identifiable at $\boldsymbol{\theta}$ iff $$ C \succ 0 \; \textit{and } S_V \succ 0$$

One way to interpret this is after projecting interaction sensitivity fields (derivative of the drift w.r.t. interaction parameters) onto the confining sensitivity the fields, the remaining residual fields are linearly independent. Consequently $I(\boldsymbol{\theta}) \succ 0$, and the score has full rank equal to that of the dimension of the parameter space. 

\begin{remark}[Preliminary check]
    Define $G_j = \frac{\partial b}{\partial \theta_j}$. Then a necessary and sufficient condition for local identifiability is 
    $$\dim(\operatorname{span}\{G_1,...,G_p\}) = p$$ If instead 
    $$\dim(\operatorname{span}\{G_1,...,G_p\}) <p$$ then the system is not identifiable.
\end{remark}

\begin{remark}[Practical check on potentials]
    Define 
    \begin{align*}
        \mathcal{T}^V_{\boldsymbol{\theta}} &= \left\{\nabla \partial_{\theta_j} V_{i,r}(X_t;\boldsymbol{\theta})\right\} \\
        \mathcal{T}^W_{\boldsymbol{\theta}} &= \left\{-a_l\big(\nabla \partial_{\theta_j} W_{i,s,l}\star\nu^l\big)(X_t;\boldsymbol{\theta})\right\}
    \end{align*}
   Let $p_{V}, p_{W}$ be the number of parameters respectively for the confining potential and interaction potential. Then necessary and sufficient conditions for the model to be identifiable are
    \begin{enumerate}
        \item {$\dim(\operatorname{span}(\mathcal{T}^V_{\boldsymbol{\theta}})) = p_{V}$}
        \item {$\dim(\operatorname{span}(\mathcal{T}^W_{\boldsymbol{\theta}})) = p_{W}$}
        \item {$\operatorname{span}(\mathcal{T}^V_{\boldsymbol{\theta}}) \cap \operatorname{span}(\mathcal{T}^W_{\boldsymbol{\theta}}) = \{0\}$}
    \end{enumerate}
\end{remark}

We use the Schur complement as it provides structure and can tell us about where identifiability fails and allows us to classify the exact amount of information about the parameters we are able to learn. 

\begin{proposition}\label{prop:schur}
Let $I(\boldsymbol\theta)$ have the block form \eqref{eq:info-block} and assume $A\succ0$.
Then
\[
\operatorname{rank} I(\boldsymbol\theta)=p_V+\operatorname{rank} S_W,
\qquad S_W:=C-B^\top A^{-1}B .
\]
Consequently the interaction block contributes $\tilde p_W:=\operatorname{rank} S_W$
identifiable directions, and the non-identifiable directions form the subspace
\[
\ker I(\boldsymbol\theta)=\bigl\{(-A^{-1}Bz,\ z):\ z\in\ker S_W\bigr\},
\]
of dimension $p_W-\tilde p_W$. Symmetrically, if $C\succ0$ then
$\operatorname{rank} I(\boldsymbol\theta)=p_W+\operatorname{rank} S_V$ with
$S_V:=A-BC^{-1}B^\top$, and
$\ker I(\boldsymbol\theta)=\{(v,\,-C^{-1}B^\top v):\ v\in\ker S_V\}$.
\end{proposition}

\begin{proof}
Multiplying out the right-hand side shows that
\[
\begin{pmatrix}A&B\\ B^\top&C\end{pmatrix}
=\begin{pmatrix}I_{p_V}&0\\ B^\top A^{-1}&I_{p_W}\end{pmatrix}
\begin{pmatrix}A&0\\ 0&S_W\end{pmatrix}
\begin{pmatrix}I_{p_V}&A^{-1}B\\ 0&I_{p_W}\end{pmatrix}.
\]
The outer factors are block triangular with identity diagonal blocks, hence
invertible, so $\operatorname{rank} I(\boldsymbol\theta)=\operatorname{rank} A
+\operatorname{rank} S_W=p_V+\operatorname{rank} S_W$. This is Guttman's rank
additivity formula \cite{HornJohnson2013}. For the kernel, $I(\boldsymbol\theta)(v,z)=0$
means $Av+Bz=0$ and $B^\top v+Cz=0$. The first equation gives $v=-A^{-1}Bz$, and
substituting into the second gives $S_Wz=0$. Conversely, every $z\in\ker S_W$ with
$v=-A^{-1}Bz$ solves both equations. The statement for $C\succ0$ follows by exchanging
the roles of the two blocks.
\end{proof}

\begin{remark}
The subspace $\ker S_W$ consists of the interaction perturbations whose effect on the
drift can be cancelled exactly by the confining perturbation $-A^{-1}Bz$. These are
exactly the directions that are invisible at the scale $N^{-1/2}$ of the local
asymptotic analysis of Section~\ref{sec:LAN}.
\end{remark}

\begin{example}[Stuart--Landau: correlated fields, identifiable when the mean does not vanish]\label{ex:SL}
Consider a single species ($M=1$, $a_1=1$) in dimension one, with known noise level $\sigma$.
$$
dX^k_t=\Big(\theta_1X^k_t+\theta_2\big(X^k_t\big)^3+\theta_3\big(\langle\mu^N_t\rangle-X^k_t\big)\Big)\,dt+\sigma\,dB^k_t,\qquad k=1,\dots,N,
$$
with $\Theta\subset\{\theta_2\le0\}$, as required by Assumption~\ref{ass:potentials}(i). The interaction comes
from the quadratic potential $W(z)=\theta_3z^2/2$, for which
$-(\nabla W\star\mu)(x)=\theta_3(\langle\mu\rangle-x)$. The mean-field particle solves the same
equation with $\langle\mu^N_t\rangle$ replaced by $m_t:=\langle\mu_t\rangle$. With
$\boldsymbol\theta_V=(\theta_1,\theta_2)$ and $\boldsymbol\theta_W=\theta_3$, the sensitivity
fields are
$$
G^{V,1}=x,\qquad G^{V,2}=x^3,\qquad G^W=m_t-x ,
$$
and, with $\bar X_t\sim\mu_t$, the blocks of \eqref{eq:info-block} are
$$
A=\frac1{\sigma^2}\int_0^T\begin{pmatrix}\mathbb E\bar X_t^2&\mathbb E\bar X_t^4\\ \mathbb E\bar X_t^4&\mathbb E\bar X_t^6\end{pmatrix}dt,\qquad
B=\frac1{\sigma^2}\int_0^T\begin{pmatrix}\mathbb E\big[\bar X_t(m_t-\bar X_t)\big]\\ \mathbb E\big[\bar X_t^3(m_t-\bar X_t)\big]\end{pmatrix}dt,\qquad
C=\frac1{\sigma^2}\int_0^T\operatorname{Var}(\bar X_t)\,dt.
$$
For $t>0$ the law $\mu_t$ has a density, so $x$ and $x^3$ are linearly independent in
$L^2(\mu_t)$ and $A\succ0$. The first entry of $B$ is
$$
\frac1{\sigma^2}\int_0^T\mathbb E\big[\bar X_t(m_t-\bar X_t)\big]\,dt=-\frac1{\sigma^2}\int_0^T\operatorname{Var}(\bar X_t)\,dt<0,
$$
so the fields are never orthogonal. The Schur complement $S_W=C-B^\top A^{-1}B$ is the
squared norm of the residual of $G^W$ after projection onto $\operatorname{span}\{x,x^3\}$.
It vanishes if and only if $m_t-x=c_1x+c_2x^3$ for $\mu_t(dx)\,dt$-almost every $(t,x)$, for
some constants $c_1,c_2$. Since $1$, $x$ and $x^3$ are linearly independent in $L^2(\mu_t)$
for $t>0$, this forces $m_t=0$ for almost every $t$. Hence $S_W>0$, and the model is locally
identifiable, if and only if $\langle\mu_t\rangle\not\equiv0$ on $[0,T]$.

Taking expectations, the interaction term drops out and $m_t'=\theta_1m_t+\theta_2\,\mathbb E\bar X_t^3$.
If $\mu_0$ is symmetric, then, since $b(-x,\nu^-)=-b(x,\nu)$ with $\nu^-$ the image of $\nu$
under $x\mapsto-x$, uniqueness in law (Proposition~\ref{prop:MV}) shows that $\mu_t$ stays symmetric, so
$m\equiv0$. Then $G^W=-G^{V,1}$ and $S_W=0$, So the null direction is
$(\theta_1,\theta_2,\theta_3)\propto(1,0,1)$, the drift reduces to
$(\theta_1-\theta_3)x+\theta_2x^3$, and only $\theta_1-\theta_3$ and $\theta_2$ are
identifiable ($\tilde p_W=0$ in Proposition~\ref{prop:schur}). If instead $m_0\neq0$, then $m_t\neq0$ for small
$t$ and the model is locally identifiable. The same holds if $m_0=0$ but
$\theta_2\,\mathbb E_{\mu_0}[X^3]\neq0$, since then $m_0'\neq0$. For finite $N$ and a
symmetric initial law, $\langle\mu^N_t\rangle=O_P(N^{-1/2})$, so the information along the null
direction is $O(1)$ rather than $O(N)$, and this direction cannot be estimated at rate
$\sqrt N$.

Thus the fields are never orthogonal, yet the model is locally identifiable whenever the mean
does not vanish: the Schur-complement condition of Proposition~\ref{prop:schur} is strictly weaker than the
orthogonality condition of \cite{pavliotis2025fourierbasedinferencemethodlearning}.
\end{example}
\begin{example}[Cubic self-interaction: stationarity can destroy identifiability] Now consider a single species with a cubic self-interaction. \label{ex:cubic-interaction}
\[
d\overline X_t=\Big(\theta_1\overline X_t+\theta_2\overline X_t^3-\alpha\big(\overline X_t-\langle\mu_t\rangle\big)-\beta\int(\overline X_t-y)^3\mu_t(dy)\Big)dt+\sigma\,dB_t,\qquad\beta\ge0,\: \theta_2 \leq0 .
\]
With the signed moments $\overline m_r(t):=\int y^r\mu_t(dy)$, the sensitivity fields are
\[
G^{V,1}=x,\quad G^{V,2}=x^3,\quad G^{\alpha}=-(x-\overline m_1(t)),\quad
G^{\beta}=-\big(x^3-3\overline m_1(t)x^2+3\overline m_2(t)x-\overline m_3(t)\big).
\]
If the law is symmetric, $\overline m_1=\overline m_3\equiv0$, then $G^\alpha=-G^{V,1}$ for all $t$, as in Example~\ref{ex:SL}, and
\[
G^\beta+G^{V,2}+3\,\overline m_2(t)\,G^{V,1}=0 .
\]
At stationarity $\overline m_2$ is constant, so $G^\beta$ lies in the span of the confining fields, the Schur complement $S_W$ is singular, and $\beta$ cannot be separated from $(\theta_1,\theta_2)$. Thus, a cubic interaction is then indistinguishable from cubic and linear confinement. Over a transient window on which $\overline m_2(t)$ is not constant, a relation $c_1x+c_2x^3+c_4(x^3+3\overline m_2(t)x)=0$, holding $\mu_t(dx)\,dt$-almost everywhere, forces $c_4=0$ and then $c_1=c_2=0$ (for $t>0$, $\mu_t$ has a density, so $x$ and $x^3$ are linearly independent in $L^2(\mu_t)$). Hence $(\theta_1,\theta_2,\beta)$ is identifiable with $\alpha$ known, while $\alpha$ and $\theta_1$ remain aliased whenever the mean vanishes. This favours the fixed-horizon, non-stationary regime of Sections~\ref{sec:LAN}--\ref{sec:MLE}. Assumption~\ref{ass:MLE}(ii)--(iii) can hold there even when it fails at stationarity. In several species, the cross-interaction fields involve the moments of the other species, and a species with nonzero mean restores the identifiability of the linear terms.
\end{example}

\begin{example}[Coupled Ornstein--Uhlenbeck: non-identifiability]\label{ex:coupled-OU}
Consider the coupled Ornstein--Uhlenbeck process
\[
dX^{i,k}_t=-\Big(\theta_i\big(X^{i,k}_t-c_i\big)+\frac12\sum_{l=1}^{2}\alpha_{il}\big(X^{i,k}_t-\mu_l(t)\big)\Big)dt+\sigma_i\,dB^{i,k}_t,
\qquad \mu_l(t):=\langle\mu^l_t\rangle ,
\]
where $i$ is the species and $k$ the particle index, and the factor $\frac12$ is the proportion $a_l$ of species $l$. Two quantities must be kept apart:
\begin{itemize}
\item the \emph{centre} $c_i$ is where the confining potential $V_i(x,t)=\frac{\theta_i}{2}\big(x-c_i\big)^2$ pulls species $i$,
\item the \emph{true mean} $\mu_i(t)$ is the mean the species actually has, cross-interaction included.
\end{itemize}
The sensitivity fields of species $1$, that is, the derivatives of its drift in $\theta_1$ and in $(\alpha_{11},\alpha_{12})$, are
\[
G^V=\big\{-\big(x-c_1\big)\big\},\qquad G^W=\big\{-\tfrac12\big(x-\mu_1\big),\ -\tfrac12\big(x-\mu_2\big)\big\}.
\]
Writing $x-\mu_l=(x-c_1)-(\mu_l-c_1)$, each interaction field is half the confining field plus a function of $t$ alone. For $t>0$ the law $\mu^1_t$ has a density, so $x-c_1(t)$ is not a function of $t$ alone. In the notation of Proposition~\ref{prop:schur},
\[
\operatorname{rank}(A)=1,\qquad\operatorname{rank}(S_W)=\dim\operatorname{span}\{\mu_1-c_1,\ \mu_2-c_1\},
\]
with the span taken in $L^2([0,T])$. Identifiability is thus decided by how far the two true means sit from the centre $c_1$, not by the means themselves. With $c_1=0$, as in Section~\ref{sec:Numerics}, these displacements are just $\mu_1$ and $\mu_2$.

Since $\operatorname{rank}(A)=1$ throughout, the cases below are distinguished by $\operatorname{rank}(S_W)$. Cases (a)-(d) are exhaustive. case (e) is an instance of (b) or (d) that deserves separate mention. Directions are written in the parameters $(\theta_1,\alpha_{11},\alpha_{12})$ unless stated otherwise.
\begin{enumerate}
\item[(a)] \emph{$\mu_1-c_1$ and $\mu_2-c_1$ are linearly independent on $[0,T]$.} This is the generic case. The three fields are linearly independent, $\operatorname{rank}(S_W)=2$, $I(\theta)\succ0$, and $(\theta_1,\alpha_{11},\alpha_{12})$ is identifiable.
\item[(b)] \emph{$\mu_1-c_1$ and $\mu_2-c_1$ span a one-dimensional space and $\mu_1\not\equiv\mu_2$ on $[0,T]$.} After projecting out $x-c_1$, both interaction fields reduce to multiples of a single residual, so $\operatorname{rank}(S_W)=1$ and two of the three directions are identifiable. If $\mu_2\not\equiv c_1$, then $\mu_1-c_1=\lambda(\mu_2-c_1)$ on $[0,T]$ for some $\lambda\neq1$. In the coordinates of the functions $\big(x-c_1,\,x-\mu_1,\,x-\mu_2\big)$, the null direction is
\[
\Big(1,\,-\frac{1}{1-\lambda},\,\frac{\lambda}{1-\lambda}\Big),
\]
and in the parameters it is $\big(1,-\frac{2}{1-\lambda},\frac{2\lambda}{1-\lambda}\big)$. Two sub-cases have a direct interpretation:
\begin{itemize}
\item $\lambda=0$, that is, $\mu_1\equiv c_1$ and species $1$ sits at its centre. The null direction is $(1,-2,0)$, so $\theta_1$ and $\alpha_{11}$ cannot be separated.
\item $\mu_2\equiv c_1$, the sub-case not covered by $\lambda$ (it is the limit $\lambda\to\infty$): species $2$ sits at the centre of species $1$. The null direction is $(1,0,-2)$, so $\theta_1$ and $\alpha_{12}$ cannot be separated.
\end{itemize}
\item[(c)] \emph{$\mu_1\equiv\mu_2\not\equiv c_1$ on $[0,T]$.} The two interaction fields coincide, so $\operatorname{rank}(S_W)=1$ and the null direction is $(0,1,-1)$ and $\theta_1$ is identifiable, but of $\alpha_{11}$ and $\alpha_{12}$ only the sum $\alpha_{11}+\alpha_{12}$ is.
\item[(d)] \emph{$\mu_1\equiv\mu_2\equiv c_1$ on $[0,T]$.} All three fields are multiples of $x-c_1$, so $\operatorname{rank}(S_W)=0$ and only one direction is identifiable, the net linear coefficient
\[
\theta_1+\tfrac12\big(\alpha_{11}+\alpha_{12}\big).
\]
A single one of $\theta_1,\alpha_{11},\alpha_{12}$ can be estimated only when the other two are known. This is what we do in Section~\ref{sec:Numerics}, where $c_1=c_2=0$ and both initial laws are symmetric, so that $\mu_1\equiv\mu_2\equiv0$.
\item[(e)] \emph{$c_i(t)=\mu_i(t)$ for $i=1,2$ we have that the centre is the true mean.} Then $\mu_1-c_1\equiv0$, so the confining term is a quadratic self-interaction, and $\theta_1$ and $\alpha_{11}$ can never be separated. The true means now satisfy $\mu_1-\mu_2\propto e^{-\frac12(\alpha_{12}+\alpha_{21})t}$, so this is case (b) with $\lambda=0$ if $\mu_1(0)\neq\mu_2(0)$, and case (d) otherwise.
\end{enumerate}
\emph{Which case occurs?} On $[0,T]$ the true means evolve from the initial laws, and $\mu_1-c_1$ and $\mu_2-c_1$ are generically linearly independent, which is case (a). At stationarity with constant centres, the true means are constant, so case (a) cannot occur:
\begin{itemize}
\item with a common centre $c_1=c_2$, the stationary means equal that centre, which is case (d).
\item with distinct centres $c_1\neq c_2$ and $\alpha_{12}\neq0$, the stationary mean equation gives case (b) with $\lambda=\alpha_{12}/(2\theta_1+\alpha_{12})$. For instance, with $\theta_i=2$ and $\alpha_{il}=1$, we get $\lambda=\frac15$ and the null direction $\big(1,-\frac52,\frac12\big)$.
\end{itemize}

For finite $N$, the empirical means $\langle\mu^{l,N}_t\rangle$ are $O_P(N^{-1/2})$ away from the true means $\mu_l(t)$, so the relations defining cases (b)--(d) hold only approximately. The likelihood is therefore nearly flat, rather than exactly flat, along the corresponding null directions, as Figure \ref{fig:label1} illustrates. In case (e), if the centre in the particle system is the empirical mean $\langle\mu^{1,N}_t\rangle$, then $\theta_1$ and $\alpha_{11}$ both multiply $X^{1,k}_t-\langle\mu^{1,N}_t\rangle$, and the likelihood is exactly flat along $(1,-2,0)$ at every $N$. In view of Proposition~\ref{prop:schur}, $\tilde p_W=2,1,1,0$ in cases (a)--(d), and $\tilde p_W=1$ or $0$ in case (e).
\end{example}

\noindent We may call $c_i$ the \emph{home mean} of species $i$. The true mean is the home mean plus the pull of the other species. For constant centres at stationarity, the true means are constant and, writing $i'$ for the other species,
\[
\mu_i=c_i+\frac{\theta_{i'}\alpha_{ii'}\,(c_{i'}-c_i)}{2\theta_1\theta_2+\theta_1\alpha_{21}+\theta_2\alpha_{12}},
\]
so that with $\theta_i=2$ and $\alpha_{il}=1$, home means $\pm1$ become true means $\pm\frac23$.

\section{Offline parametric-inference methods}
\label{sec:methodology}
By Offline we mean that we have access to the entire trajectory of observed particles for a particular system $i$, we then perform our inference on the whole trajectory. Following \cite[Chapter~5]{van2000asymptotic}, we consider the general framework of M-estimation. For each
species $i$, let $m^i_{\boldsymbol\theta}$ be a criterion function of the path of one
particle and of the empirical laws along it, and define
\[
M_N(\boldsymbol\theta):=\frac1N\sum_{i=1}^M\sum_{k=1}^{N_i}m^i_{\boldsymbol\theta}\big(X^{i,k},\mu^N\big),
\qquad X^{i,k}:=(X^{i,k}_t)_{t\in[0,T]},\quad\mu^N:=(\mu^N_t)_{t\in[0,T]} .
\]
The estimator is any maximiser
\[
\hat{\boldsymbol\theta}_N\in\operatorname*{arg\,max}_{\boldsymbol\theta\in\Theta}M_N(\boldsymbol\theta),
\]
or, when $M_N$ is differentiable, a zero of the estimating function
$\Psi_N(\boldsymbol\theta):=\nabla_{\boldsymbol\theta}M_N(\boldsymbol\theta)$, which is
then called a Z-estimator. The true parameter is characterised as the maximiser of the
limit criterion,
\[
\boldsymbol\theta_0=\operatorname*{arg\,max}_{\boldsymbol\theta\in\Theta}M(\boldsymbol\theta),\qquad
M(\boldsymbol\theta):=\sum_{i=1}^Ma_i\,\mathbb E_{\boldsymbol\theta_0}\big[m^i_{\boldsymbol\theta}(\overline X^i,\mu)\big],
\]
where $\overline X^i$ is the McKean--Vlasov particle of species $i$ and
$\mu=(\mu_t)_{t\in[0,T]}$ is its law flow. Given we have considered a statistical experiment based on a likelihood approach, we will focus on maximum likelihood estimation. It is worth noting that other such choices for $m^i_\theta$ can be chosen such as a least squares approach or a Gaussian Quasi-likelihood as in \cite{amorino2023parameterestimationdiscretelyobserved},\cite{amorino2024kinetic}.
\subsection{MLE}
\label{sec:mle-method}
Maximum likelihood is a special case of this where $m^i_\theta$ is one particles contribution to the log-likelihood. We begin by focusing on the problem of estimating the set of parameters $\boldsymbol{\theta} = (\boldsymbol{\theta}_V,\boldsymbol{\theta}_W)$ only and assume we have access to the forms of the potentials $\nabla V_{i,r}(x;\boldsymbol{\theta})$ and $W_{i,s,l}(x;\boldsymbol{\theta})$. Commonly we do not have access to the law flow and will thus use the empirical measure from observing the interacting particle system or assume stationarity. We follow a similar methodology to \cite{kasonga1990maximum}, \cite{wen2016maximum} by differentiating the Girsanov's likelihood for the mean-field model to calculate our estimates $\hat {\boldsymbol{\theta}} = (\hat{\boldsymbol{\theta}}_V,\hat{\boldsymbol{\theta}}_W)$. Recall our mean field model is given by 
\begin{equation*}
    d\overline X^i_t = b_i(\overline X^i_t,\mu_t; \boldsymbol{\theta})dt + \sigma_i dB^i_t
\end{equation*}
where $\mu_t = (\mu^1_t,...,\mu^M_t)$ is the collection of limiting empirical measures and 
\begin{equation*}
    b_i(x,\nu; \boldsymbol{\theta}) = -\sum^{R_i}_{r=1}\nabla V_{i,r}(x;\boldsymbol{\theta}) - \sum^M_{l=1}\sum_{s=1}^{S_{il}} a_l( \nabla W_{i,s,l} \star \nu^l)(x ;\boldsymbol{\theta})
\end{equation*}
with the score given by the analogues of \eqref{eq:score-obs} and \eqref{eq:score-IPS} for the mean-field model. Of course to solve we set $\nabla_{\boldsymbol{\theta}}\ell^N(\overline X^N;\boldsymbol{\theta}) = 0$. In order to get an explicit equation, we consider the case where we introduce the parameters in linearly so we have some affine structure:
\begin{equation}
\label{eq:affine-drift}
    b_i(x,\nu; \boldsymbol{\theta}) = -\sum^{R_i}_{r=1}\theta_{V,i,r}\nabla V_{i,r}(x) - \sum^M_{l=1}\sum_{s=1}^{S_{il}} a_l \theta_{W,i,s,l}( \nabla W_{i,s,l} \star \nu^l)(x )
\end{equation}
For a polynomial self-interaction kernel of type (P) the coefficient $\theta_{W,i,s,i}$ must be nonnegative on $\Theta$, by (P2). For polynomial kernels the convolutions reduce to empirical moments: for instance, in dimension one, $\big(\nabla W\star\mu^{l,N}_t\big)(x)=x^3-3x^2\langle y\rangle+3x\langle y^2\rangle-\langle y^3\rangle$ for $\nabla W(x)=x^3$, where $\langle y^r\rangle:=\int y^r\mu^{l,N}_t(dy)$. The moments are computed once per time step in $O(N_l)$ operations, so evaluating the drift at all $N_i$ particles costs $O(N_i+N_l)$ rather than $O(N_iN_l)$
For the affine drift \eqref{eq:affine-drift}, $\partial_\theta b^N_i$ does not depend on $\theta$ and $b^N_i(x,\nu;\theta)=\partial_\theta b^N_i(x,\nu)\,\theta$. The log-likelihood \eqref{eq:IPS-likelihood} is therefore an exact quadratic,
\[
\frac1N\,\ell^N(X^N;\theta)=\theta^\top\chi_N-\frac12\,\theta^\top\Gamma_N\,\theta ,
\]
with
\[
\Gamma_N=\frac1N\sum_{i,k}\frac{1}{\sigma_i^2}\int_0^T\partial_\theta b^N_i\big(X^{i,k}_t,\mu^N_t\big)^{\!\top}\partial_\theta b^N_i\big(X^{i,k}_t,\mu^N_t\big)\,dt,
\qquad
\chi_N=\frac1N\sum_{i,k}\frac{1}{\sigma_i^2}\int_0^T\partial_\theta b^N_i\big(X^{i,k}_t,\mu^N_t\big)^{\!\top}dX^{i,k}_t .
\]
When $\Gamma_N$ is invertible, the maximum likelihood estimator is
\[
\hat\theta_N=\Gamma_N^{-1}\chi_N .
\]
We outline an algorithm based on an observation of the mean-field system as in practice we may not have access to the whole interacting particle system. It is easy enough to edit the algorithm for multiple observations based on the interacting particle system. 
\begin{algorithm}
\caption{Maximum likelihood estimation for affine drifts}
\begin{algorithmic}[1]
\Require $\{X^{i,k}_{t_j}\}_{i\le M,\,k\le N_i,\,j\le n}$ observations, $\mu_{t_j}$ (empirical or stationary), $\sigma_i$ noise, $\Delta t$ time-step.
\Ensure $\hat\theta_N$.
\For{$j=0,\dots,n-1$}
  \State Evaluate $\partial_\theta b^N_i\big(X^{i,k}_{t_j},\mu_{t_j}\big)$ for all $i,k$.
\EndFor
\State $\Gamma_N \gets \frac1N\sum_{i,k}\sigma_i^{-2}\sum_{j}\partial_\theta b^N_i{}^{\!\top}\partial_\theta b^N_i\,\Delta t$
\State $\chi_N \gets \frac1N\sum_{i,k}\sigma_i^{-2}\sum_{j}\partial_\theta b^N_i{}^{\!\top}\big(X^{i,k}_{t_{j+1}}-X^{i,k}_{t_j}\big)$
\State $\hat\theta_N \gets \Gamma_N^{-1}\chi_N$
\end{algorithmic}
\end{algorithm}
\begin{remark}
    Notice that we only require the distributional level data (either via a stationarity assumption or knowledge of empirical distributions) for each system. Note in practice one could observe the mean-field system instead of the interacting particle system here. 
\end{remark}

\subsection{Other M-estimator choices}
Here we outline some other choices of M-estimators that could be considered in a natural extension from the single species case. We do not treat least squares separately. Least squares maximises $2 \int^T_0 b^N_i \cdot dX^{i,k}_t - \int^T_0 |b^N_i|^2 dt$ which differs from the likelihood by a multiplicative constant in our case species by species. Note that we do not provide theoretical results here but this could be considered in future work. 
\subsubsection{Gaussian Quasi-likelihood}
\label{sec:GQL}
We naturally extend from the single-species case \cite{amorino2023parameterestimationdiscretelyobserved},\cite{amorino2024kinetic}. This estimator is based upon the continuous Girsanov's likelihood. In continuous time the noise levels are not parameters. They are determined exactly by the quadratic variation of the observed paths, and laws with different $\sigma_i$ are mutually singular, which is why the Girsanov likelihood \eqref{eq:girsanov-density} treats $\sigma_i$ as known. In practice paths are observed at discrete times. The idea is to perform inference on a discretisation of the continuous likelihood, so in this case our $M$ estimator would be: 
$$M_N(\boldsymbol{\theta}) = -\frac{1}{N} \sum^M_{i=1}\sum^{N_i}_{k=1} \sum^n_{j=1} \left(  \frac{ \left|X^{i,k}_{t_j} - X^{i,k}_{t_{j-1}} - \Delta_t b^N_i(X^{i,k}_{t_{j-1}},\mu^{N}_{t_{j-1}};\boldsymbol{\theta}) \right|^2}{\Delta_t \sigma_i^2} + d_i\log\sigma_i^2\right)$$
We assume that the particles are only observed at times $t_j = j\Delta_t$ where $\Delta_t = \frac{T}{n}$ for T fixed. The idea is minimise the Euler-residuals here. As we assume $\sigma_i$ is known, the log-term is constant and thus it is just the Euler discretisation of the log-likelihood up to $\theta$-free terms and a factor of $\frac{1}{2}$. 

\subsubsection{Martingale estimating functions}\label{sec:eigen}

The Euler-based contrast of Section~\ref{sec:GQL} is accurate only for small $\Delta_t$. We now adapt the
eigenfunction martingale estimator of \cite{pavliotis2022eigenfunction} to the multi-species
system. At the true stationary law it is exactly centred for every sampling interval. The
data are observations
$$
\tilde X_j:=\bar X^i_{j\Delta},\qquad j=0,\dots,n,
$$
of one mean-field trajectory of species $i$, with sampling interval $\Delta>0$ and horizon
$T=n\Delta$, together with the final-time empirical measures $\mu^{l,N}_T$, $l=1,\dots,M$, of
the interacting particle system. Let $\boldsymbol\theta_i\in\Theta_i\subset\mathbb R^{p_i}$
collect the parameters entering the drift of species $i$, namely the parameters of its confining potentials $V_{i,r}$ and
of its interaction potentials $W_{i,s,l}$, $1\le l\le M$. The drift of species $i$ does not depend on the other parameters, so
only $\boldsymbol\theta_i$ can be estimated from observations of species $i$.

For a stationary state $\mu_\infty=(\mu^1_\infty,\dots,\mu^M_\infty)$ of the McKean--Vlasov
system, define the effective potential and generator of species $i$ by
$$
U_i(x;\boldsymbol\theta_i):=\sum_{r=1}^{R_i}V_{i,r}(x;\boldsymbol\theta_i)+\sum_{l=1}^Ma_l\sum_{s=1}^{S_{il}}\big(W_{i,s,l}\star\mu^l_\infty\big)(x;\boldsymbol\theta_i),
\qquad
\mathcal L_{i,\boldsymbol\theta_i}\phi:=\tfrac12\sigma_i^2\Delta\phi-\nabla U_i\cdot\nabla\phi .
$$
Since the convolution of a gradient is a gradient, $b_i(\cdot,\mu_\infty;\boldsymbol\theta)=-\nabla U_i(\cdot;\boldsymbol\theta_i)$,
so $\mathcal L_{i,\boldsymbol\theta_i}$ is the generator of the mean-field particle of species $i$
with the law frozen at $\mu_\infty$. It is symmetric in $L^2(\rho_{i,\boldsymbol\theta_i})$, where
$\rho_{i,\boldsymbol\theta_i}(dx)\propto e^{-2U_i(x;\boldsymbol\theta_i)/\sigma_i^2}\,dx$, even when
the cross-interactions are not symmetric, because only $U_i$ enters. In this section only, we
work in the stationary regime.

\begin{assumption}[Stationary regime]\label{ass:stationary}  \leavevmode
\begin{enumerate}
\item[(i)] The McKean--Vlasov system has a unique stationary state $\mu_\infty$, and the observed
mean-field trajectory is stationary: $\overline X^i_t\sim\mu^i_\infty$ for all $t\ge0$.
\item[(ii)] For every $\boldsymbol\theta_i\in\Theta_i$, the function
$e^{-2U_i(\cdot;\boldsymbol\theta_i)/\sigma_i^2}$ is integrable, and
$-\mathcal L_{i,\boldsymbol\theta_i}$ has a discrete spectrum in $L^2(\rho_{i,\boldsymbol\theta_i})$.
\end{enumerate}
\end{assumption}

Assumption~\ref{ass:stationary} is not implied by Assumptions~\ref{ass:init}--\ref{ass:theta}, which allow several
stationary states. By stationarity, $\mu^i_\infty=\rho_{i,\boldsymbol\theta_{i,0}}$ at the true
parameter. By symmetry of $\mathcal L_{i,\boldsymbol\theta_i}$, the eigenvalue problem
\begin{equation}\label{eq:eigen}
\tfrac12\sigma_i^2\,\Delta\phi(x;\boldsymbol\theta_i)-\nabla U_i(x;\boldsymbol\theta_i)\cdot\nabla\phi(x;\boldsymbol\theta_i)+\lambda(\boldsymbol\theta_i)\,\phi(x;\boldsymbol\theta_i)=0,\qquad x\in\mathbb R^{d_i},
\end{equation}
has real eigenvalues $\lambda\ge0$. Let
$\boldsymbol\phi_i(\cdot;\boldsymbol\theta_i):=(\phi_{i,1},\dots,\phi_{i,J})^\top$ collect $J$
non-constant eigenfunctions, with eigenvalues
$\boldsymbol\lambda_i(\boldsymbol\theta_i):=(\lambda_{i,1},\dots,\lambda_{i,J})^\top$. For the
stationary mean-field particle at the true parameter,
$$
\mathbb E\big[\boldsymbol\phi_i(\bar X^i_{t+\Delta};\boldsymbol\theta_{i,0})\,\big|\,\bar X^i_t=x\big]=e^{-\Delta\,\mathrm{diag}\,\boldsymbol\lambda_i(\boldsymbol\theta_{i,0})}\,\boldsymbol\phi_i(x;\boldsymbol\theta_{i,0}),
$$
which motivates the estimating function
\begin{equation}\label{eq:eigen-ef}
\Psi^{i,J}_n(\boldsymbol\theta_i):=\frac1n\sum_{j=1}^n\zeta_i\big(\tilde X_{j-1};\boldsymbol\theta_i\big)\Big[\boldsymbol\phi_i\big(\tilde X_j;\boldsymbol\theta_i\big)-e^{-\Delta\,\mathrm{diag}\,\boldsymbol\lambda_i(\boldsymbol\theta_i)}\,\boldsymbol\phi_i\big(\tilde X_{j-1};\boldsymbol\theta_i\big)\Big].
\end{equation}
Here $\zeta_i(\cdot;\boldsymbol\theta_i):\mathbb R^{d_i}\to\mathbb R^{p_i\times J}$ is a weight
function chosen by the practitioner, and the estimator $\hat{\boldsymbol\theta}^J_{i,n}$ is a
solution of $\Psi^{i,J}_n(\boldsymbol\theta_i)=0$.

When $U_i$ is built from the true stationary law, each summand of \eqref{eq:eigen-ef} has zero
conditional mean given $\tilde X_{j-1}$ at $\boldsymbol\theta_{i,0}$, for every $\Delta$, so
$\Psi^{i,J}_n$ is a martingale estimating function and $\hat{\boldsymbol\theta}^J_{i,n}$ is a
Z-estimator. Consistency also requires $\boldsymbol\theta_{i,0}$ to be the unique zero of the
limiting estimating function
$$
\boldsymbol\theta_i\longmapsto\mathbb E\Big[\zeta_i\big(\bar X^i_0;\boldsymbol\theta_i\big)\Big(\boldsymbol\phi_i\big(\bar X^i_\Delta;\boldsymbol\theta_i\big)-e^{-\Delta\,\mathrm{diag}\,\boldsymbol\lambda_i(\boldsymbol\theta_i)}\,\boldsymbol\phi_i\big(\bar X^i_0;\boldsymbol\theta_i\big)\Big)\Big].
$$
The stationary law is unknown, so Algorithm~\ref{alg:eigen} builds $U_i$ from the empirical measures
$\mu^{l,N}_T$ instead. The summands are then centred only up to an error that vanishes as
$N\to\infty$. To estimate all parameters, the procedure is applied species by species.

\begin{algorithm}[ht]
\caption{Eigenfunction martingale estimator for species $i$}\label{alg:eigen}
\begin{algorithmic}[1]
\Require Observations $\{\tilde X_j\}_{j=0}^n$ of species $i$,
Time-step $\Delta$, number of eigenfunctions $J$, weight $\zeta_i$, noise $\sigma_i$
\Ensure Estimate $\hat{\boldsymbol\theta}^J_{i,n}$.
\For{$l=1,\dots,M$}
\State Compute $\mu^{l,N}_T$ from the final positions of the particles of species $l$.
\EndFor
\State Form $U_i(\cdot;\boldsymbol\theta_i)$ with $\mu^{l,N}_T$ in place of $\mu^l_\infty$.
\State Compute $J$ non-constant eigenpairs $\big(\boldsymbol\lambda_i(\boldsymbol\theta_i),\boldsymbol\phi_i(\cdot;\boldsymbol\theta_i)\big)$ of \eqref{eq:eigen}.
\State Solve $\Psi^{i,J}_n(\boldsymbol\theta_i)=0$ in \eqref{eq:eigen-ef}, repeating Steps~4--5 at each iterate of the solver.
\end{algorithmic}
\end{algorithm}

Compared with the likelihood, \eqref{eq:eigen-ef} uses discrete observations at a fixed
sampling interval, with the true stationary law, it is exactly centred for every $\Delta$,
whereas the Euler contrast of Section~\ref{sec:GQL} has a bias of order $\Delta$. In exchange, it
requires Assumption~\ref{ass:stationary}, a long horizon $T=n\Delta$, and the solution of an
eigenvalue problem at each iterate. It is not covered by Section~\ref{sec:Theory}, which concerns
$N\to\infty$ with $T$ fixed. See \cite{pavliotis2022eigenfunction} for its analysis in the
single-species case. Algorithm~\ref{alg:eigen} freezes the law in $U_i$ at $\mu^N_T$. Using instead the
stationary state $\mu^{\boldsymbol\theta}_\infty$ at each $\boldsymbol\theta$, which requires
solving the self-consistency equation, gives a different estimating function that is also
centred at $\boldsymbol\theta_0$, at a higher computational cost.

\subsubsection{Regularisation: LASSO and ridge}\label{sec:penalised}
 
Any of the criteria above can be penalised. For $\lambda_N\ge0$, the penalised estimator is
\begin{equation}\label{eq:pen}
\hat{\boldsymbol\theta}^{\,\mathrm{pen}}_N\in\operatorname*{arg\,max}_{\boldsymbol\theta\in\Theta}\big\{M_N(\boldsymbol\theta)-\lambda_N\operatorname{pen}(\boldsymbol\theta)\big\},
\end{equation}
with $\operatorname{pen}(\boldsymbol\theta)=\|\Pi_{\mathcal A}\boldsymbol\theta\|_1$ for the LASSO or $\operatorname{pen}(\boldsymbol\theta)=\|\Pi_{\mathcal A}\boldsymbol\theta\|_2^2$ for ridge. Here $\Pi_{\mathcal A}$ is the coordinate projection onto a set $\mathcal A\subset\{1,\dots,p\}$ of penalised coordinates, typically the interaction coefficients $\boldsymbol\theta_W$. For affine drifts and $M_N=N^{-1}\ell^N$, the quadratic form of Section~\ref{sec:mle-method} gives, over $\mathbb R^p$, the closed form
\[
\hat{\boldsymbol\theta}^{\,\mathrm{ridge}}_N=\big(\Gamma_N+2\lambda_N\Pi_{\mathcal A}\big)^{-1}\boldsymbol\chi_N .
\]
The LASSO has no closed form. It is usually computed by coordinate descent or proximal gradient methods.

Compared with the likelihood, the penalty trades bias for variance, and it addresses two features of coupled systems. First, the number $\sum_{i,l}S_{il}$ of interaction coefficients grows quadratically in $M$, while often many pairs of species do not interact. The LASSO sets coefficients exactly to zero and so estimates the species-interaction graph. A group penalty over $s$ selects whole pairs $(i,l)$. Second, ridge can stabilise the weakly identified directions where the likelihood is nearly flat. With $\mathcal A=\{1,\dots,p\}$ it is defined for every $\lambda_N>0$, even when $\Gamma_N$ is singular. Both estimators are posterior modes, for Laplace and Gaussian priors respectively.

\section{Theoretical results}
\label{sec:Theory}
We will assume throughout this section that IPS and mean-field system are well-posed, that is, Assumptions~\ref{ass:init} and~\ref{ass:potentials} hold, and so Propositions~\ref{prop:IPS-strong} and~\ref{prop:MV} hold. Note that we take $\Theta \subset \mathbb{R}^p$.
\subsection{Local asymptotic normality}
\label{sec:LAN}

We now establish local asymptotic normality (LAN) of the interacting experiment
$\mathcal{E}_N$ at a fixed $\boldsymbol{\theta}_0 \in \Theta$ at a rate $\sqrt{N}$, in the sense of
\cite[Definition~7.1]{van2000asymptotic}. This section follows the structure given by
\cite[Chapter~7]{van2000asymptotic}. Theorems \ref{thm:LAN-MF} and \ref{thm:LAN} both follow from a LAN result for Girsanov's experiments (Lemma \ref{lem:A}). For the frozen-law family this needs only a law of large numbers and for the interacting system it also needs propagation of chaos (Proposition \ref{prop:chaos}). Contiguity follows from Le Cam's first lemma \cite[Lemma~6.4]{van2000asymptotic}.
For the local asymptotic analysis we work with the following \emph{frozen-law} product family, in which the mean field is held fixed at its value under the reference parameter. Fix $\boldsymbol{\theta}_0 \in \operatorname{int}(\Theta)$ with limiting law $\mu^{\boldsymbol{\theta}_0}_t$ as in Proposition \ref{prop:MV} . For $\boldsymbol{h} \in \mathbb{R}^p$ and $N$ large enough that $\boldsymbol{\theta}_0 + \boldsymbol{h}/\sqrt{N} \in \Theta$, let $\mathbb{Q}^N_{\boldsymbol{\theta}_0, \boldsymbol{h}}$ be the law on $(\mathcal{C}^N, \mathcal{F}^N_T)$ under which, independently over $1 \leq i \leq M$ and $1 \leq k \leq N_i$,
\begin{equation}
\label{eq:frozen-law}
d\overline X^{i,k}_t = b_i\!\left(\overline X^{i,k}_t, \mu^{\boldsymbol{\theta}_0}_t;\, \boldsymbol{\theta}_0 + \tfrac{\boldsymbol{h}}{\sqrt{N}}\right) dt + \sigma_i\, dB^{i,k}_t,
\qquad
\overline X^{i,k}_0 \sim \mu^i_0 .
\end{equation}
Under this family the measure argument of the drift does not vary with $\boldsymbol{h}$; only the explicit parameter dependence of $b_i$ does. We write $\mathbb{Q}^N_{\boldsymbol{\theta}_0} := \mathbb{Q}^N_{\boldsymbol{\theta}_0, 0}$, which coincides with the product law $\overline{\mathbb{P}}^N_{\boldsymbol{\theta}_0}$. For $\boldsymbol{h} \neq 0$, however, $\mathbb{Q}^N_{\boldsymbol{\theta}_0,\boldsymbol{h}}$ differs from $\overline{\mathbb{P}}^N_{\boldsymbol{\theta}_0 + \boldsymbol{h}/\sqrt{N}}$ (Remark~\ref{rem:frozen-law}).

\begin{theorem}[LAN of the frozen-law mean-field experiment]
\label{thm:LAN-MF}
Suppose Assumptions~\ref{ass:init}--\ref{ass:theta} hold and $N_i / N \to a_i \in (0,1]$ for each species $i$.
Then the frozen-law product experiment $\big( \mathcal{C}^N, \mathcal{F}^N_T, (\mathbb{Q}^N_{\boldsymbol{\theta}_0, \boldsymbol{h}} : \boldsymbol{h} \in \mathbb{R}^p) \big)$ is LAN at $\boldsymbol{h} = 0$ at rate $\sqrt{N}$: for every $\boldsymbol{h} \in \mathbb{R}^p$,
\begin{equation}
\label{eq:LAN-MF}
\log \frac{d\mathbb{Q}^N_{\boldsymbol{\theta}_0, \boldsymbol{h}}}{d\mathbb{Q}^N_{\boldsymbol{\theta}_0, 0}}
\;=\; \boldsymbol{h}^\top \tilde{\Delta}_N \;-\; \frac{1}{2}\, \boldsymbol{h}^\top I_{\boldsymbol{\theta}_0}\, \boldsymbol{h}
\;+\; o_{\mathbb{Q}^N_{\boldsymbol{\theta}_0}}(1),
\qquad
\tilde{\Delta}_N \xrightarrow{d} \mathcal{N}\!\left(0,\, I_{\boldsymbol{\theta}_0}\right)
\ \ \text{under } \mathbb{Q}^N_{\boldsymbol{\theta}_0},
\end{equation}
where $\tilde{\Delta}_N$ is the normalised score of the product model,
\begin{equation}
\label{eq:central-sequence-MF}
\tilde{\Delta}_N
\;=\; \frac{1}{\sqrt{N}} \sum_{i=1}^{M} \sum_{k=1}^{N_i}
\frac{1}{\sigma_i} \int_0^T
\partial_{\boldsymbol{\theta}} b_i\!\left(\overline{X}^{i,k}_t, \mu_t; \boldsymbol{\theta}_0\right)^{\!\top}
dB^{i,k}_t ,
\end{equation}
and the Fisher information is
\begin{equation}
\label{eq:Fisher}
I_{\boldsymbol{\theta}_0}
\;=\; \sum_{i=1}^{M} a_i\, \frac{1}{\sigma_i^2} \int_0^T
\overline{\mathbb{E}}_{\boldsymbol{\theta}_0}\!\left[
\partial_{\boldsymbol{\theta}} b_i\!\left(\overline{X}^{i}_t, \mu_t; \boldsymbol{\theta}_0\right)^{\!\top}
\partial_{\boldsymbol{\theta}} b_i\!\left(\overline{X}^{i}_t, \mu_t; \boldsymbol{\theta}_0\right)
\right] dt .
\end{equation}
\end{theorem}

\begin{proof}
Write $\mu_t:=\mu^{\theta_0}_t$, $\theta_N:=\theta_0+h_N/\sqrt N$ for a sequence $h_N\to h$, and $\mathbb E$ for expectation under $\mathbb Q^N_{\theta_0}$. Under $\mathbb Q^N_{\theta_0}$ the processes
\[
B^{i,k}_t:=\frac1{\sigma_i}\Big(\overline X^{i,k}_t-\overline X^{i,k}_0-\int_0^t b_i\big(\overline X^{i,k}_s,\mu_s;\theta_0\big)\,ds\Big)
\]
are independent standard Brownian motions, independent of the initial positions. We apply Lemma~\ref{lem:A} with $J_N=\{(i,k)\}$, $\sigma_{(i,k)}=\sigma_i$, $P_N=\mathbb Q^N_{\theta_0}$, $Q_N=\mathbb Q^N_{\theta_0,h_N}$ and
\[
G^{i,k}_t:=\partial_\theta b_i\big(\overline X^{i,k}_t,\mu_t;\theta_0\big),\qquad
\delta^{i,k}_t:=b_i\big(\overline X^{i,k}_t,\mu_t;\theta_N\big)-b_i\big(\overline X^{i,k}_t,\mu_t;\theta_0\big).
\]
With these choices, $\Delta_N$ in Lemma~\ref{lem:A} is $\tilde\Delta_N$ of \eqref{eq:central-sequence-MF}.

Since $\theta_0\in\operatorname{int}\Theta$, the segment $[\theta_0,\theta_N]$ lies in $\Theta$ for $N$ large. The processes $G^{i,k}$ and $\delta^{i,k}$ are continuous and adapted, and $\mathbb E\int_0^T|G^{i,k}_t|^2\,dt<\infty$ by \eqref{eq:kappa-bound} and \eqref{eq:Kr}. Both laws are equivalent to $\mathbb W^N$. Since the frozen drift is continuous in $(t,x)$ and the frozen equation is well posed for every $\theta\in\Theta$ (Remark~\ref{rem:frozen}). Substituting $d\overline X^{i,k}_t=b_i(\overline X^{i,k}_t,\mu_t;\theta_0)\,dt+\sigma_i\,dB^{i,k}_t$ into the Girsanov densities, the cross terms cancel and $\log\big(d\mathbb Q^N_{\theta_0,h_N}/d\mathbb Q^N_{\theta_0}\big)$ has the form \eqref{eq:A-form}.

\emph{Condition (R).} By Taylor's theorem, $\delta^{i,k}_t=N^{-1/2}G^{i,k}_th_N+N^{-1}H^{i,k}_t$, where $|H^{i,k}_t|\le\frac C2|h_N|^2\kappa(\overline X^{i,k}_t,\mu_t)$ by \eqref{eq:kappa-bound} . By \eqref{eq:Kr},
\[
\mathbb E\rho_N=\frac1{N^2}\sum_{i,k}\sigma_i^{-2}\int_0^T\mathbb E|H^{i,k}_t|^2\,dt\le C\,\frac{|h_N|^4}{N}\longrightarrow0 .
\]

\emph{Condition (B).} Let $Z^{i,k}:=\sigma_i^{-2}\int_0^T(G^{i,k}_t)^\top G^{i,k}_t\,dt$. For each $i$ the $Z^{i,k}$ are i.i.d.\ in $k$, with mean
\[
I_i:=\frac1{\sigma_i^2}\int_0^T\!\!\int_{\mathbb R^{d_i}}\partial_\theta b_i(x,\mu_t;\theta_0)^\top\partial_\theta b_i(x,\mu_t;\theta_0)\,\mu^i_t(dx)\,dt ,
\]
and $\mathbb E|Z^{i,k}|^2<\infty$ by \eqref{eq:kappa-bound}  and \eqref{eq:Kr}. Since $I_{\theta_0}=\sum_ia_iI_i$ by \eqref{eq:Fisher},
\[
\mathbb E\big|\Gamma_N-I_{\theta_0}\big|\le\sum_i\frac{N_i}{N}\Big(\frac{\mathbb E|Z^{i,1}-I_i|^2}{N_i}\Big)^{1/2}+\sum_i\Big|\frac{N_i}{N}-a_i\Big|\,|I_i|\longrightarrow0 .
\]

Lemma~\ref{lem:A} now gives $\tilde\Delta_N\xrightarrow{d}\mathcal N(0,I_{\theta_0})$ under $\mathbb Q^N_{\theta_0}$, and \eqref{eq:LAN-MF} for every sequence $h_N\to h$, in particular for $h_N=h$.
\end{proof}
Thus the frozen-law family is locally a Gaussian shift experiment.
\begin{remark}[Freezing the law]
\label{rem:frozen-law}
In the true product experiment $\mathcal{G}_N$ the limiting law itself depends on the parameter, $\mu_t = \mu^{\boldsymbol{\theta}}_t$, so differentiating its likelihood would contribute an additional term from the response $\partial_{\boldsymbol{\theta}}\mu^{\boldsymbol{\theta}}_t$ via the chain rule, and  different Fisher information. The frozen-law family \eqref{eq:frozen-law} removes this term. Note that the two families do \emph{not} agree to first order at $\boldsymbol{\theta}_0$. The response $\mu^{\boldsymbol{\theta}_0+\boldsymbol{h}/\sqrt{N}}_t - \mu^{\boldsymbol{\theta}_0}_t$ is of order $N^{-1/2}$, which is exactly the order of the local perturbation, so it contributes to the central sequence and to the Fisher information. It is the frozen family, not the true product experiment $\mathcal{G}_N$, that shares its Fisher information with the interacting experiment $\mathcal{E}_N$ (Theorem \ref{thm:LAN}), in whose likelihood the empirical measure $\mu^N_t$ is part of the observed path and is not differentiated. The frozen-law likelihood is also the one used by the estimators of Section~\ref{sec:methodology}, where empirical measures are estimated from data before differentiation. Incorporating the response $\partial_{\boldsymbol{\theta}} \mu^{\boldsymbol{\theta}}_t$, and the long-time regime in which the invariant law itself depends on $\boldsymbol{\theta}$, is left to future work.
\end{remark}

\begin{theorem}[LAN of the interacting experiment]\label{thm:LAN}
Let Assumptions~\ref{ass:init}--\ref{ass:theta} hold, let $N_i/N\to a_i>0$ for every $i$, and let
$\theta_0\in\operatorname{int}\Theta$. Let
\[
\Delta_N:=\frac1{\sqrt N}\sum_{i,k}\sigma_i^{-1}\int_0^T\partial_{\boldsymbol{\theta}} b^N_i(X^{i,k}_t,\mu^N_t;\boldsymbol{\theta}_0)^\top dB^{i,k}_t
\]
be the normalised score $N^{-1/2}\dot\ell^N_{\boldsymbol{\theta}_0}(X^N)$ of Section~\ref{sec:girsanov}, and let
\[
I_{\boldsymbol{\theta}_0}:=\sum_ia_i\,\sigma_i^{-2}\int_0^T\!\!\int\partial_{\boldsymbol{\theta}} b_i(x,\mu_t;\boldsymbol{\theta}_0)^\top\partial_{\boldsymbol{\theta}} b_i(x,\mu_t;\boldsymbol{\theta}_0)\,\mu^i_t(dx)\,dt .
\]
Then, under $\mathbb{P}^N_{\boldsymbol{\theta}_0}$, $\Delta_N\xrightarrow{d}\mathcal N(0,I_{\boldsymbol{\theta}_0})$, and for every
sequence $\boldsymbol{h}_N\to \boldsymbol{h}$ in $\mathbb R^p$,
\begin{equation}\label{eq:LAN-IPS}
\log\frac{d\mathbb{P}^N_{\boldsymbol{\theta}_0+\boldsymbol{h}_N/\sqrt N}}{d\mathbb{P}^N_{\boldsymbol{\theta}_0}}(X^N)=\boldsymbol{h}^\top\Delta_N-\tfrac12\boldsymbol{h}^\top I_{\boldsymbol{\theta}_0}\boldsymbol{h}+o_{\mathbb{P}^N_{\boldsymbol{\theta}_0}}(1).
\end{equation}
The propagation of chaos result required is proved in
Proposition~\ref{prop:chaos}.
\end{theorem}
 
\begin{proof}
We apply Lemma~\ref{lem:A} with $J_N=\{(i,k)\}$, $\sigma_{(i,k)}=\sigma_i$, $P_N=\mathbb{P}^N_{\boldsymbol{\theta}_0}$,
$Q_N=\mathbb{P}^N_{\boldsymbol{\theta}_N}$, and the sensitivity and drift-difference processes
\[
G^{i,k}_t:=\partial_{\boldsymbol{\theta}} b^N_i(X^{i,k}_t,\mu^N_t;\boldsymbol{\theta}_0),\qquad
\delta^{i,k}_t:=b^N_i(X^{i,k}_t,\mu^N_t;\boldsymbol{\theta}_N)-b^N_i(X^{i,k}_t,\mu^N_t;\boldsymbol{\theta}_0),
\]
so that $\Delta_N$ is as in the statement and
$\Gamma_N=N^{-1}\sum_{i,k}\sigma_i^{-2}\int_0^T(G^{i,k}_t)^\top G^{i,k}_t\,dt$.
 
\emph{Step 0: these objects satisfy the standing requirements of Lemma~\ref{lem:A}.}
Since $\theta_0\in\operatorname{int}\Theta$, choose $r_0>0$ with $\bar B(\theta_0,r_0)\subset\Theta$;
as $(h_N)$ is bounded, the segment $[\theta_0,\theta_N]$ lies in $\bar B(\theta_0,r_0)$ for
all large $N$. The processes $G^{i,k}$, $\delta^{i,k}$ are continuous and adapted. Since
$|\partial_\theta b^N_i|\le C\kappa$, Lemma~\ref{lem:moments} gives $\mathbb E\int_0^T|G^{i,k}_t|^2dt<\infty$,
and by the mean value theorem
$|\delta^{i,k}_t|\le C|h_N|N^{-1/2}\kappa(X^{i,k}_t,\mu^N_t)$. Mutual equivalence of
$\mathbb{P}^N_{\theta_N}$ and $\mathbb{P}^N_{\theta_0}$ is the equivalence of the laws in Section~\ref{sec:assumptions}.
 
\emph{Step 1: the log-likelihood ratio has the form \eqref{eq:A-form}.}
By \eqref{eq:girsanov-density}, $\log(d\mathbb{P}^N_{\boldsymbol{\theta}_N}/d\mathbb{P}^N_{\boldsymbol{\theta}_0})=\ell^N(X^N;\boldsymbol{\theta}_N)-\ell^N(X^N;\boldsymbol{\theta}_0)$. Write
$b_{\boldsymbol{\theta}}:=b^N_i(X^{i,k}_t,\mu^N_t;\boldsymbol{\theta})$, so that $\delta^{i,k}_t=b_{\boldsymbol{\theta}_N}-b_{\boldsymbol{\theta}_0}$,
and substitute $dX^{i,k}_t=b_{\boldsymbol{\theta}_0}dt+\sigma_i dB^{i,k}_t$, valid under $\mathbb{P}^N_{\boldsymbol{\theta}_0}$. The
contribution of particle $(i,k)$ is
\[
\sigma_i^{-2}\!\int_0^T\!\delta\cdot dX^{i,k}-\frac{1}{2\sigma_i^2}\!\int_0^T\!\big(|b_{\boldsymbol{\theta}_N}|^2-|b_{\boldsymbol{\theta}_0}|^2\big)dt
=\sigma_i^{-1}\!\int_0^T\!\delta\cdot dB^{i,k}+\sigma_i^{-2}\!\int_0^T\!\delta\cdot b_{\boldsymbol{\theta}_0}\,dt-\frac{1}{2\sigma_i^2}\!\int_0^T\!\big(2\delta\cdot b_{\boldsymbol{\theta}_0}+|\delta|^2\big)dt .
\]
The cross terms cancel, and summing over $(i,k)$ gives \eqref{eq:A-form}. (Stochastic
integrals are unchanged under the equivalent change of measure from $\mathbb{W}^N$ to $\mathbb{P}^N_{\boldsymbol{\theta}_0}$.)
 
\emph{Step 2: condition (R) holds, with $\mathbb E\rho_N=O(N^{-1})$.}
By Assumption~\ref{ass:theta}, $\boldsymbol{\theta}\mapsto b^N_i(x,\nu;\boldsymbol{\theta})$ is $C^2$ (for empirical $\nu$ the
convolutions are finite sums). Taylor's theorem with integral remainder along
$\tau\mapsto\boldsymbol{\theta}_0+\tau \boldsymbol{h}_N/\sqrt N$ gives
\[
\delta^{i,k}_t=N^{-1/2}G^{i,k}_t\boldsymbol{h}_N+N^{-1}H^{i,k}_t,\qquad
H^{i,k}_t:=\int_0^1(1-\tau)\,\partial^2_{\boldsymbol{\theta}} b^N_i\big(X^{i,k}_t,\mu^N_t;\boldsymbol{\theta}_0+\tau \boldsymbol{h}_N/\sqrt N\big)[\boldsymbol{h}_N,\boldsymbol{h}_N]\,d\tau .
\]
By \eqref{eq:kappa-bound}, $|\partial^2_{\boldsymbol{\theta}} b^N_i|\le C\kappa$ on $[\boldsymbol{\theta}_0,\boldsymbol{\theta}_N]$, so
$|H^{i,k}_t|\le\frac C2|\boldsymbol{h}_N|^2\kappa(X^{i,k}_t,\mu^N_t)$, and by \eqref{eq:Kr}
\[
\mathbb E\rho_N=\frac1{N^2}\sum_{i,k}\sigma_i^{-2}\int_0^T\mathbb E|H^{i,k}_t|^2dt
\le C \frac{|h_N|^4}{N} \rightarrow 0
\]
Convergence in $L^1$ implies (R).
 
\emph{Step 3: condition (B) holds, i.e.\ $\Gamma_N\to I_{\boldsymbol{\theta}_0}$ in $L^1(\mathbb{P}^N_{\boldsymbol{\theta}_0})$.}
As noted at the start of the proof, Proposition~\ref{prop:chaos} applies on the canonical space with $\boldsymbol{\theta}=\boldsymbol{\theta}_0$.

Let $\overline X^{i,k}$ be the synchronous coupling of Proposition~\ref{prop:chaos} at
$\boldsymbol{\theta}=\boldsymbol{\theta}_0$:
\[
d\overline X^{i,k}_t=b_i(\overline X^{i,k}_t,\mu_t;\boldsymbol{\theta}_0)\,dt+\sigma_i\,dB^{i,k}_t,\qquad\overline X^{i,k}_0=X^{i,k}_0 .
\]
That proposition gives: (a) the $\overline X^{i,k}$ are independent with
$\mathrm{Law}(\overline X^{i,k}_t)=\mu^i_t$; and (b), (d)
\[
\sup_{t\le T}e_N(t)\to0,\quad e_N(t):=\max_{i,k}\mathbb E|X^{i,k}_t-\overline X^{i,k}_t|^2,
\qquad
\sup_{t\le T}\mathbb E\,\mathcal W^M_2(\mu^N_t,\mu_t)^4\to0 .
\]
Define the $p\times p$ matrices
\[
\phi^N_i(x,\nu):=\partial_{\boldsymbol{\theta}} b^N_i(x,\nu;\boldsymbol{\theta}_0)^\top\partial_{\boldsymbol{\theta}} b^N_i(x,\nu;\boldsymbol{\theta}_0),\qquad
\phi_i(x,\nu):=\partial_{\boldsymbol{\theta}} b_i(x,\nu;\boldsymbol{\theta}_0)^\top\partial_{\boldsymbol{\theta}} b_i(x,\nu;\boldsymbol{\theta}_0),
\]
\[
\Gamma_N=\frac1N\sum_{i,k}\sigma_i^{-2}\int_0^T\phi^N_i(X^{i,k}_t,\mu^N_t)\,dt,\qquad
\overline\Gamma_N:=\frac1N\sum_{i,k}\sigma_i^{-2}\int_0^T\phi_i(\overline X^{i,k}_t,\mu_t)\,dt,
\]
and $I_i:=\sigma_i^{-2}\int_0^T\!\int\phi_i(x,\mu_t)\,\mu^i_t(dx)\,dt$, so that
$I_{\boldsymbol{\theta}_0}=\sum_ia_iI_i$.
 
\emph{3a: $\overline\Gamma_N\to I_{\boldsymbol{\theta}_0}$ in $L^1$, by the ordinary law of large numbers.}
Let $Z^{i,k}:=\sigma_i^{-2}\int_0^T\phi_i(\overline X^{i,k}_t,\mu_t)\,dt$. By
Proposition~\ref{prop:chaos}(a) and Fubini, the $Z^{i,k}$ are i.i.d.\ in $k$ with mean
$I_i$. Since $|\phi_i|\le|\partial_{\boldsymbol{\theta}} b_i|^2\le C^2\kappa^2$ by \eqref{eq:kappa-bound},
$\mathbb E|Z^{i,k}|^2\le\sigma_i^{-4}T^2C^4K_4$ by \eqref{eq:Kr}. Hence
\[
\mathbb E|\overline\Gamma_N-I_{\boldsymbol{\theta}_0}|\le\sum_i\frac{N_i}{N}\Big(\frac{\mathbb E|Z^{i,1}-I_i|^2}{N_i}\Big)^{1/2}+\sum_i\Big|\frac{N_i}{N}-a_i\Big|\,|I_i|\longrightarrow0 .
\]
 
\emph{3b: $\mathbb E|\Gamma_N-\overline\Gamma_N|\to0$, by transfer through the coupling.}
First, for all $x,y$ and tuples $\nu,\mu$ with finite moments of order $2q$,
\begin{equation}\label{eq:sens-diff}
\begin{aligned}
\big|\partial_\theta b^N_i(x,\nu;\theta_0)-\partial_\theta b_i(y,\mu;\theta_0)\big|
\le C\Big(&\big(1+|x|^q+|y|^q+\textstyle\sum_lm_q(\nu^l)\big)|x-y|\\
&+\big(1+|y|^q+\textstyle\sum_l m_{2q}(\nu^l)^{1/2}+\sum_lm_{2q}(\mu^l)^{1/2}\big)\mathcal W^M_2(\nu,\mu)+\varepsilon_N\,\kappa(y,\mu)\Big).
\end{aligned}
\end{equation}
The confining terms contribute at most $C(1+|x|^q+|y|^q)|x-y|$, by the weighted
Lipschitz bound in Assumption \ref{ass:theta}. For the interaction terms, with
$w_{i,l}(x,\nu^l):=\sum_s(\nabla W_{i,s,l}\star\nu^l)(x;\theta_0)$,
\[
\begin{aligned}
a^N_l\partial_\theta w_{i,l}(x,\nu^l)-a_l\partial_\theta w_{i,l}(y,\mu^l)
&=a^N_l\big[\partial_\theta w_{i,l}(x,\nu^l)-\partial_\theta w_{i,l}(y,\nu^l)\big]\\
&\quad+a^N_l\big[\partial_\theta w_{i,l}(y,\nu^l)-\partial_\theta w_{i,l}(y,\mu^l)\big]
+(a^N_l-a_l)\,\partial_\theta w_{i,l}(y,\mu^l).
\end{aligned}
\]
By the weighted Lipschitz bound on $\partial_\theta\nabla W_{i,s,l}$ in Assumption~\ref{ass:theta}, the
first bracket is at most $C\int(1+|x-z|^q+|y-z|^q)\,\nu^l(dz)\,|x-y|\le C(1+|x|^q+|y|^q+m_q(\nu^l))|x-y|$.
For the second, let $\pi$ be an optimal coupling for $\mathcal W_2(\nu^l,\mu^l)$, the same bound and
the Cauchy--Schwarz inequality give
\[
\int\big(1+|y-z|^q+|y-z'|^q\big)|z-z'|\,\pi(dz,dz')\le C\big(1+|y|^q+m_{2q}(\nu^l)^{1/2}+m_{2q}(\mu^l)^{1/2}\big)\mathcal W_2(\nu^l,\mu^l).
\]
The third term is at most $C\varepsilon_N\kappa(y,\mu)$ by the
growth part of Assumption \ref{ass:theta}. Summing, with $a^N_l\le1$ and
$\sum_l\mathcal W_2(\nu^l,\mu^l)\le\sqrt M\,\mathcal W^M_2(\nu,\mu)$, gives \eqref{eq:sens-diff}.

Now let $A:=G^{i,k}_t$, $B:=\partial_\theta b_i(\overline X^{i,k}_t,\mu_t;\theta_0)$,
$D:=X^{i,k}_t-\overline X^{i,k}_t$, and let
$w:=1+|X^{i,k}_t|^q+|\overline X^{i,k}_t|^q+\sum_lm_q(\mu^{l,N}_t)$ and
$w':=1+|\overline X^{i,k}_t|^q+\sum_lm_{2q}(\mu^{l,N}_t)^{1/2}+\sum_lm_{2q}(\mu^l_t)^{1/2}$ be the
weights of \eqref{eq:sens-diff}, whose moments of every order are bounded by
Lemma~\ref{lem:moments}. By the Cauchy--Schwarz inequality and Lemma~\ref{lem:moments},
\begin{align*}
& \mathbb E\big(w^2|D|^2\big)\le\big(\mathbb Ew^4\big)^{1/2}\big(\mathbb E|D|^4\big)^{1/2}
\le C\big(\mathbb E|D|^2\big)^{1/4}\big(\mathbb E|D|^6\big)^{1/4}\le C\,e_N(t)^{1/4} \; \text{and} \;
\\
& \mathbb E\big(w'^2\mathcal W^M_2(\mu^N_t,\mu_t)^2\big)\le C\big(\mathbb E\,\mathcal W^M_2(\mu^N_t,\mu_t)^4\big)^{1/2} 
\end{align*}
since $\mathbb E|D|^6$ is bounded by Lemma~\ref{lem:moments}. Since $A^\top A-B^\top B=A^\top(A-B)+(A-B)^\top B$,
\[
\begin{aligned}
\mathbb E\big|\phi^N_i(X^{i,k}_t,\mu^N_t)-\phi_i(\overline X^{i,k}_t,\mu_t)\big|
&\le\big(\mathbb E|A-B|^2\big)^{1/2}\big(\mathbb E(|A|+|B|)^2\big)^{1/2}\\
&\le C'\Big(e_N(t)^{1/4}+\big(\mathbb E\,\mathcal W^M_2(\mu^N_t,\mu_t)^4\big)^{1/2}+\varepsilon_N^2\Big)^{1/2}.
\end{aligned}
\]
Averaging over $(i,k)$ and integrating in $t$,
\[
\mathbb E|\Gamma_N-\overline\Gamma_N|\le C'T\max_i\sigma_i^{-2}\Big(\sup_{t\le T}e_N(t)^{1/4}+\sup_{t\le T}\big(\mathbb E\,\mathcal W^M_2(\mu^N_t,\mu_t)^4\big)^{1/2}+\varepsilon_N^2\Big)^{1/2}\longrightarrow0
\]
by Proposition~\ref{prop:chaos}(b),(d) and $\varepsilon_N\to0$. Together with 3a,
$\Gamma_N\to I_{\boldsymbol{\theta}_0}$ in $L^1(\mathbb{P}^N_{\boldsymbol{\theta}_0})$, which implies (B).
 
\emph{Step 4: conclusion.}
Steps 0--3 verify every hypothesis of Lemma~\ref{lem:A} with $I=I_{\boldsymbol{\theta}_0}$, which
yields both claims.
\end{proof}
 
\begin{corollary}[Contiguity]\label{cor:contig}
Under the hypotheses of Theorem~\ref{thm:LAN}, $\mathbb{P}^N_{\boldsymbol{\theta}_0+\boldsymbol{h}_N/\sqrt N}$ and $\mathbb{P}^N_{\boldsymbol{\theta}_0}$ are mutually
contiguous for every $\boldsymbol{h}_N\to \boldsymbol{h}$.
\end{corollary}
 
\begin{proof}
By Theorem~\ref{thm:LAN}, under $\mathbb{P}^N_{\boldsymbol{\theta}_0}$ the log-likelihood ratio converges in
law to $\mathcal N(-\frac12 v,v)$ with $v=\boldsymbol{h}^\top I_{\boldsymbol{\theta}_0}\boldsymbol{h}$, and
$\mathbb E e^Z=1$ for $Z\sim \mathcal N(-\frac12 v,v)$. Le Cam's first lemma
\cite[Lemma~6.4 and Example~6.5]{van2000asymptotic} applies.
\end{proof}
 
\begin{remark}\label{rem:LAN}
(i) \emph{Where the mean-field limit enters.} Neither the likelihood nor the score
involves $\mu_t$ and only the observed empirical measures $\mu^N_t$ appear. The limit
law enters only in Step~3 of the proof of Theorem~\ref{thm:LAN}, as the value of the
deterministic limit of the observed information $\Gamma_N$. It is because this limit
is deterministic that Step~4 of Lemma~\ref{lem:A} produces a normal, rather than a
mixed normal, limit.
 
(ii) \emph{Affine drifts.} If $\boldsymbol{\theta}\mapsto b^N_i$ is affine, then
$H^{i,k}\equiv0$ and $\rho_N\equiv0$, so the log-likelihood ratio equals
$\boldsymbol{h}_N^\top\Delta_N-\frac12\boldsymbol{h}_N^\top\Gamma_N\boldsymbol{h}_N$ exactly, and LAN reduces to (B).
 
(iii) \emph{Invertibility.} Theorem~\ref{thm:LAN} does not require $I_{\boldsymbol{\theta}_0}$ to be
invertible. Invertibility is used only for the maximum likelihood estimator and for
efficiency (Section~\ref{sec:MLE}).
\end{remark}

\subsection{The maximum likelihood estimator}
\label{sec:MLE}

We now apply the LAN expansion of Theorem \ref{thm:LAN} to the maximum
likelihood estimator. Recall that the interacting likelihood is the Girsanov
density itself,
\begin{equation}\label{eq:loglik-IPS}
\ell^N(X^N;\theta)=\sum_{i=1}^M\sum_{k=1}^{N_i}\Big[\frac1{\sigma_i^2}\int_0^Tb^N_i(X^{i,k}_t,\mu^N_t;\theta)\cdot dX^{i,k}_t-\frac1{2\sigma_i^2}\int_0^T\big|b^N_i(X^{i,k}_t,\mu^N_t;\theta)\big|^2dt\Big],
\end{equation}
which is a computable statistic of the observed path $X^N$, since the empirical
measures $\mu^N_t$ are functions of the data. The maximum likelihood estimator is
\begin{equation}
\label{eq:mle}
\hat{\boldsymbol{\theta}}_N \;\in\; \arg\max_{\boldsymbol{\theta} \in \Theta}\; \ell^N(X^N; \boldsymbol{\theta}).
\end{equation}
The subsection follows the classical programme of \cite[Chapter~5]{van2000asymptotic}:
existence and measurability (Lemma \ref{lem:existence}), consistency via a
uniform law of large numbers and identifiability (Theorem \ref{thm:consistency}),
and asymptotic linearity and normality via a one-step expansion of the score
equation (Theorem \ref{thm:normality}). We note that, exactly as in
\cite[Theorem~5.41]{van2000asymptotic}, the martingale structure of the score means that no
separate rate argument is needed. The remainder of the expansion is controlled
directly by consistency. Efficiency is then a corollary of Theorem
\ref{thm:LAN} via the convolution theorem of \cite[Chapter~8]{van2000asymptotic}.

\begin{assumption}\label{ass:MLE}
In addition to Assumptions~\ref{ass:init}--\ref{ass:theta}, assume that $N_i/N\to a_i>0$ for every $i$, that
$\theta_0\in\operatorname{int}\Theta$, and that:
\begin{enumerate}
\item[(i)] $\Theta\subset\mathbb R^p$ is compact and convex,
\item[(ii)] \emph{(identifiability, with the law frozen at $\theta_0$)} $A(\theta)>0$ for every
$\theta\ne\theta_0$, where
\[
A(\theta):=\sum_{i=1}^Ma_i\,\frac1{2\sigma_i^2}\int_0^T\mathbb E\big|b_i(\overline X^i_t,\mu_t;\theta)-b_i(\overline X^i_t,\mu_t;\theta_0)\big|^2dt
\]
and $\overline X^i$ is the McKean--Vlasov particle of species $i$ at $\theta_0$,
\item[(iii)] the Fisher information $I_{\theta_0}$ is invertible,
\item[(iv)] \emph{(used only in Theorem~\ref{thm:normality})} the maps
$\theta\mapsto\nabla V_{i,r}(x;\theta)$ and $\theta\mapsto\nabla W_{i,s,l}(x;\theta)$ are three times
continuously differentiable, with third derivatives bounded by $C(1+|x|^q)$. This holds
trivially for drifts that are affine in $\theta$, as in \eqref{eq:affine-drift}.
\end{enumerate}
\end{assumption}

\begin{remark}
Condition (ii) is the natural identifiability condition for observation over a fixed
horizon. The drift is learned only along the mean-field law at $\theta_0$, so two
parameters are indistinguishable precisely when their drifts, evaluated at $\mu_t$,
agree $\mu^i_t(dx)\,dt$-almost everywhere. We could have stated this condition in terms of Section~\ref{sec:ident}, but we include this global version for completeness. Condition (i) is the standard compactness
condition of \cite[Chapter~5]{van2000asymptotic}. Condition (iii) is used only for
asymptotic normality and efficiency.
\end{remark}

\begin{lemma}[Existence and measurability]\label{lem:existence}
Let Assumptions~\ref{ass:init}--\ref{ass:theta} hold, and define $\ell^N$ as in \eqref{eq:loglik-IPS}. Then,
almost surely, $\theta\mapsto\ell^N(X^N;\theta)$ is continuous on $\Theta$, and there exists a
measurable map $\hat\theta_N:\mathcal{C}^N\to\Theta$ such that $\hat\theta_N(X^N)$ satisfies
\eqref{eq:mle} almost surely.
\end{lemma}

\begin{proof}
See Appendix~\ref{app:existence}.
\end{proof}

\begin{theorem}[Consistency]\label{thm:consistency}
Under Assumption~\ref{ass:MLE}(i)--(ii), $\hat\theta_N\to\theta_0$ in
$\mathbb{P}^N_{\theta_0}$-probability.
\end{theorem}

\begin{proof}
We apply the argmax theorem \cite[Theorem~5.7]{van2000asymptotic}, with the notation of Section~\ref{sec:methodology}. Let
$\delta^{i,k}_t(\theta):=b^N_i(X^{i,k}_t,\mu^N_t;\theta)-b^N_i(X^{i,k}_t,\mu^N_t;\theta_0)$.
Substituting $dX^{i,k}_t=b^N_i(X^{i,k}_t,\mu^N_t;\theta_0)\,dt+\sigma_i\,dB^{i,k}_t$ in
\eqref{eq:loglik-IPS}, as in Step~1 of the proof of Theorem~\ref{thm:LAN}, gives
\[
M_N(\theta):=\frac1N\big(\ell^N(X^N;\theta)-\ell^N(X^N;\theta_0)\big)=\mathfrak M_N(\theta)-\mathfrak A_N(\theta),
\]
\[
\mathfrak M_N(\theta):=\frac1N\sum_{i,k}\frac1{\sigma_i}\int_0^T\delta^{i,k}_t(\theta)\cdot dB^{i,k}_t,\qquad
\mathfrak A_N(\theta):=\frac1N\sum_{i,k}\frac1{2\sigma_i^2}\int_0^T|\delta^{i,k}_t(\theta)|^2\,dt .
\]
We show $\sup_\theta|M_N(\theta)+A(\theta)|\to0$ in probability.

\emph{Step 1: the martingale part vanishes uniformly.} By Assumption~\ref{ass:theta},
the mean value theorem and the convexity of $\Theta$,
$|\delta^{i,k}_t(\theta)-\delta^{i,k}_t(\theta')|\le C|\theta-\theta'|\,\kappa(X^{i,k}_t,\mu^N_t)$.
The Burkholder--Davis--Gundy inequality, Jensen's inequality and Lemma~\ref{lem:moments} give, for every
$m\ge2$,
\[
\mathbb E|\mathfrak M_N(\theta)-\mathfrak M_N(\theta')|^m\le C_mN^{-m/2}|\theta-\theta'|^m,
\qquad\mathfrak M_N(\theta_0)=0 .
\]
Choosing $m>p$, Kolmogorov's continuity theorem \cite[Ch.~I]{RevuzYor1999} gives a
version of $\theta\mapsto\mathfrak M_N(\theta)$ that is continuous on $\Theta$ and satisfies
$\mathbb E\sup_\theta|\mathfrak M_N(\theta)|^m\le CN^{-m/2}\to0$.

\emph{Step 2: the compensator converges uniformly.}
Let $\psi_i(x,\nu;\theta):=|b_i(x,\nu;\theta)-b_i(x,\nu;\theta_0)|^2$, let $\psi^N_i$ be the
same with $b^N_i$, and use the coupling of Proposition~\ref{prop:chaos} at $\theta_0$,
with $D:=X^{i,k}_t-\overline X^{i,k}_t$. For the confining parts, the mean value theorem
in $\theta$ and the weighted Lipschitz bound in Assumption \ref{ass:theta} give uniformly in $\theta$,
\[
\big|[F_i(X;\theta)-F_i(X;\theta_0)]-[F_i(\overline X;\theta)-F_i(\overline X;\theta_0)]\big|
\le C\operatorname{diam}(\Theta)\big(1+|X|^q+|\overline X|^q\big)|D| .
\]
For the interaction parts, write
$G^N_i(X,\mu^N_t)-G_i(\overline X,\mu_t)$ as the sum of
$G^N_i(X,\mu^N_t)-G^N_i(\overline X,\mu^N_t)$, $G^N_i(\overline X,\mu^N_t)-G^N_i(\overline X,\mu_t)$ and
$G^N_i(\overline X,\mu_t)-G_i(\overline X,\mu_t)$. Proposition~\ref{prop:drift}(c) and~(b), whose
constants are uniform in $\theta$, bound the first two by
$C\omega|D|$ and $C\omega'\mathcal W^M_2(\mu^N_t,\mu_t)$, with
\[
\omega:=1+|X|^{q_W}+|\overline X|^{q_W}+m_{q_W}(\mu^{i,N}_t),\qquad
\omega':=1+|\overline X|^{q_W}+\textstyle\sum_l\big(m_{2q_W}(\mu^{l,N}_t)^{1/2}+m_{2q_W}(\mu^l_t)^{1/2}\big),
\]
and the polynomial growth of the kernels bounds the third by
$C\varepsilon_N\big(1+|\overline X|^{q_W+1}+\sum_lm_{q_W+1}(\mu^l_t)\big)$. With the
growth bound of Corollary~\ref{cor:growth}(i), this gives
\[
\sup_{\theta\in\Theta}\big|\psi^N_i(X,\mu^N;\theta)-\psi_i(\overline X,\mu;\theta)\big|
\le C\kappa_\gamma\Big(\big(\omega+|X|^q+|\overline X|^q\big)|D|+\omega'\,\mathcal W_2^M(\mu^N_t,\mu_t)+\varepsilon_N\kappa_\gamma\Big),
\]
with $\kappa_\gamma:=1+|X|^{\bar p}+|\overline X|^{\bar p}+\sum_l\big(m_{q_W+1}(\mu^{l,N}_t)+m_{q_W+1}(\mu^l_t)\big)$
and $\bar p$ as in Corollary~\ref{cor:growth}. All the weights have bounded moments of every
order by Lemma~\ref{lem:moments}, so by the Cauchy--Schwarz inequality the expectation of the
right side is at most
$C\big(\sup_{t\le T}\mathbb E|D|^2+\sup_{t\le T}\mathbb E\,\mathcal W^M_2(\mu^N_t,\mu_t)^2\big)^{1/2}+C\varepsilon_N$,
which tends to zero by Proposition~\ref{prop:chaos}(b)--(c). Hence
$\mathbb E\sup_\theta|\mathfrak A_N(\theta)-\overline{\mathfrak A}_N(\theta)|\to0$, where
\[
\overline{\mathfrak A}_N(\theta):=\sum_i\frac{N_i}N\cdot\frac1{N_i}\sum_kZ^{i,k}(\theta),\qquad
Z^{i,k}(\theta):=\frac1{2\sigma_i^2}\int_0^T\psi_i(\overline X^{i,k}_t,\mu_t;\theta)\,dt .
\]
By Proposition~\ref{prop:chaos}(a), the $Z^{i,k}$ are i.i.d.\ in $k$, continuous in
$\theta$, with $\mathbb E\sup_\theta Z^{i,1}(\theta)<\infty$ by Corollary~\ref{cor:growth}(i)
and Lemma~\ref{lem:moments}. The uniform law of large numbers for such classes on the compact set $\Theta$
\cite[Example~19.8]{van2000asymptotic} (whose conclusion depends only on the law of the
sample) and $N_i/N\to a_i$ give
$\sup_\theta|\overline{\mathfrak A}_N(\theta)-A(\theta)|\to0$ in probability.

\emph{Step 3: identification and conclusion.} $A$ is continuous by dominated
convergence, $A(\theta_0)=0$, and $A(\theta)>0$ for $\theta\ne\theta_0$ by
Assumption~\ref{ass:MLE}(ii). By compactness,
$\inf_{|\theta-\theta_0|\ge\varepsilon}A(\theta)>0$ for every $\varepsilon>0$. Steps 1--2 give
$\sup_\theta|M_N(\theta)+A(\theta)|\to0$ in probability. Since $\hat\theta_N$ maximises $M_N$
and $M_N(\theta_0)=0$, \cite[Theorem~5.7]{van2000asymptotic} gives $\hat\theta_N\to\theta_0$
in probability.
\end{proof}

\begin{theorem}[Asymptotic linearity and normality]
\label{thm:normality}
Under Assumption~\ref{ass:MLE},
\begin{equation}
\label{eq:linearity}
\sqrt{N}\, \big( \hat{\boldsymbol{\theta}}_N - \boldsymbol{\theta}_0 \big)
\;=\; I_{\boldsymbol{\theta}_0}^{-1}\, \Delta_N \;+\; o_{\mathbb{P}^N_{\boldsymbol{\theta}_0}}(1),
\qquad\text{hence}\qquad
\sqrt{N}\, \big( \hat{\boldsymbol{\theta}}_N - \boldsymbol{\theta}_0 \big)
\xrightarrow{d} \mathcal{N}\!\left(0,\, I_{\boldsymbol{\theta}_0}^{-1}\right)
\ \ \text{under } \mathbb{P}^N_{\boldsymbol{\theta}_0},
\end{equation}
where $\Delta_N = N^{-1/2} \dot{\ell}^N_{\boldsymbol{\theta}_0}(X^N)$ is the central sequence of
Theorem \ref{thm:LAN}.
\end{theorem}

\begin{proof}
By Theorem \ref{thm:consistency} and $\boldsymbol{\theta}_0\in\operatorname{int}\Theta$ (Assumption~\ref{ass:MLE}),
$\hat{\boldsymbol{\theta}}_N$ is eventually interior, so the score equation
$\dot{\ell}^N_{\hat{\boldsymbol{\theta}}_N}(X^N) = 0$ holds with probability tending to one.
Differentiating \eqref{eq:loglik-IPS} and applying Girsanov's theorem under $\mathbb{P}^N_{\boldsymbol{\theta}_0}$, a first-order expansion at $\boldsymbol{\theta}_0$ with integral remainder gives
\begin{equation}
\label{eq:score-expansion}
0 = \dot\ell^N_{\theta_0} + \Big[ \int_0^1 \nabla_\theta \dot\ell^N_{\theta_0 + \tau(\hat\theta_N - \theta_0)} \,\mathrm{d}\tau \Big] (\hat\theta_N - \theta_0)
\end{equation}
Write $A_N(\boldsymbol{\theta}) := - N^{-1} \nabla_{\boldsymbol{\theta}} \dot{\ell}^N_{\boldsymbol{\theta}}(X^N)$. Under
$\mathbb{P}^N_{\boldsymbol{\theta}_0}$,
\[
A_N(\boldsymbol\theta)=\frac1N\sum_{i,k}\frac1{\sigma_i^2}\int_0^T\Big(\partial_{\boldsymbol\theta}(b^N_i)^\top\partial_{\boldsymbol\theta}b_i^N
-\partial^2_{\boldsymbol\theta}b^N_i\big[b^N_i(\boldsymbol\theta_0)-b^N_i(\boldsymbol\theta)\big]\Big)dt
-\frac1N\sum_{i,k}\frac1{\sigma_i}\int_0^T\partial^2_{\boldsymbol\theta}b^N_i\,dB^{i,k}_t,
\]
with coefficients at $(X^{i,k}_t,\mu^N_t;\boldsymbol\theta)$. By Assumption~\ref{ass:MLE}(iv),
\eqref{eq:kappa-bound} and Lemma~\ref{lem:moments}, the time integral is Lipschitz in
$\boldsymbol\theta$ with an $O_{\mathbb{P}^N_{\boldsymbol{\theta}_0}}(1)$ constant, and, as in Step~1 of the proof
of Theorem~\ref{thm:consistency} (Burkholder--Davis--Gundy and Kolmogorov's continuity
theorem), the martingale term is $O_{\mathbb{P}^N_{\boldsymbol{\theta}_0}}(N^{-1/2})$ uniformly in
$\boldsymbol\theta$. For drifts affine in $\boldsymbol\theta$, $\partial^2_{\boldsymbol\theta}b_i\equiv0$ and
$A_N(\boldsymbol\theta)=\Gamma_N$ for every $\boldsymbol\theta$. Write $\bar A_N:=\int_0^1A_N\big(\boldsymbol{\theta}_0+\tau(\hat{\boldsymbol{\theta}}_N-\boldsymbol{\theta}_0)\big)\,d\tau$, so that \eqref{eq:score-expansion} reads $0=\dot\ell^N_{\boldsymbol{\theta}_0}-N\bar A_N(\hat{\boldsymbol{\theta}}_N-\boldsymbol{\theta}_0)$. In all cases consistency gives $\bar A_N = A_N(\boldsymbol{\theta}_0) + o_{\mathbb{P}^N_{\boldsymbol{\theta}_0}}(1)$. At
$\boldsymbol{\theta}_0$,
\begin{equation}
\label{eq:hessian}
A_N(\boldsymbol{\theta}_0)
\;=\; \frac{1}{N} \sum_{i,k} \frac{1}{\sigma_i^2} \int_0^T
\partial_{\boldsymbol{\theta}} (b^N_i)^{\top}\, \partial_{\boldsymbol{\theta}} b^N_i\, dt
\;-\; \frac{1}{N} \sum_{i,k} \frac{1}{\sigma_i} \int_0^T
\partial^2_{\boldsymbol{\theta}} b^N_i\, dB^{i,k}_t ,
\end{equation}
with all coefficients evaluated at $(X^{i,k}_t, \mu^N_t; \boldsymbol{\theta}_0)$. The first
term is $\Gamma_N$ and converges in probability to $I_{\boldsymbol{\theta}_0}$ by Step~3 of the
proof of Theorem \ref{thm:LAN}. The second is a martingale whose bracket has expectation
$O(N^{-1})$ by \eqref{eq:kappa-bound} and \eqref{eq:Kr}, hence vanishes in
probability. Therefore $\bar A_N = I_{\boldsymbol{\theta}_0} +
o_{\mathbb{P}^N_{\boldsymbol{\theta}_0}}(1)$, which is invertible with probability tending to
one by Assumption \ref{ass:MLE}(iii). Solving \eqref{eq:score-expansion},
\begin{equation*}
\sqrt{N}\,\big(\hat{\boldsymbol{\theta}}_N - \boldsymbol{\theta}_0\big)
\;=\; \bar A_N^{-1}\, \frac{1}{\sqrt{N}}\,
\dot{\ell}^N_{\boldsymbol{\theta}_0}(X^N)
\;=\; I_{\boldsymbol{\theta}_0}^{-1}\, \Delta_N + o_{\mathbb{P}^N_{\boldsymbol{\theta}_0}}(1),
\end{equation*}
and the distributional statement follows from $\Delta_N \xrightarrow{d}
\mathcal N(0, I_{\boldsymbol{\theta}_0})$ (Theorem \ref{thm:LAN}) and Slutsky's lemma.
\end{proof}

\begin{corollary}[Rate of convergence]
\label{cor:rate}
Under the hypotheses of Theorem \ref{thm:normality}, the estimator is
$\sqrt{N}$-consistent, that is $\sqrt{N}\,(\hat{\boldsymbol{\theta}}_N - \boldsymbol{\theta}_0) =
O_{\mathbb{P}^N_{\boldsymbol{\theta}_0}}(1)$.
\end{corollary}

\begin{proof}
Immediate from \eqref{eq:linearity}, since $I_{\boldsymbol{\theta}_0}^{-1}\Delta_N$ converges
in distribution. We record the rate separately and emphasise that, as in \cite[Theorem~5.41]{van2000asymptotic}, it was not
needed as an input to Theorem \ref{thm:normality}.
\end{proof}

\begin{corollary}[Asymptotic efficiency]\label{cor:efficiency}
Under the hypotheses of Theorem~\ref{thm:normality}, $\hat\theta_N$ is asymptotically efficient at $\theta_0$, it
is regular, and its limit law $\mathcal N(0,I_{\theta_0}^{-1})$ has the smallest covariance among
limit laws of regular estimators. Here an estimator $T_N$ is \emph{regular} at $\theta_0$ if, for
every $h\in\mathbb R^p$, $\sqrt N(T_N-\theta_0-h/\sqrt N)$ converges in law under
$\mathbb P^N_{\theta_0+h/\sqrt N}$ to a limit that does not depend on $h$.
\end{corollary}

\begin{proof}
By Theorem~\ref{thm:LAN} the experiment $\mathcal E_N$ is LAN at $\theta_0$, so
$\log\big(d\mathbb P^N_{\theta_0+h/\sqrt N}/d\mathbb P^N_{\theta_0}\big)
=h^\top\Delta_N-\tfrac12h^\top I_{\theta_0}h+o_{\mathbb P^N_{\theta_0}}(1)$, and by \eqref{eq:linearity}
$\sqrt N(\hat\theta_N-\theta_0)=I_{\theta_0}^{-1}\Delta_N+o_{\mathbb P^N_{\theta_0}}(1)$. Since
$\Delta_N\Rightarrow\mathcal N(0,I_{\theta_0})$, these two converge jointly under
$\mathbb P^N_{\theta_0}$ to a Gaussian limit in which their covariance is
$I_{\theta_0}^{-1}I_{\theta_0}h=h$. Le Cam's third lemma \cite[Example~6.7]{van2000asymptotic} then gives
$\sqrt N(\hat\theta_N-\theta_0-h/\sqrt N)\Rightarrow\mathcal N(0,I_{\theta_0}^{-1})$ under
$\mathbb P^N_{\theta_0+h/\sqrt N}$ for every $h$, so $\hat\theta_N$ is regular. The convolution
theorem \cite[Theorem~8.3]{van2000asymptotic}, whose proof uses differentiability in quadratic mean only through
LAN, then states that the limit law of any regular estimator is a convolution
$\mathcal N(0,I_{\theta_0}^{-1})*L$ for some law $L$, for $\hat\theta_N$ the second factor is
degenerate, so it attains the bound. (Equivalently, $\hat\theta_N$ attains the local asymptotic
minimax bound of \cite[Theorem~8.11]{van2000asymptotic} for bowl-shaped loss functions.)
\end{proof}

\section{Numerical experiments}
\label{sec:Numerics}
We revisit the two-species coupled Ornstein--Uhlenbeck system of Example~\ref{ex:coupled-OU} with constant centres $c_i$ to illustrate our methodology and theoretical results \starfootnote{Code available at \url{https://github.com/OllieNash/Likelihood_multi_species}}.
\[
dX^i_t=-\Big(\theta_i\big(X^i_t-c_i\big)+\frac12\sum_{l=1}^{2}\alpha_{i,l}\big(X^i_t-\langle\mu^l_t\rangle\big)\Big)dt+\sigma_i\,dB^i_t .
\]
We will use the following parameter values:
\begin{itemize}
\item Confining for system 1: $\theta_1=1$
\item Confining for system 2: $\theta_2=1$
\item Self-interaction for system 1: $\alpha_{1,1}=1$
\item Self-interaction for system 2: $\alpha_{2,2}=1$
\item Cross-interaction: $\alpha_{1,2}=\alpha_{2,1}=1$
\item Noise: $\sigma_i = \frac{1}{2}$
\end{itemize}
For these values each particle reverts to the true mean of its species at rate $\kappa_i=\theta_i+\frac12(\alpha_{i,i}+\alpha_{i,i'})=2$. At stationarity, species $i$ therefore has law $\mathcal N\big(\mu^\infty_i,\sigma_i^2/4\big)$, where $\mu^\infty_i$ is its stationary true mean.

We initialise both species from stationarity, so that the true means are constant on $[0,T]$. We focus on parameter estimation in two distinct cases, providing numerical results to support Sections~\ref{sec:ident}--\ref{sec:Theory}. We set $\Delta t =0.1, T=500$. Since $\alpha_{1,2}=\alpha_{2,1}$, we write $\alpha_{1,2}$ for the cross-interaction coefficient, and estimate it together with $\theta_2$ from the particles of species 2 in our two following examples.

\subsection{Common centre, $c_1=c_2=0$}
\begin{figure}[H]
    \centering
    \begin{tabular}{@{}cc@{}}
        \includegraphics[width=0.48\textwidth]{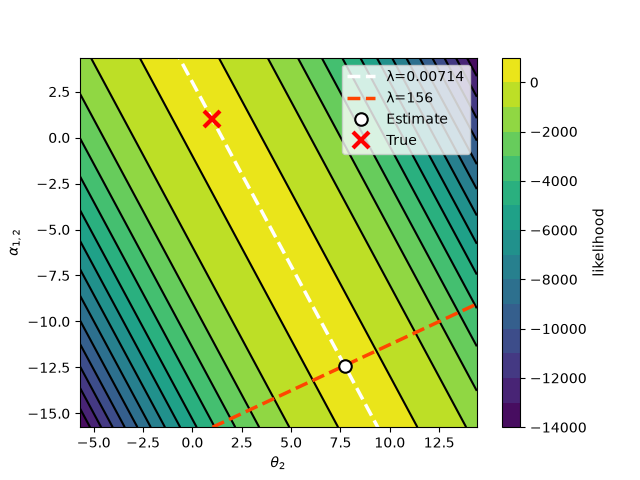} &
        \includegraphics[width=0.48\textwidth]{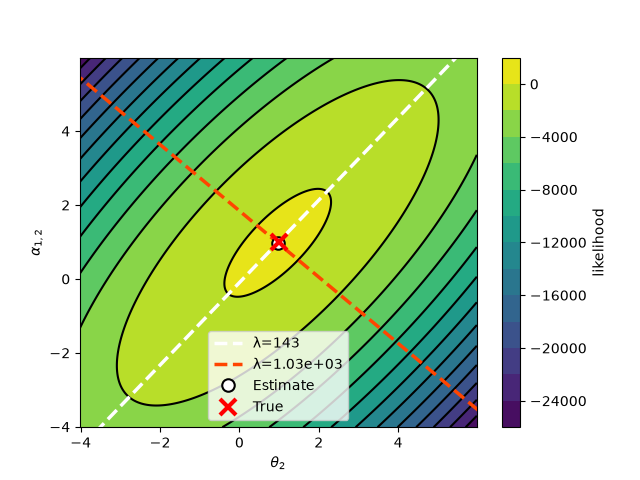} \\
        \small (a) Common centre ($c_1=c_2=0$) & 
        \small (b) Distinct centres ($c_1=2, c_2=0$)
    \end{tabular}
    \caption{Log-likelihood surface over $(\theta_2, \alpha_{1,2})$ for (a) common centre ($c_1=c_2=0$) and (b) distinct centres ($c_1=2, c_2=0$). The dashed lines are the eigenvector directions of the Hessian of the log-likelihood at the maximiser, labelled by their eigenvalues $\lambda$, the circle marks the maximum likelihood estimate and the cross the true value. In (a) the flat direction is the null direction of Example~\ref{ex:coupled-OU}(d), along which $\theta_2+\frac12\alpha_{1,2}$ is constant.}
    \label{fig:label1}
\end{figure}

The true means coincide with the centre, $\mu^\infty_1=\mu^\infty_2=0$. This is case (d) of Example~\ref{ex:coupled-OU} for both species. Only the net linear coefficient $\theta_i+\frac12(\alpha_{i,i}+\alpha_{i,i'})$ is identifiable, so we estimate one parameter at a time, with the other two held at their true values. We estimate $\hat \theta_2 = 0.9838$. We are unable to jointly estimate $(\hat \theta_2,\hat \alpha_{1,2})$ together and this is reflected in Figure~\ref{fig:label1}.  The flatness of the likelihood verifies that we have no identifiability and is consistent with Example~\ref{ex:coupled-OU}. 

\subsection{Distinct centres, $c_1=2$, $c_2=0$}
Each species is drawn a quarter of the way towards the other's centre, and the true means are
\[
\mu^\infty_1=\tfrac32,\qquad \mu^\infty_2=\tfrac12 .
\]
For species $2$ the displacements from its centre are $\mu^\infty_2-c_2=\frac12$ and $\mu^\infty_1-c_2=\frac32$, so that $\mu_2-c_2=\lambda(\mu_1-c_2)$ with $\lambda=\frac13$. This is case (b) of Example~\ref{ex:coupled-OU} with the species labels exchanged. We can therefore estimate two parameters at a time finding $(\hat \theta_2, \hat \alpha_{1,2}) = (0.9656,0.9779)$

\subsubsection{Theoretical results for maximum likelihood estimator}
\begin{figure}[H]
    \centering
    \includegraphics[width=1\textwidth]{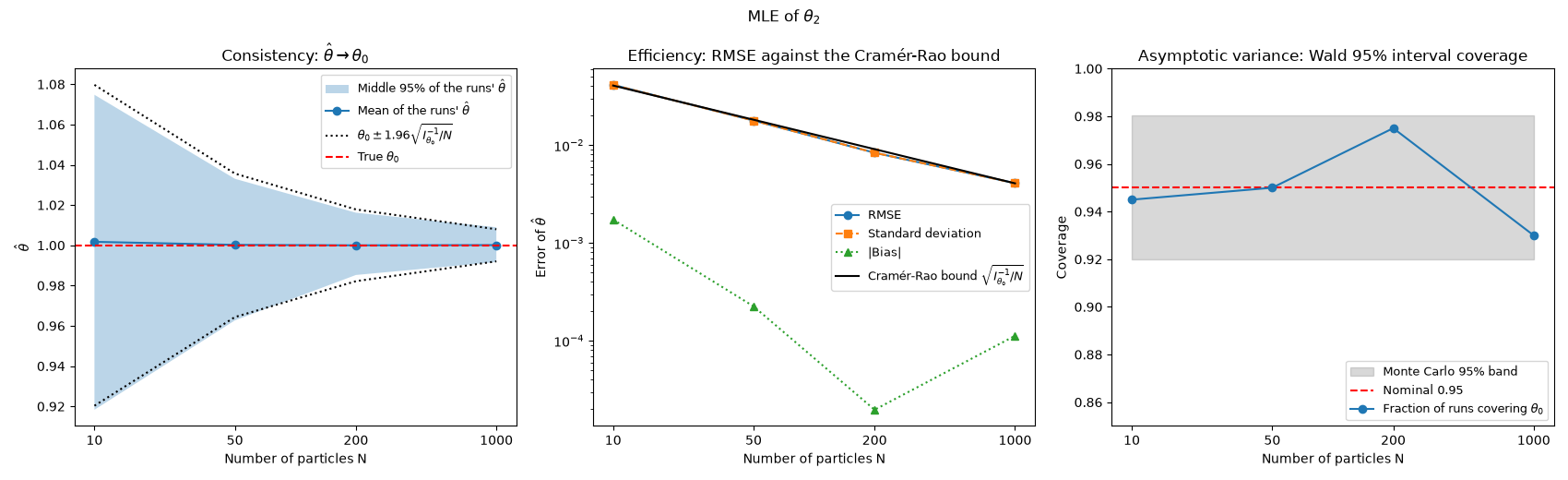}
    \caption{Consistency, efficiency and asymptotic variance for $\theta_2$}
    \label{fig:label3}
\end{figure}

\begin{figure}[H]
    \centering
    \includegraphics[width=1\textwidth]{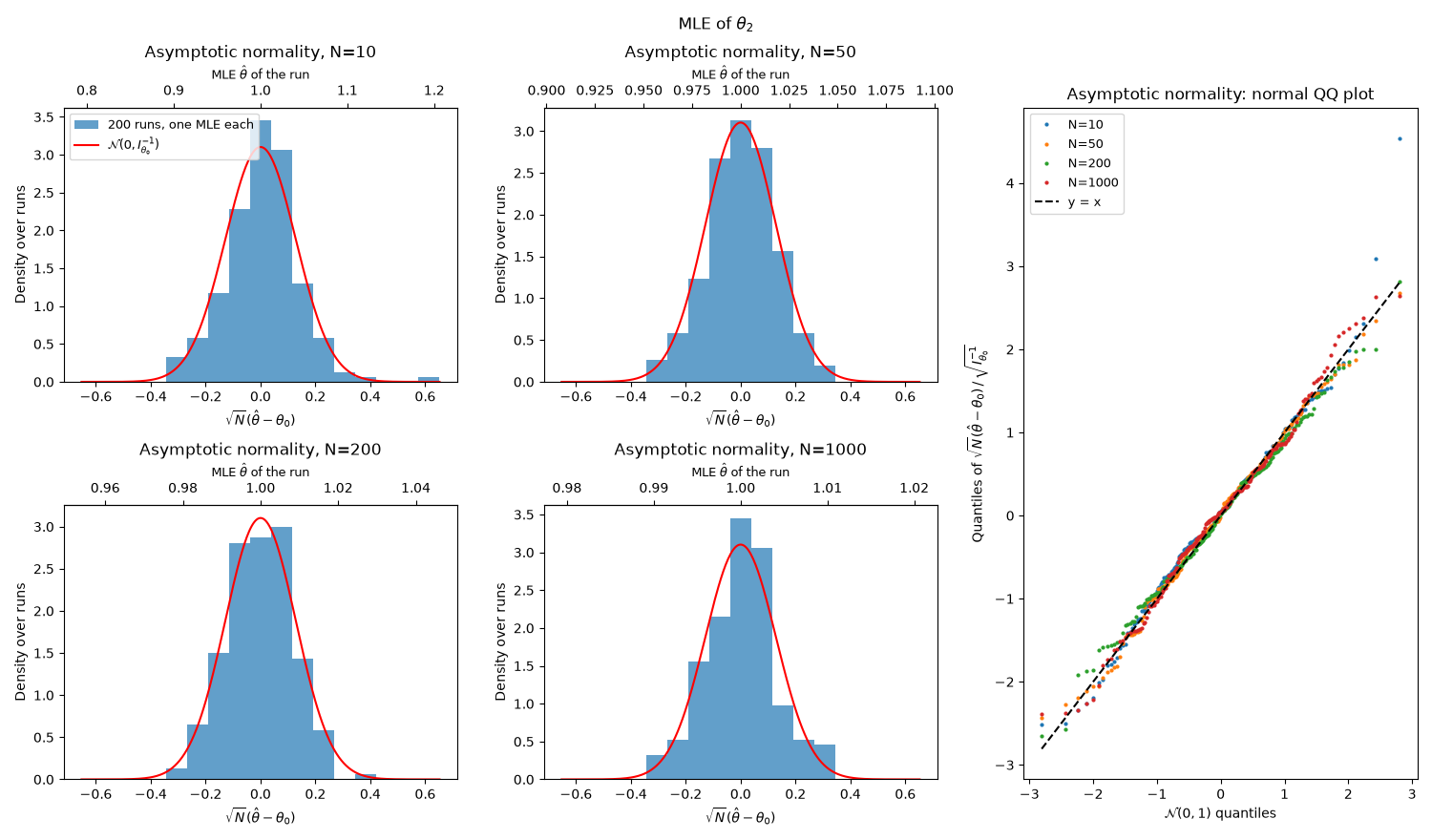}
    \caption{Asymptotic normality for $\theta_2$}
    \label{fig:label4}
\end{figure}

\begin{figure}[H]
    \centering
    \includegraphics[width=1\textwidth]{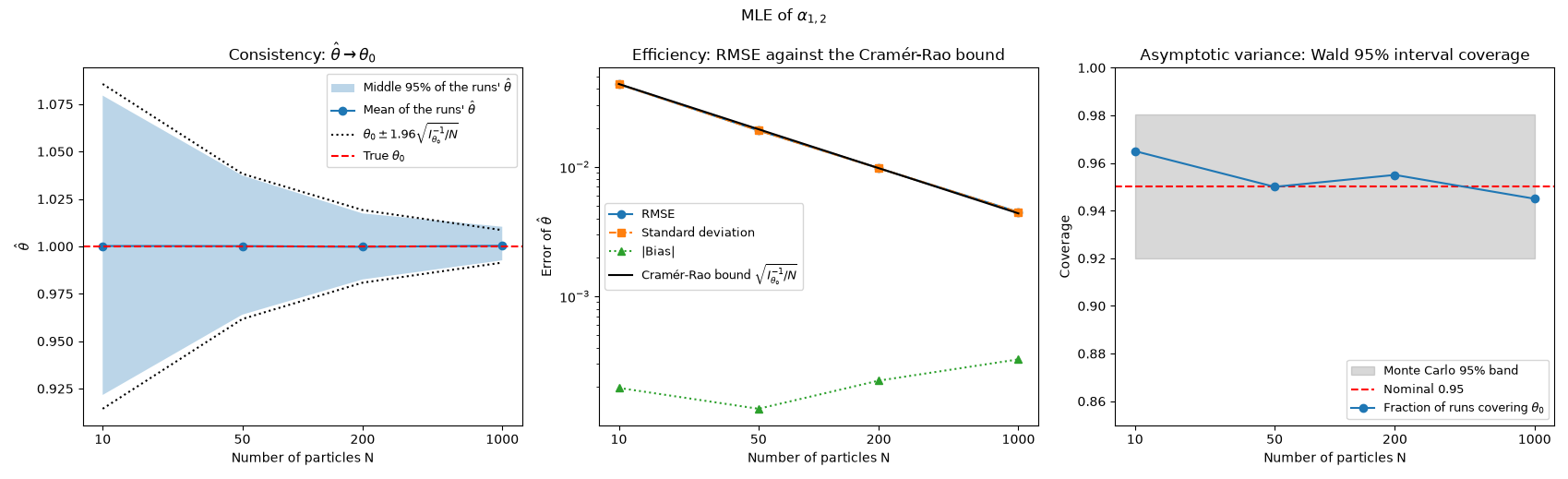}
    \caption{Consistency, efficiency and asymptotic variance for $\alpha_{1,2}$}
    \label{fig:label5}
\end{figure}

\begin{figure}[H]
    \centering
    \includegraphics[width=1\textwidth]{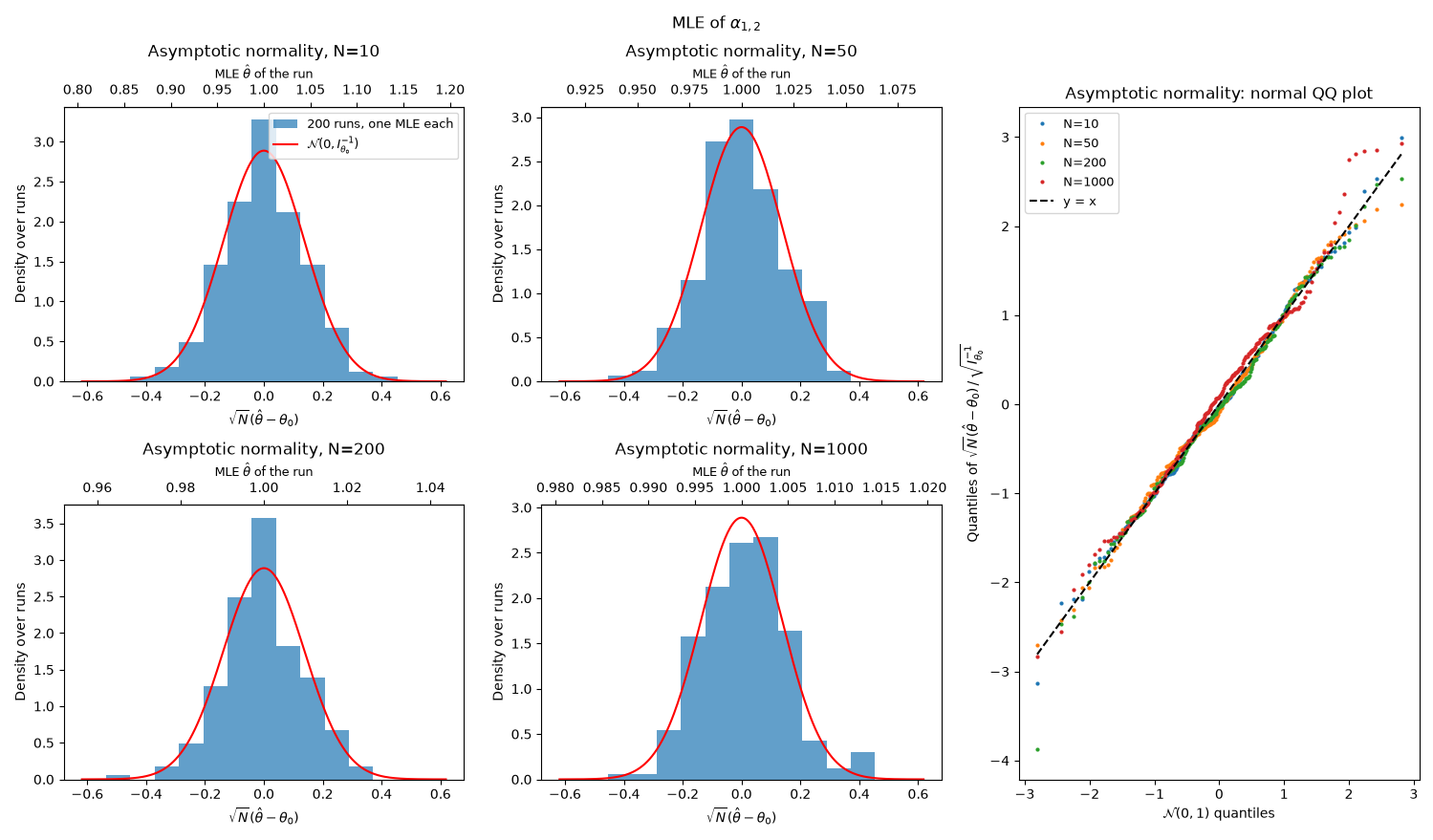}
    \caption{Asymptotic normality for $\alpha_{1,2}$}
    \label{fig:label6}
\end{figure}

For our jointly estimated parameters we provide numerical experiments to support consistency and efficiency results for $\hat \theta_2$ in Figure~\ref{fig:label3} and $\hat \alpha_{1,2}$ in Figure~\ref{fig:label5}. For asymptotic normality we refer to Figures \ref{fig:label4} and \ref{fig:label6} for $\hat \theta_2$ and $\hat \alpha_{1,2}$ respectively. For each $N\in\{10,50,200,1000\}$, we simulate 200 independent realisations of the particle system as our theoretical results are in the large $N$ limit. The Fisher information $I_{\theta_0}$ used throughout is the analytic limiting information.

\textbf{Consistency.} The left panels of Figures~\ref{fig:label3} and~\ref{fig:label5} show that the sample mean of the estimator is close to the true value at every $N$. For $\alpha_{1,2}$ it is within $3\times10^{-4}$ at every $N$. For $\theta_2$ it is within $2\times10^{-4}$ for $N\geq50$, and the largest deviation is $1.7\times10^{-3}$ at $N=10$. The central $95\%$ of the estimates contracts as $N$ grows. For $\theta_2$ it narrows from approximately $[0.92,1.07]$ at $N=10$ to $[0.992,1.008]$ at $N=1000$. Likewise for $\alpha_{1,2}$, from $[0.92,1.08]$ to $[0.991,1.009]$. In both cases it agrees with the asymptotic band $\theta_0\pm1.96\sqrt{I_{\theta_0}^{-1}/N}$, so both estimators concentrate at rate $N^{-1/2}$.

\textbf{Efficiency.} In the middle panels of Figures~\ref{fig:label3} and~\ref{fig:label5} the root mean squared error and the standard deviation coincide and follow the Cram\'er--Rao bound $\sqrt{I_{\theta_0}^{-1}/N}$ over two decades of $N$. The RMSE decreases from $0.0413$ and $0.0435$ at $N=10$ to $0.0041$ and $0.0045$ at $N=1000$ for $\theta_2$ and $\alpha_{1,2}$ respectively. The absolute bias is much smaller than the RMSE. For $\alpha_{1,2}$ it stays between about $1\times10^{-4}$ and $3\times10^{-4}$, and for $\theta_2$ it ranges from about $2\times10^{-5}$ at $N=200$ to $1.7\times10^{-3}$ at $N=10$. For both parameters it is more than an order of magnitude below the RMSE and within two Monte Carlo standard errors ($\mathrm{sd}/\sqrt{200}$) of zero at every $N$. The error is therefore variance-dominated, and both estimators attain the asymptotic efficiency bound.

\textbf{Asymptotic variance.} The right panels of Figures~\ref{fig:label3} and~\ref{fig:label5} show the coverage of Wald $95\%$ confidence intervals computed from the analytic information. The coverages are $0.945$, $0.95$, $0.975$ and $0.93$ for $\theta_2$, and $0.965$, $0.95$, $0.955$ and $0.945$ for $\alpha_{1,2}$, for $N=10,50,200,1000$. All lie within the Monte Carlo band $[0.92,0.98]$ for 200 runs, so the limiting variance $I_{\theta_0}^{-1}$ correctly describes the spread of the estimators.

\textbf{Asymptotic normality.} Figures~\ref{fig:label4} and~\ref{fig:label6} compare the empirical distribution of $\sqrt N(\hat\theta-\theta_0)$ with its limit $\mathcal N(0,I_{\theta_0}^{-1})$. For both parameters the histograms agree with the limiting density at every $N$. In the normal QQ plots, the standardised errors $\sqrt N(\hat\theta-\theta_0)/\sqrt{I_{\theta_0}^{-1}}$ lie on $y=x$ for all values of $N$, with deviation at the most extreme quantiles, as expected with 200 runs. The one clear exception is a single run for $\theta_2$ at $N=10$, with $\hat\theta\approx1.19$ and a standardised error of about $4.5$, which points to a slightly heavier right tail at $N=10$. No such run appears for $N\geq50$. Apart from this run, the Gaussian approximation is already accurate at $N=10$. This is expected because the drift is linear in each parameter. The estimation error is then a martingale normalised by its own quadratic variation, which is close to Gaussian at moderate $N$.

\section*{Funding acknowledgement}
{O.N. was supported by the UK Engineering and Physical Sciences Research Council (EPSRC) grant EP/Y034767/1 by the Collaborative Computational Modelling at the Interface Centre of Doctoral Training. G.A.P. is partially supported by an ERC-EPSRC Frontier Research Guarantee through Grant No. EP$/$X038645, ERC Advanced Grant No. 247031.}

\section*{AI-use acknowledgement}
We acknowledge the use of Anthropic's Claude Opus 5.5 model to assist with the research carried out. Precisely, for helping construct numerical experiments and verifying the proofs throughout the paper. Where it has proposed changes, these have been independently checked and verified for correctness. The authors take full responsibility for all statements and proofs throughout this paper.

\bibliographystyle{unsrt-initials}  
\bibliography{references}  


\appendix

\section{Preliminary Proofs}
\subsection{Proof of \texorpdfstring{Proposition~\ref{prop:drift}}{Proposition}}
\label{app:drift}
\begin{proof}
Throughout, $q\ge1$, $|a+b|^q\le2^{q-1}(|a|^q+|b|^q)$, $w$ denotes a Lipschitz-type kernel
(constant $L_W$) and $g=g_i$ the polynomial self-interaction of species $i$. There are at most
$S$ kernels for each pair of species, and $a^N_l\le1$, $\sum_la^N_l=1$.

\emph{(c).} For a Lipschitz-type kernel,
$|\int w(x-z)\,\nu^l(dz)-\int w(y-z)\,\nu^l(dz)|\le L_W|x-y|$, so the Lipschitz-type part of
$G^N_i$ is $SL_W$-Lipschitz in $x$. By (P3),
\begin{align*}
a^N_i\Big|\int\big(g(x-z)-g(y-z)\big)\,\nu^i(dz)\Big|
& \le C_W\int\big(1+|x-z|^{q_W}+|y-z|^{q_W}\big)\,\nu^i(dz)\,|x-y| \\
& \le C\big(1+|x|^{q_W}+|y|^{q_W}+m_{q_W}(\nu^i)\big)|x-y| .
\end{align*}

\emph{(b).} Let $\pi$ be an optimal coupling for $\mathcal W_2(\nu^l,\eta^l)$. For a
Lipschitz-type kernel,
\[
\Big|\int w(x-z)\,\nu^l(dz)-\int w(y-z')\,\eta^l(dz')\Big|
\le L_W\iint\big(|x-y|+|z-z'|\big)\,\pi(dz,dz')\le L_W\big(|x-y|+\mathcal W_2(\nu^l,\eta^l)\big),
\]
and summing, with $\sum_l\mathcal W_2(\nu^l,\eta^l)\le\sqrt M\,\mathcal W^M_2(\nu,\eta)$, gives the
second bound in (b). For the polynomial part, with $\pi$ optimal for $\mathcal W_2(\nu^i,\eta^i)$,
(P3) and the Cauchy--Schwarz inequality give
\[
a^N_i\Big|\int g(x-z)\,\nu^i(dz)-\int g(x-z')\,\eta^i(dz')\Big|
\le C_W\Big(\iint\big(1+|x-z|^{q_W}+|x-z'|^{q_W}\big)^2\pi(dz,dz')\Big)^{1/2}\mathcal W_2(\nu^i,\eta^i),
\]
which is at most $C\big(1+|x|^{q_W}+m_{2q_W}(\nu^i)^{1/2}+m_{2q_W}(\eta^i)^{1/2}\big)\mathcal W_2(\nu^i,\eta^i)$.
Since $F_i$ does not depend on the measure, this gives the first bound in (b).

\emph{(a).} Assumption~\ref{ass:potentials}(i) gives
$\big(F_i(x)-F_i(y)\big)\cdot(x-y)\le L_V|x-y|^2$, and (c) gives the bound $SL_W|x-y|^2$ for the
Lipschitz-type part. For the polynomial part, since $(x-z)-(y-z)=x-y$, (P2) gives
$-a^N_i\int\big(g(x-z)-g(y-z)\big)\cdot(x-y)\,\nu^i(dz)\le0$. Hence $C_L=L_V+SL_W$.

\emph{(d).} Exchanging the summation indices $k$ and $j$ and using that $g$ is odd (P1),
\[
\sum_{k,j}(x^j-y^j)\cdot\big[g(x^j-x^k)-g(y^j-y^k)\big]=-\sum_{k,j}(x^j-y^j)\cdot\big[g(x^k-x^j)-g(y^k-y^j)\big]
\]
averaging this with the original sum gives the identity in (d), and the right-hand side is
nonnegative by (P2), since $(x^k-x^j)-(y^k-y^j)$ is the difference of the two arguments of
$g$. For the second claim, the same exchange gives, with $\phi(x):=|x|^{r-2}x$,
\[
\sum_{k,j}\phi(x^k)\cdot g(x^k-x^j)=\frac12\sum_{k,j}\big(\phi(x^k)-\phi(x^j)\big)\cdot g(x^k-x^j),
\]
and the identity
$\phi(x)-\phi(y)=\tfrac12\big(|x|^{r-2}+|y|^{r-2}\big)(x-y)+\tfrac12\big(|x|^{r-2}-|y|^{r-2}\big)(x+y)$
splits the summand into two parts \cite[(2.11)]{chen2025superlinear}. The first is nonnegative,
because $z\cdot g(z)\ge0$ by (P1)--(P2). The second vanishes if $r=2$, is nonnegative if
$d_i=1$ (Remark~\ref{rem:potentials}), and is at least $-\tfrac{C_r}2\big(|x^k|^r+|x^j|^r\big)$
by (P4) otherwise. Summing over $k,j$ gives the bound $-\tfrac{C_rn}2\sum_k|x^k|^r$.

\emph{(e).} Let $\pi\in\Gamma(\nu,\eta)$. Since $\pi$ has marginals $\nu$ and $\eta$,
$(g\star\nu)(x)-(g\star\eta)(y)=\int\big[g(x-x')-g(y-y')\big]\pi(dx',dy')$, so the first
integral in (e) equals
\[
\iint(x-y)\cdot\big[g(x-x')-g(y-y')\big]\,\pi(dx,dy)\,\pi(dx',dy') .
\]
The measure $\pi\otimes\pi$ is invariant under exchanging $(x,y)$ and $(x',y')$, exchanging
them and using that $g$ is odd, then averaging, the integral equals
\[
\frac12\iint\big[(x-x')-(y-y')\big]\cdot\big[g(x-x')-g(y-y')\big]\,\pi(dx,dy)\,\pi(dx',dy')\ge0
\]
by (P2). All integrals are finite because $|g(z)|\le2C_W(1+|z|^{q_W+1})$ and
$\nu,\eta\in\mathcal P_{q_W+2}$. The second inequality in (e) is the continuous analogue of
(d), with $\phi(x)=|x|^{r-2}x$, exchanging $x$ and $x'$ under $\nu\otimes\nu$ gives
$\int\phi(x)\cdot(g\star\nu)(x)\,\nu(dx)=\frac12\iint\big(\phi(x)-\phi(x')\big)\cdot g(x-x')\,\nu(dx)\nu(dx')$,
which is at least $-\frac{C_r}4\iint\big(|x|^r+|x'|^r\big)\nu(dx)\nu(dx')=-\frac{C_r}2m_r(\nu)$, as in
(d), the integrals are finite since $\nu\in\mathcal P_{r+q_W}$.

The proof for $b_i$ and $G_i$ is identical, since $a_l\le1$ and $\sum_la_l=1$.
\end{proof}

\subsection{Proof of \texorpdfstring{Corollary~\ref{cor:growth}}{Corollary}}
\label{app:growth}
\begin{proof}
By Assumption~\ref{ass:potentials}(i), $|F_i(x)|\le R_iC_V(1+|x|^{p_V})$. Each Lipschitz-type
kernel has linear growth, so the Lipschitz-type part of $G^N_i$ is at most
$\sum_la^N_l\sum_s\int C_W(1+|x|+|z|)\,\nu^l(dz)\le SC_W\big(1+|x|+\sum_lm_1(\nu^l)\big)$. The
polynomial part is at most $a^N_i\int2C_W(1+|x-z|^{q_W+1})\,\nu^i(dz)\le C\big(1+|x|^{q_W+1}+m_{q_W+1}(\nu^i)\big)$.
Since $|x|\le1+|x|^{\bar p}$ and $m_1\le1+m_{q_W+1}$, this gives (i). For (ii),
Proposition~\ref{prop:drift}(a) with $y=0$ gives
$x\cdot b^N_i(x,\nu)\le C_L|x|^2+|x|\,|b^N_i(0,\nu)|$, and (i) at $x=0$ bounds
$|b^N_i(0,\nu)|\le C\big(1+\sum_lm_{q_W+1}(\nu^l)\big)$.
\end{proof}
\subsection{Proof of \texorpdfstring{Lemma~\ref{lem:moments}}{Lemma}}
\label{app:moments}
\begin{proof}[Proof of Lemma~\ref{lem:moments}]
Fix $r\ge2$. By It\^o's formula, with $\nabla|x|^r=r|x|^{r-2}x$ and
$\Delta|x|^r=r(r+d_i-2)|x|^{r-2}$,
\[
d|X^{i,k}_t|^r=\Big[r|X^{i,k}_t|^{r-2}X^{i,k}_t\cdot b^N_i(X^{i,k}_t,\mu^N_t;\theta)+\frac{\sigma_i^2}2\,r(r+d_i-2)|X^{i,k}_t|^{r-2}\Big]dt+r\sigma_i|X^{i,k}_t|^{r-2}X^{i,k}_t\cdot dB^{i,k}_t .
\]
\emph{Confining and Lipschitz-type parts.} By Assumption~\ref{ass:potentials}(i) with $y=0$,
the linear growth of the Lipschitz-type kernels, the bounds $|x|^{r-2}\le1+|x|^r$ and
$|x|^{r-1}m\le|x|^r+m^r$, and Jensen's inequality
$m_1(\mu^{l,N}_t)^r\le m_r(\mu^{l,N}_t)=N_l^{-1}\sum_j|X^{l,j}_t|^r$, these parts of the drift
term, together with the It\^o correction, are at most
$C\big(1+|X^{i,k}_t|^r+\sum_lN_l^{-1}\sum_j|X^{l,j}_t|^r\big)$, with $C$ independent of $N$, $t$
and $\theta$.

\emph{Polynomial part.} The polynomial self-interaction contributes
$-\frac rN\sum_j|X^{i,k}_t|^{r-2}X^{i,k}_t\cdot g_i(X^{i,k}_t-X^{i,j}_t)$. Summing over the
particles of species $i$ and applying Proposition~\ref{prop:drift}(d) with $n=N_i$ and
$x^k=X^{i,k}_t$. This sum is at most $\frac{rC_rN_i}{2N}\sum_k|X^{i,k}_t|^r$, path by path. The
super-linear growth of $g_i$ is therefore never estimated directly, only its sign after
symmetrisation is used. This is where (P1)--(P2) and (P4) enter.

\emph{Gronwall.} Let $\tau_R:=\inf\{t:|X^N_t|\ge R\}$ and
$A^R(t):=\max_iN_i^{-1}\sum_k\mathbb E|X^{i,k}_{t\wedge\tau_R}|^r$. Summing It\^o's formula over the
particles of each species, stopping the martingale term at $\tau_R$, and using that the
process coincides with its stopped version before $\tau_R$, we obtain
\[
A^R(t)\le\max_i\int|x|^r\mu^i_0(dx)+C\int_0^t\big(1+A^R(s)\big)\,ds .
\]
Gronwall's lemma bounds $A^R(t)$ uniformly in $R$, $N$, $t\le T$ and $\theta$. The
solution does not explode (Proposition~\ref{prop:IPS-strong}), so $\tau_R\to\infty$, and Fatou's
lemma bounds $\max_iN_i^{-1}\sum_k\mathbb E|X^{i,k}_t|^r$. The law of the interacting system is
exchangeable within each species, by pathwise uniqueness and the symmetry of the initial
law, so $\mathbb E|X^{i,k}_t|^r=N_i^{-1}\sum_{k'}\mathbb E|X^{i,k'}_t|^r$ for every $k$. This proves
the first claim for $r\ge2$, for $1\le r<2$, apply H\"older's inequality.

\emph{The McKean--Vlasov system.} Let $\overline X$ be a solution of \eqref{eq:MV} on
$[0,T']$, $T'\le T$, with finite moments of order $2q_W+2$, hence of every order (Step~1 of the
proof of Proposition~\ref{prop:MV}). It\^o's formula and the moment bounds, which make the
stochastic integral a true martingale, gives
\[
\frac{d}{dt}m_r(\mu^i_t)=\mathbb E\Big[r|\overline X^i_t|^{r-2}\overline X^i_t\cdot b_i(\overline X^i_t,\mu_t)+\frac{\sigma_i^2}2r(r+d_i-2)|\overline X^i_t|^{r-2}\Big].
\]
The confining and Lipschitz-type parts are bounded as above by
$C\big(1+m_r(\mu^i_t)+\sum_lm_r(\mu^l_t)\big)$. The polynomial part equals
$-ra_i\int|x|^{r-2}x\cdot(g_i\star\mu^i_t)(x)\,\mu^i_t(dx)\le\frac{ra_iC_r}2\,m_r(\mu^i_t)$, by
Proposition~\ref{prop:drift}(e). Gronwall's lemma gives
$\max_i\sup_{t\le T'}m_r(\mu^i_t)\le\big(\max_im_r(\mu^i_0)+CT\big)e^{CT}$, with $C$ independent of
$T'$, $\theta$ and the solution. This is the a priori bound used in Step~3 of the proof of
Proposition~\ref{prop:MV}, and applied to the solution constructed there, it gives the
second claim of Lemma~\ref{lem:moments}.
\end{proof}

\subsection{Proof of \texorpdfstring{Proposition~\ref{prop:IPS-strong}}{Proposition}}
\label{app:StrongSolIPS}
\begin{proof}
Write the interacting particle system \eqref{eq:IPS} as one SDE on $\mathbb R^{d_\star}$ with drift
$$f(x):=\Big(b^N_i\big(x^{i,k},\mu^N(x);\boldsymbol\theta\big)\Big)_{i,k},$$
where $\mu^N(x)$ is the tuple of empirical measures of the configuration $x$, and diffusion
matrix $\Sigma:=\mathrm{diag}(\sigma_iI_{d_i})$. The map $f$ is continuous and locally
Lipschitz, since every kernel is. It is one-sided Lipschitz, with a constant independent of $N$
(as in \cite[Lemma~2.7]{chen2025superlinear}). Indeed, write $u^{i,k}:=x^{i,k}-y^{i,k}$ and
$|u|^2:=\sum_{i,k}|u^{i,k}|^2$. The confining part contributes at most $L_V|u|^2$. Each
Lipschitz-type interaction term contributes at most
$$\frac{L_W}{N}\sum_{i,k}\sum_{l,j}\big(|u^{i,k}|+|u^{l,j}|\big)|u^{i,k}|\le2L_W|u|^2$$
by the Cauchy--Schwarz inequality, and there are at most $S$ such terms per pair of species.
The polynomial self-interaction contributes
$$-\frac1N\sum_i\sum_{k,j=1}^{N_i}u^{i,k}\cdot\big[g_i(x^{i,k}-x^{i,j})-g_i(y^{i,k}-y^{i,j})\big]\le0$$
by Proposition~\ref{prop:drift}(d). Hence $(f(x)-f(y))\cdot(x-y)\le(L_V+2SL_W)|x-y|^2$.
Lemma~\ref{lem:additive}, with $\xi=(X^{i,k}_0)_{i,k}$ and $\beta=(B^{i,k})_{i,k}$, gives a
unique strong solution $X^N=F(\xi,\beta)$, and uniqueness in law. Its law
$\mathbb P^N_{\boldsymbol\theta}$ on $(\mathcal C^N,\mathcal F^N_T)$ is a probability measure
under which the canonical process solves \eqref{eq:IPS}, driven by the Brownian motions
$\sigma_i^{-1}\big(X^{i,k}_t-X^{i,k}_0-\int_0^tb^N_i(X^{i,k}_s,\mu^N_s;\boldsymbol\theta)\,ds\big)$.
\end{proof}

\subsection{Proof of \texorpdfstring{Proposition~\ref{prop:MV}}{Proposition}}
\label{app:StrongSolMV}
\begin{proof}
The argument follows \cite[Theorem~1.1]{duong2018coupled} and
\cite[Theorem~2.5]{chen2025superlinear} by a fixed point on a short time interval, extended to
$[0,T]$ by a priori moment bounds. We carry out the fixed point on flows of measures, as in
\cite{Sznitman1991}, rather than on functions. Since the polynomial interaction is only
locally Lipschitz in the measure (Proposition~\ref{prop:drift}(b)), the flows are restricted
to a set with bounded moments.

\emph{Step 1: the frozen equation (Remark~\ref{rem:frozen}).} Fix $\nu$ as in Remark~\ref{rem:frozen} and let
$K_\nu:=\max_l\sup_{t\le T}m_{2q_W+2}(\nu^l_t)$. The drift $f(t,y):=b_i(y,\nu_t;\theta)$ is
continuous in $(t,y)$, by Proposition~\ref{prop:drift}(b) (note $m_{2q_W}\le1+m_{2q_W+2}$)
and the continuity of $t\mapsto\nu_t$ in $\mathcal W^M_2$. It is locally Lipschitz in $y$,
uniformly in $t$, by Assumption~\ref{ass:potentials}(i) and Proposition~\ref{prop:drift}(c),
and one-sided Lipschitz with constant $C_L$, by Proposition~\ref{prop:drift}(a).
Lemma~\ref{lem:additive} gives a unique strong solution. For the moments, apply It\^o's
formula to $|Y^{\nu,i}_t|^r$, $r\ge2$, stopped at the exit time of a ball. By
Corollary~\ref{cor:growth}(ii), Young's inequality and
$m_{q_W+1}(\nu^l_t)^r\le\big(1+m_{2q_W+2}(\nu^l_t)\big)^{r/2}$, the drift term is at most
$C\big(1+|Y^{\nu,i}_t|^r+(1+K_\nu)^{r/2}\big)$. Gronwall's lemma and Fatou's lemma give
\begin{equation}\label{eq:frozen-moments}
\sup_{t\le T_0}\mathbb E|Y^{\nu,i}_t|^r\le\Big(\mathbb E|\overline X^i_0|^r+C_rT_0\big(1+(1+K_\nu)^{r/2}\big)\Big)e^{C_rT_0},\qquad T_0\le T,
\end{equation}
with $C_r$ independent of $\nu$, $T_0$ and $\theta$. Because the flow $\nu$ is fixed, the
moments of $Y^{\nu,i}$ depend on $\nu$ only through $K_\nu$, so this bound closes.

\emph{Step 2: a contraction on a short interval.} For $K>0$ and $T_0\in(0,T]$ let
\[
\mathcal S_{K,T_0}:=\Big\{\nu\in C([0,T_0];\mathcal P^M_2):\ \nu_0=\mu_0,\ \max_l\sup_{t\le T_0}m_{2q_W+2}(\nu^l_t)\le K\Big\},
\qquad D(\nu,\nu'):=\sup_{t\le T_0}\mathcal W^M_2(\nu_t,\nu'_t).
\]
Since $(\mathcal P^M_2,\mathcal W^M_2)$ is complete and $m_{2q_W+2}$ is lower semicontinuous
under $\mathcal W_2$-convergence, $(\mathcal S_{K,T_0},D)$ is complete. Let
$\Phi(\nu)_t:=\big(\mathrm{Law}(Y^{\nu,1}_t),\dots,\mathrm{Law}(Y^{\nu,M}_t)\big)$, which by uniqueness in
law in Remark~\ref{rem:frozen} does not depend on the probability space. By Corollary~\ref{cor:growth}(i) and
\eqref{eq:frozen-moments}, $\mathcal W_2(\Phi(\nu)^i_t,\Phi(\nu)^i_s)^2\le\mathbb E|Y^{\nu,i}_t-Y^{\nu,i}_s|^2\le C_\nu|t-s|$,
so $\Phi(\nu)$ is continuous. Let $A\ge\max_i m_{2q_W+2}(\mu^i_0)$ and $K:=4(1+A)$. By
\eqref{eq:frozen-moments} with $r=2q_W+2$, $\Phi(\mathcal S_{K,T_0})\subset\mathcal S_{K,T_0}$
as soon as $e^{C_rT_0}\le2$ and $C_rT_0\big(1+(1+K)^{q_W+1}\big)\le1+A$, since then the
moments are at most $2(A+1+A)\le K$.

 $\nu,\nu'\in\mathcal S_{K,T_0}$, drive the two frozen equations with the same
$(B^i,\overline X^i_0)$ and set $D^i_t:=Y^{\nu,i}_t-Y^{\nu',i}_t$. The noise cancels, and
Proposition~\ref{prop:drift}(a)--(b) and Young's inequality gives path by path,
\[
\begin{aligned}
\frac{d}{dt}|D^i_t|^2&=2D^i_t\cdot\big(b_i(Y^{\nu,i}_t,\nu_t)-b_i(Y^{\nu',i}_t,\nu_t)\big)
+2D^i_t\cdot\big(b_i(Y^{\nu',i}_t,\nu_t)-b_i(Y^{\nu',i}_t,\nu'_t)\big)\\
&\le(2C_L+1)|D^i_t|^2+C\big(1+|Y^{\nu',i}_t|^{q_W}+K^{1/2}\big)^2\,\mathcal W^M_2(\nu_t,\nu'_t)^2 .
\end{aligned}
\]
Taking expectations, using \eqref{eq:frozen-moments} for $Y^{\nu',i}$ and Gronwall's lemma,
$\mathbb E|D^i_t|^2\le C_KT_0\,D(\nu,\nu')^2$ for $t\le T_0$, with $C_K$ independent of $T_0\le T$.
As $(Y^{\nu,l}_t,Y^{\nu',l}_t)$ couples $\Phi(\nu)^l_t$ and $\Phi(\nu')^l_t$,
\[
D(\Phi\nu,\Phi\nu')^2\le\sup_{t\le T_0}\sum_l\mathbb E|D^l_t|^2\le MC_KT_0\,D(\nu,\nu')^2 .
\]
Choosing $T_0=T_0(A)>0$ smaller if necessary, so that also $MC_KT_0<1$, $\Phi$ is a
contraction of $\mathcal S_{K,T_0}$ and has a unique fixed point $\mu$ there. Then
$\overline X^i:=Y^{\mu,i}$ solves \eqref{eq:MV} strongly on $[0,T_0]$, with all moments finite
by \eqref{eq:frozen-moments}. The conditions on $T_0$ are monotone in $A$, so $T_0(A)$ can be
taken nonincreasing in $A$.

\emph{Step 3: extension to $[0,T]$.} Any solution on $[0,T']$, $T'\le T$, with finite moments
of order $2q_W+2$ solves the frozen equation with its own law flow, so by Step~1 it has
finite moments of every order. By the a priori bound of Lemma~\ref{lem:moments} (second
part, proved in Appendix~\ref{app:moments} for any such solution), its moments of order
$2q_W+2$ are bounded on $[0,T']$ by a constant $A_*$ depending only on $T$, $\mu_0$ and the
constants of Assumption~\ref{ass:potentials}, not on $T'$. We may take $A_*\ge\max_im_{2q_W+2}(\mu^i_0)$.
Let $K_*:=4(1+A_*)$ and $T_*:=T_0(A_*)$. Step~2, applied with $A=A_*$ from any starting
time whose law has moments of order $2q_W+2$ at most $A_*$, gives a unique fixed point of
$\Phi$ in $\mathcal S_{K_*,T_*}$ on the following interval of length $T_*$. Starting from
$0$, and restarting at times $T_*,2T_*,\dots$ from the current position with the Brownian
increments after the restart time, we obtain after finitely many steps a strong solution on
$[0,T]$. At each restart the a priori bound guarantees that the current law has moments of
order $2q_W+2$ at most $A_*$.

\emph{Step 4: uniqueness, stability and independence of the probability space.} Let
$\overline X,\overline X'$ be solutions with finite moments of order $2q_W+2$, driven by the
same Brownian motions, with law flows $\mu,\mu'$, and set $D^i_t:=\overline X^i_t-\overline X'^i_t$.
The noise cancels and
\[
\frac{d}{dt}\mathbb E|D^i_t|^2=2\,\mathbb E\big[D^i_t\cdot\big(b_i(\overline X^i_t,\mu_t)-b_i(\overline X'^i_t,\mu'_t)\big)\big].
\]
The confining part contributes at most $2L_V\mathbb E|D^i_t|^2$. For a Lipschitz-type kernel
$w$ coupling species $i$ to species $l$, integrating against the coupling
$\mathrm{Law}(\overline X^l_t,\overline X'^l_t)$ gives
$|(w\star\mu^l_t)(x)-(w\star\mu'^l_t)(x')|\le L_W\big(|x-x'|+\mathbb E|D^l_t|\big)$, so these
terms contribute at most $C\sum_l\mathbb E|D^l_t|^2$. The polynomial self-interaction
contributes
$-2a_i\,\mathbb E\big[D^i_t\cdot\big((g_i\star\mu^i_t)(\overline X^i_t)-(g_i\star\mu'^i_t)(\overline X'^i_t)\big)\big]\le0$,
by Proposition~\ref{prop:drift}(e) with $\pi=\mathrm{Law}(\overline X^i_t,\overline X'^i_t)$. Summing
over $i$ and applying Gronwall's lemma gives
$\sum_i\mathbb E|D^i_t|^2\le e^{Ct}\sum_i\mathbb E|D^i_0|^2$ for $t\le T$, and with equal initial
conditions, pathwise uniqueness. Finally, any solution on any probability space, with finite moments
of order $2q_W+2$, solves the frozen equation with its own law flow $\nu'$, so
$\nu'=\Phi(\nu')$ on each interval of Step~3. By the a priori bound, $\nu'$ lies in
$\mathcal S_{K_*,T_*}$ on each of these intervals, so by uniqueness of the fixed point there,
$\nu'=\mu$. Hence $\mu$ does not depend on the choice of $(B^i,\overline X^i_0)$.

\emph{Step 5: the law on the canonical space.} By Remark~\ref{rem:frozen} with $\nu=\mu$,
$\overline X^i=F^\mu_i(\overline X^i_0,B^i)$ is a function of $(\overline X^i_0,B^i)$ alone, so
$\overline X^1,\dots,\overline X^M$ are independent and the law of $\overline X$ on
$(\mathcal C,\mathcal F_T)$ is $\overline{\mathbb P}_\theta=\bigotimes_{i=1}^M\overline{\mathbb P}^i_\theta$,
where $\overline{\mathbb P}^i_\theta:=\mathrm{Law}(\overline X^i)$. Under $\overline{\mathbb P}_\theta$
the canonical process solves \eqref{eq:MV}, driven by the Brownian motions
$\sigma_i^{-1}\big(\overline X^i_t-\overline X^i_0-\int_0^tb_i(\overline X^i_s,\mu_s;\theta)\,ds\big)$.
Moment bounds, uniform in $\theta$, are given in Lemma~\ref{lem:moments}.
\end{proof}

\subsection{Proof of \texorpdfstring{Proposition~\ref{prop:regular}}{Proposition}}
\label{app:RegExperiment}
\begin{proof}
   \underline{(i)}: Recall that $$\ell^N(X^N;\boldsymbol{\theta}) = \sum^M_{i=1} \sum^{N_i}_{k=1} \left[ \frac{1}{\sigma_i^2} \int^T_0 b^N_i(X^{i,k}_t,\mu^N_t;\boldsymbol{\theta})dX^{i,k}_t - \frac{1}{2\sigma_i^2}\int^T_0 |b^N_i(X^{i,k}_t,\mu^N_t;\boldsymbol{\theta})|^2dt \right]$$ Assumption~\ref{ass:theta} implies that for every species $i$, we have that $\boldsymbol{\theta} \rightarrow b^N_i(x,\nu;\boldsymbol{\theta})$ is continuously differentiable w.r.t $\boldsymbol{\theta}$ and satisfies $$|\partial_{\boldsymbol{\theta}}b^N_i(x,\nu;\boldsymbol{\theta})| \leq C(1+|x|^q+\sum^M_{l=1} m_q(\nu^l))$$ whose moments are bounded uniformly in $N$ and $\boldsymbol{\theta}$ by Lemma~\ref{lem:moments}. The Lebesgue integral can therefore be differentiated under the integral sign by dominated
convergence. For the stochastic integral, the argument of Step~1 in the proof of Theorem~\ref{thm:consistency},
applied to $b^N_i$ and $\partial_\theta b^N_i$ using \eqref{eq:kappa-bound} and \eqref{eq:Kr}, gives versions of
$\int_0^Tb^N_i(\theta)\cdot dX^{i,k}_t$ and $\int_0^T\partial_\theta b^N_i(\theta)^\top dX^{i,k}_t$
that are continuous in $\theta$. For these versions, dominated convergence for stochastic
integrals shows that the first is differentiable with derivative the second, and so:
   $$\partial_{\theta_j}\ell^N(X^N;\boldsymbol{\theta}) = \sum^M_{i=1} \sum^{N_i}_{k=1} \left[ \frac{1}{\sigma_i^2} \int^T_0 \partial_{\theta_j}b^N_i(X^{i,k}_t,\mu^N_t;\boldsymbol{\theta})dX^{i,k}_t - \frac{1}{\sigma_i^2}\int^T_0 b^N_i(X^{i,k}_t,\mu^N_t;\boldsymbol{\theta})\partial_{\theta_j}b^N_i(X^{i,k}_t,\mu^N_t;\boldsymbol{\theta})dt \right]$$ And thus is differentiable a.s. \\
  \noindent\emph{(ii) Continuity in quadratic mean.} Fix $N$ and $\boldsymbol\theta\in\Theta$, and
let $\boldsymbol h$ be small enough that $\boldsymbol\theta+\boldsymbol h\in\Theta$, since
$\Theta$ is convex, the segment $[\boldsymbol\theta,\boldsymbol\theta+\boldsymbol h]$ lies in
$\Theta$. Throughout, $b^N_i$ and $\partial_{\boldsymbol\theta}b^N_i$ are evaluated at
$(X^{i,k}_t,\mu^N_t)$, and we write $b^N_i(\boldsymbol\theta)$ for
$b^N_i(X^{i,k}_t,\mu^N_t;\boldsymbol\theta)$.

\emph{Step 1: decomposition.} By \eqref{eq:score-obs}, the score at any $\boldsymbol\theta'\in\Theta$ is the
path functional
$$
\dot\ell^N_{\boldsymbol\theta'}=\sum_{i=1}^M\sum_{k=1}^{N_i}\frac1{\sigma_i^2}\Big[\int_0^T\partial_{\boldsymbol\theta}b^N_i(\boldsymbol\theta')^\top dX^{i,k}_t-\int_0^T\partial_{\boldsymbol\theta}b^N_i(\boldsymbol\theta')^\top b^N_i(\boldsymbol\theta')\,dt\Big].
$$
Under $\mathbb P^N_{\boldsymbol\theta}$ we have $dX^{i,k}_t=b^N_i(\boldsymbol\theta)\,dt+\sigma_i\,dB^{i,k}_t$,
with $B^{i,k}$ independent $\mathbb P^N_{\boldsymbol\theta}$-Brownian motions. Substituting this
with $\boldsymbol\theta'=\boldsymbol\theta+\boldsymbol h$, and using \eqref{eq:score-IPS} at $\boldsymbol\theta$, gives
$$
\dot\ell^N_{\boldsymbol\theta+\boldsymbol h}-\dot\ell^N_{\boldsymbol\theta}=M_{\boldsymbol h}+R_{\boldsymbol h},
$$
where
$$
M_{\boldsymbol h}:=\sum_{i,k}\frac1{\sigma_i}\int_0^T\big[\partial_{\boldsymbol\theta}b^N_i(\boldsymbol\theta+\boldsymbol h)-\partial_{\boldsymbol\theta}b^N_i(\boldsymbol\theta)\big]^\top dB^{i,k}_t,
$$
$$
R_{\boldsymbol h}:=\sum_{i,k}\frac1{\sigma_i^2}\int_0^T\partial_{\boldsymbol\theta}b^N_i(\boldsymbol\theta+\boldsymbol h)^\top\big[b^N_i(\boldsymbol\theta)-b^N_i(\boldsymbol\theta+\boldsymbol h)\big]\,dt .
$$
The term $R_{\boldsymbol h}$ appears because the score at $\boldsymbol\theta+\boldsymbol h$ is
not a $\mathbb P^N_{\boldsymbol\theta}$-martingale. Hence
$$
\mathbb E^N_{\boldsymbol\theta}\big|\dot\ell^N_{\boldsymbol\theta+\boldsymbol h}-\dot\ell^N_{\boldsymbol\theta}\big|^2\le2\,\mathbb E^N_{\boldsymbol\theta}|M_{\boldsymbol h}|^2+2\,\mathbb E^N_{\boldsymbol\theta}|R_{\boldsymbol h}|^2 .
$$

\emph{Step 2: the martingale term.} The Brownian motions $B^{i,k}$ are independent, so their
cross-variations vanish, and It\^o's isometry gives
$$
\mathbb E^N_{\boldsymbol\theta}|M_{\boldsymbol h}|^2=\sum_{i,k}\frac1{\sigma_i^2}\,\mathbb E^N_{\boldsymbol\theta}\int_0^T\big|\partial_{\boldsymbol\theta}b^N_i(\boldsymbol\theta+\boldsymbol h)-\partial_{\boldsymbol\theta}b^N_i(\boldsymbol\theta)\big|^2\,dt .
$$
By Assumption~\ref{ass:theta}, $\boldsymbol\theta\mapsto\partial_{\boldsymbol\theta}b^N_i$ is continuous, so the
integrand tends to $0$ as $\boldsymbol h\to0$ for every $(t,\omega)$. By \eqref{eq:kappa-bound} it is bounded by
$4C^2\kappa(X^{i,k}_t,\mu^N_t)^2$, and
$\mathbb E^N_{\boldsymbol\theta}\int_0^T\kappa(X^{i,k}_t,\mu^N_t)^2\,dt\le TK_2<\infty$ by \eqref{eq:Kr}.
Dominated convergence on $[0,T]\times\Omega$ gives
$\mathbb E^N_{\boldsymbol\theta}|M_{\boldsymbol h}|^2\to0$.

\emph{Step 3: the drift term.} By \eqref{eq:kappa-bound},
$|\partial_{\boldsymbol\theta}b^N_i(\boldsymbol\theta+\boldsymbol h)|\le C\kappa(X^{i,k}_t,\mu^N_t)$, and by
the mean value theorem along $[\boldsymbol\theta,\boldsymbol\theta+\boldsymbol h]$ and \eqref{eq:kappa-bound},
$|b^N_i(\boldsymbol\theta)-b^N_i(\boldsymbol\theta+\boldsymbol h)|\le C|\boldsymbol h|\,\kappa(X^{i,k}_t,\mu^N_t)$.
Hence
$$
|R_{\boldsymbol h}|\le C^2|\boldsymbol h|\sum_{i,k}\frac1{\sigma_i^2}\int_0^T\kappa(X^{i,k}_t,\mu^N_t)^2\,dt .
$$
By the Cauchy--Schwarz inequality, first over the $N$ particles and then in time,
$$
\mathbb E^N_{\boldsymbol\theta}|R_{\boldsymbol h}|^2\le C^4|\boldsymbol h|^2\,N\,T\,\max_i\sigma_i^{-4}\sum_{i,k}\mathbb E^N_{\boldsymbol\theta}\int_0^T\kappa(X^{i,k}_t,\mu^N_t)^4\,dt\le C^4\,N^2T^2K_4\,\max_i\sigma_i^{-4}\,|\boldsymbol h|^2,
$$
using \eqref{eq:Kr} with $r=4$. The right-hand side tends to $0$ as $\boldsymbol h\to0$, the constant
depends on $N$, which is fixed here.

\emph{Step 4: Conclusion.} By Steps 1--3,
$\mathbb E^N_{\boldsymbol\theta}\big|\dot\ell^N_{\boldsymbol\theta+\boldsymbol h}-\dot\ell^N_{\boldsymbol\theta}\big|^2\to0$
as $\boldsymbol h\to0$, so the score is continuous in quadratic mean.
   \underline{(iii):} We want to show that $\mathcal{I}_N(\boldsymbol{\theta}) = \mathbb{E}^N_{\boldsymbol{\theta}}[\dot\ell^N_{\boldsymbol{\theta}}(\dot\ell^N_{\boldsymbol{\theta}})^\top]$ is finite. We begin by looking at the diagonals, where using It\^o's isometry we can express these as:
   $$\mathcal{I}_N(\boldsymbol{\theta})_{jj} =\sum^M_{i=1}\sum^{N_i}_{k=1}\frac{1}{\sigma_i^2}\mathbb{E}^N_{\boldsymbol{\theta}} \left[\int^T_0 |\partial_{\theta_j}b^N_i(X^{i,k}_t,\mu^N_t;\boldsymbol{\theta})|^2dt \right]$$ By Assumption~\ref{ass:theta} and Lemma~\ref{lem:moments} we see that $\mathcal{I}_N(\boldsymbol{\theta})_{jj} < \infty$. In order to prove the off-diagonals are finite, we simply use Cauchy-Schwarz and thus it follows the Fisher information is finite.
\end{proof}

\subsection{Proof of \texorpdfstring{Lemma~\ref{lem:existence}}{Lemma}}
\label{app:existence}
\begin{proof}
By the proof of Proposition~\ref{prop:regular}(i) (Appendix~\ref{app:RegExperiment}), there is a set $\mathcal N\subset\mathcal C^N$,
null under every $\mathbb P^N_\theta$, off which $\theta\mapsto\ell^N(X^N;\theta)$ is continuous
on $\Theta$. Set $\ell^N(\cdot\,;\theta):=0$ on $\mathcal N$. Then $\ell^N$ is measurable in
$X^N$ for each $\theta$ and continuous in $\theta$ for each $X^N$, and $\Theta$ is compact.
Hence the maximum in \eqref{eq:mle} is attained, and by the measurable maximum theorem
\cite[Theorem 18.19]{aliprantis2006infinite} the argmax correspondence admits a measurable selector $\hat\theta_N$. Off
$\mathcal N$, $\hat\theta_N$ maximises the original likelihood.
\end{proof}

\section{Supporting results and proofs}

\begin{lemma}[SDEs with additive noise]\label{lem:additive}
Let $f:[0,T]\times\mathbb R^n\to\mathbb R^n$ be continuous, locally Lipschitz in $x$
uniformly in $t$, and one-sided Lipschitz:
$(f(t,x)-f(t,y))\cdot(x-y)\le L|x-y|^2$ for all $t,x,y$. Let $\Sigma$ be an $n\times n$
matrix, $\beta$ an $n$-dimensional Brownian motion and $\xi$ a random vector independent
of $\beta$. Then
\[
dY_t=f(t,Y_t)\,dt+\Sigma\,d\beta_t,\qquad Y_0=\xi,
\]
has a unique strong solution on $[0,T]$, of the form $Y=F(\xi,\beta)$ for a measurable
map $F$. Any solution, on any probability space, equals $F(\xi,\beta)$ there. In particular uniqueness in law holds.
\end{lemma}

\begin{proof}
$Y$ solves the equation if and only if $Z:=Y-\Sigma\beta$ solves, for each $\omega$, the
ODE $\dot Z_t=g_\omega(t,Z_t):=f(t,Z_t+\Sigma\beta_t(\omega))$ with $Z_0=\xi$. Since
$\beta(\omega)$ is bounded on $[0,T]$, $g_\omega$ is continuous and locally Lipschitz in
$z$, so the Picard--Lindel\"of theorem gives a local solution. The one-sided condition
with $y=\Sigma\beta_t$ gives $(g_\omega(t,z)-g_\omega(t,0))\cdot z\le L|z|^2$, hence
\[
\frac{d}{dt}|Z_t|^2\le(2L+1)|Z_t|^2+\sup_{s\le T}|f(s,\Sigma\beta_s(\omega))|^2,
\]
so $Z$ stays bounded and the solution extends to $[0,T]$. Two solutions $Z,Z'$ satisfy
$\frac{d}{dt}|Z_t-Z'_t|^2\le2L|Z_t-Z'_t|^2$, so they coincide. Since solutions stay
bounded on $[0,T]$ and $f$ is locally Lipschitz, Gronwall's lemma also shows that the
solution depends continuously on $\big(\xi,(\beta_s)_{s\le T}\big)$, and on $[0,t]$ only
through $\big(\xi,(\beta_s)_{s\le t}\big)$. So $Y=F(\xi,\beta)$ with $F$ measurable and
$Y$ adapted. Any solution on any probability space solves the same ODE path by path,
and hence equals $F(\xi,\beta)$.
\end{proof}

\begin{lemma}[Pairwise centring]\label{lem:pairwise}
Let Assumptions~\ref{ass:init}--\ref{ass:potentials} hold, let $N_i/N\to a_i>0$ for every $i$, fix $\theta\in\Theta$
and let $\mu=\mu^\theta$ be the law flow of Proposition~\ref{prop:MV}. Let $Y^{l,j}$,
$1\le l\le M$, $1\le j\le N_l$, be independent processes with
$\mathrm{Law}(Y^{l,j}_t)=\mu^l_t$ for all $t$, and set
$\nu^{l,N}_t:=N_l^{-1}\sum_j\delta_{Y^{l,j}_t}$ and
$\nu^N_t:=(\nu^{1,N}_t,\dots,\nu^{M,N}_t)$. Then, for every $r\ge1$, with $C_r$ independent of
$N$, $t$ and $\theta$,
\begin{equation}\label{eq:pairwise}
\sup_{t\le T}\max_{i,k}\mathbb E\big|b^N_i(Y^{i,k}_t,\nu^N_t;\theta)-b_i(Y^{i,k}_t,\mu_t;\theta)\big|^{2r}
\le C_r\Big(\frac1N+\varepsilon_N^2\Big)^r,
\qquad\varepsilon_N:=\sum_l\Big|\frac{N_l}N-a_l\Big| .
\end{equation}
The same bound holds with every kernel $\nabla W_{i,s,l}$ replaced by any measurable kernel
$w$ with $|w(z)|\le C(1+|z|^{q'})$ for some $q'\ge0$.
\end{lemma}

\begin{proof}
The drifts $b^N_i$ and $b_i$ share the confining part, so
\[
\begin{aligned}
b^N_i(y,\nu^N_t;\theta)-b_i(y,\mu_t;\theta)
&=-\sum_la^N_l\sum_s\int\nabla W_{i,s,l}(y-z;\theta)\,(\nu^{l,N}_t-\mu^l_t)(dz)\\
&\quad-\sum_l(a^N_l-a_l)\sum_s(\nabla W_{i,s,l}\star\mu^l_t)(y;\theta).
\end{aligned}
\]
Every kernel satisfies $|\nabla W_{i,s,l}(z;\theta)|\le C(1+|z|^{q_W+1})$, by
Assumption~\ref{ass:potentials}; only this polynomial growth is used below.

\emph{Interaction term.} Fix $(i,k)$, $l$ and $s$, and set
\[
\xi_j:=\nabla W_{i,s,l}(Y^{i,k}_t-Y^{l,j}_t;\theta)-(\nabla W_{i,s,l}\star\mu^l_t)(Y^{i,k}_t;\theta),
\]
so that the integral at $y=Y^{i,k}_t$ equals $N_l^{-1}\sum_j\xi_j$. Conditionally on
$Y^{i,k}_t$, the $\xi_j$ with $(l,j)\ne(i,k)$ are independent and centred, because
$Y^{l,j}_t$ is independent of $Y^{i,k}_t$ and has law $\mu^l_t$. At most one other term
remains ($j=k$, when $l=i$). The Marcinkiewicz--Zygmund inequality, applied conditionally
on $Y^{i,k}_t$, and Jensen's inequality give, for the $n\le N_l$ centred terms,
$\mathbb E\big[|\sum_j\xi_j|^{2r}\,\big|\,Y^{i,k}_t\big]\le C_rn^{r-1}\sum_j\mathbb E\big[|\xi_j|^{2r}\,\big|\,Y^{i,k}_t\big]$,
hence
\[
\mathbb E\Big|\frac1{N_l}\sum_j\xi_j\Big|^{2r}
\le\frac{C_r}{N_l^{2r}}\,\mathbb E|\xi_k|^{2r}\,\mathbf 1_{l=i}
+\frac{C_r}{N_l^{r+1}}\sum_{j:(l,j)\ne(i,k)}\mathbb E|\xi_j|^{2r}
\le\frac {C_r}{N_l^r}.
\]
Here $\mathbb E|\xi_j|^{2r}\le C_r\big(1+\mathbb E|Y^{i,k}_t|^{2r(q_W+1)}+\mathbb E|Y^{l,j}_t|^{2r(q_W+1)}\big)$
by the polynomial growth of the kernel, and these moments are bounded uniformly in $t$ and
$\theta$ by Lemma~\ref{lem:moments}. Since $N_l/N\to a_l>0$, $1/N_l\le C/N$ for all $N$.

\emph{Weight-mismatch term.} By the polynomial growth of the kernel, it is at most
$C\varepsilon_N\big(1+|Y^{i,k}_t|^{q_W+1}+\sum_lm_{q_W+1}(\mu^l_t)\big)$, whose $2r$-th power
has expectation at most $C_r\varepsilon_N^{2r}$.

Combining the two bounds with $a^N_l\le1$ gives \eqref{eq:pairwise}. The argument used
only the polynomial growth of the kernels, which proves the last claim.
\end{proof}

\begin{lemma}[LAN for Girsanov experiments]\label{lem:A}
For each $N$, let $B^j$, $j\in J_N$, $|J_N|=N$, be independent standard Brownian
motions of dimensions $d_j$ under a probability $P_N$, and let $\sigma_j>0$. (Here $j$
labels particles. In Theorem~\ref{thm:LAN}, $j=(i,k)$ and $\sigma_{(i,k)}=\sigma_i$.)
Let $G^j$ be progressive $\mathbb R^{d_j\times p}$-valued processes with
$\int_0^T|G^j_t|^2dt<\infty$ a.s., and set
\[
\Delta_N(t):=\frac1{\sqrt N}\sum_j\sigma_j^{-1}\int_0^t(G^j_s)^\top dB^j_s,\qquad
\Delta_N:=\Delta_N(T),\qquad
\Gamma_N:=\frac1N\sum_j\sigma_j^{-2}\int_0^T(G^j_t)^\top G^j_t\,dt .
\]
Let $I$ be a deterministic $p\times p$ matrix and $\boldsymbol{h}_N\to \boldsymbol{h}$ in $\mathbb R^p$. Let $Q_N$
be probability measures equivalent to $P_N$, and $\delta^j$ progressive
$\mathbb R^{d_j}$-valued processes with $\int_0^T|\delta^j_t|^2dt<\infty$ a.s., such that
$P_N$-a.s.
\begin{equation}\label{eq:A-form}
\log\frac{dQ_N}{dP_N}=\sum_j\Big[\sigma_j^{-1}\int_0^T\delta^j_t\cdot dB^j_t-\frac{1}{2\sigma_j^2}\int_0^T|\delta^j_t|^2dt\Big].
\end{equation}
Assume
\begin{description}
\item[(R)] $\displaystyle\rho_N:=\sum_j\sigma_j^{-2}\int_0^T\big|\delta^j_t-N^{-1/2}G^j_t\boldsymbol{h}_N\big|^2dt\longrightarrow0$ in $P_N$-probability.
\item[(B)] $\Gamma_N\longrightarrow I$ in $P_N$-probability.
\end{description}
Then, under $P_N$, $\Delta_N\xrightarrow{d}\mathcal N(0,I)$ (this uses only (B)), and
\[
\log\frac{dQ_N}{dP_N}=\boldsymbol{h}^\top\Delta_N-\tfrac12\boldsymbol{h}^\top I\boldsymbol{h}+o_{P_N}(1).
\]
\end{lemma}
 
\begin{proof}
\emph{Step 1: the log-likelihood ratio equals $M_N(T)-\frac12\langle M_N\rangle_T$.}
Let $M_N(t):=\sum_j\sigma_j^{-1}\int_0^t\delta^j_s\cdot dB^j_s$. Independent Brownian
motions have zero cross-variation, so
\[
\langle M_N\rangle_T=\sum_j\sigma_j^{-2}\int_0^T|\delta^j_t|^2dt,
\qquad\text{hence, by \eqref{eq:A-form},}\qquad
\log\frac{dQ_N}{dP_N}=M_N(T)-\tfrac12\langle M_N\rangle_T .
\]
 
\emph{Step 2: $M_N(T)=\boldsymbol{h}_N^\top\Delta_N+o_{P_N}(1)$.}
Since $\boldsymbol{h}_N^\top(G^j)^\top dB^j=(G^j\boldsymbol{h}_N)\cdot dB^j$,
\[
L_N(t):=M_N(t)-\boldsymbol{h}_N^\top\Delta_N(t)=\sum_j\sigma_j^{-1}\int_0^t\big(\delta^j_s-N^{-1/2}G^j_s\boldsymbol{h}_N\big)\cdot dB^j_s,
\qquad\langle L_N\rangle_T=\rho_N .
\]
Lenglart's inequality \cite[Ch.~I]{JacodShiryaev2003} states that for a continuous local
martingale $L$ with $L_0=0$ and all $\varepsilon,\eta>0$,
$P(\sup_{t\le T}|L_t|\ge\varepsilon)\le\eta/\varepsilon^2+P(\langle L\rangle_T\ge\eta)$. Hence
\[
P_N\big(|L_N(T)|\ge\varepsilon\big)\le\eta/\varepsilon^2+P_N(\rho_N\ge\eta).
\]
Letting $N\to\infty$, using (R), and then $\eta\downarrow0$ gives $L_N(T)\to0$ in
probability.
 
\emph{Step 3: $\langle M_N\rangle_T\to \boldsymbol{h}^\top I\boldsymbol{h}$ in probability.}
For families $f=(f^j)_j$ of paths define the pathwise seminorm
\[
\|f\|_N^2:=\sum_j\sigma_j^{-2}\int_0^T|f^j_t|^2dt .
\]
Then
\[
\langle M_N\rangle_T=\|\delta\|_N^2,\qquad
\boldsymbol{h}_N^\top\Gamma_N\boldsymbol{h}_N=\|N^{-1/2}G\boldsymbol{h}_N\|_N^2,\qquad
\rho_N=\|\delta-N^{-1/2}G\boldsymbol{h}_N\|_N^2,
\]
and $\big|\|a\|^2-\|b\|^2\big|\le\|a-b\|\,(2\|b\|+\|a-b\|)$ gives
\[
\big|\langle M_N\rangle_T-\boldsymbol{h}_N^\top\Gamma_N\boldsymbol{h}_N\big|\le\rho_N^{1/2}\big(2(\boldsymbol{h}_N^\top\Gamma_N\boldsymbol{h}_N)^{1/2}+\rho_N^{1/2}\big).
\]
By (B) and $\boldsymbol{h}_N\to \boldsymbol{h}$, $\boldsymbol{h}_N^\top\Gamma_N\boldsymbol{h}_N=\boldsymbol{h}_N^\top(\Gamma_N-I)\boldsymbol{h}_N+\boldsymbol{h}_N^\top I\boldsymbol{h}_N\to \boldsymbol{h}^\top I\boldsymbol{h}$,
and by (R) the right side tends to $0$. The factor $\frac12$ in the final expansion is
the one from Step~1.
 
\emph{Step 4: $\Delta_N\xrightarrow{d}\mathcal N(0,I)$, using only (B).}
Fix $u\in\mathbb R^p$, set $v:=u^\top Iu$, and let $Y_N:=u^\top\Delta_N(\cdot)$, a
continuous local martingale with $\langle Y_N\rangle_T=u^\top\Gamma_Nu$, extended as
constant after $T$. The Dambis--Dubins--Schwarz theorem \cite[Ch.~V]{RevuzYor1999}
states: on an enlargement of the probability space there is a standard Brownian
motion $\widehat B_N$ with $Y_N(t)=\widehat B_N(\langle Y_N\rangle_t)$ for all $t$.
Enlargement does not affect laws, and $Y_N(T)=\widehat B_N(u^\top\Gamma_Nu)$. If
$|u^\top\Gamma_Nu-v|\le\eta$, then
$|Y_N(T)-\widehat B_N(v)|\le\sup_{s\ge0,\,|s-v|\le\eta}|\widehat B_N(s)-\widehat B_N(v)|$,
so for $\varepsilon,\eta>0$,
\[
P\big(|Y_N(T)-\widehat B_N(v)|>\varepsilon\big)\le P\big(|u^\top\Gamma_Nu-v|>\eta\big)+\pi(\eta),
\]
where, for any standard Brownian motion $\widehat B$,
\[
\pi(\eta):=P\Big(\sup_{s\ge0,\,|s-v|\le\eta}|\widehat B(s)-\widehat B(v)|>\varepsilon\Big).
\]
Thus $\pi(\eta)$ does not depend on $N$, and $\pi(\eta)\to0$ as $\eta\downarrow0$ by path
continuity. The first term tends to $0$ by (B). Since $v$ is deterministic,
$\widehat B_N(v)\sim \mathcal N(0,v)$. Slutsky's lemma and the Cram\'er--Wold device
give $\Delta_N\xrightarrow{d}\mathcal N(0,I)$.
 
\emph{Step 5: the expansion.}
By Steps 1--3,
\[
\log\frac{dQ_N}{dP_N}=\boldsymbol{h}_N^\top\Delta_N+L_N(T)-\tfrac12\langle M_N\rangle_T
=\boldsymbol{h}^\top\Delta_N+(\boldsymbol{h}_N-\boldsymbol{h})^\top\Delta_N-\tfrac12\boldsymbol{h}^\top I\boldsymbol{h}+o_{P_N}(1),
\]
and $(\boldsymbol{h}_N-\boldsymbol{h})^\top\Delta_N=o_{P_N}(1)$ because $\Delta_N$ is tight by Step~4.
\end{proof}

\end{document}